\documentclass[11pt]{article}
\usepackage{amsmath,amssymb,amsthm,mathtools}
\usepackage[margin=0.80in]{geometry}
\usepackage{enumitem}
\usepackage[colorlinks=true,linkcolor=blue!50!black,citecolor=red!65!black,urlcolor=blue!50!black]{hyperref}
\usepackage{xcolor}

\numberwithin{equation}{section}
\newtheorem{theorem}{Theorem}[section]
\newtheorem{proposition}[theorem]{Proposition}
\newtheorem{lemma}[theorem]{Lemma}

\theoremstyle{definition}
\newtheorem{definition}[theorem]{Definition}
\theoremstyle{remark}

\newcommand{\R}{\mathbb{R}}
\newcommand{\Z}{\mathbb{Z}}
\newcommand{\CC}{\mathbb{C}}
\newcommand{\E}{\mathbb{E}}
\newcommand{\Prob}{\mathbb{P}}
\newcommand{\one}{\mathbf{1}}
\newcommand{\smin}{s_{\min}}
\newcommand{\ip}[2]{\langle #1,#2\rangle}
\DeclareMathOperator{\LCD}{LCD}
\DeclareMathOperator{\dist}{dist}
\DeclareMathOperator{\tr}{tr}
\DeclareMathOperator{\sgn}{sgn}
\DeclareMathOperator{\supp}{supp}
\newcommand{\Comp}{\mathsf{Comp}}
\newcommand{\Incomp}{\mathsf{Incomp}}
\newcommand{\cA}{\mathcal{A}}
\newcommand{\cS}{\mathcal{S}}
\newcommand{\cE}{\mathcal{E}}

\newcommand{\sB}{{\mathsf B}}
\newcommand{\sG}{{\mathsf G}}

\begin{document}

\title{The Spielman--Teng bound with the optimal exponential rate}
\author{Shuyang Gong\thanks{Institute for Foundations of Data Science and Department of Statistics and Data Science, Yale University.}}
\date{\today}

\maketitle

\begin{abstract}
Let $\sB$ be an $n\times n$ matrix whose entries are independent and uniformly distributed on $\{-1,1\}$, and let $\smin(\sB)$ be its least singular value. We prove the following bound with an additive error of exponential rate:
\[
\Prob(\sqrt n\,\smin(\sB)\le x)\le x+\big(\tfrac12+o(1)\big)^n
\]
uniformly for $x\ge0$. This confirms the conjecture of Spielman and Teng \cite{ST02} with the optimal rate.
\end{abstract}

\section{Introduction and main results}\label{sec:intro}

For an $n\times n$ real matrix $M$ let $\smin(M)=\min_{\|u\|_2=1}\|Mu\|_2$ be its least singular value. Throughout, $\sB$ denotes an $n\times n$ matrix with independent entries uniformly distributed on $\{-1,1\}$, and $\sG$ an $n\times n$ matrix with independent standard Gaussian entries. For both matrices $\smin$ is typically of order $n^{-1/2}$, and hence we study the distribution of the normalized quantity $\sqrt n\,\smin$.

Spielman and Teng \cite{ST02} conjectured that there is a constant $c>0$ such that
\begin{equation}\label{eq:ST}
\Prob\big(\sqrt n\,\smin(\sB)\le x\big)\le x+e^{-cn}\qquad\text{for all }n\ge1\text{ and }x\ge0.
\end{equation}
The two terms on the right-hand side have different origins. The term $x$ is the Gaussian prediction: it is the bound that holds for $\sG$. The term $e^{-cn}$ comes from the singularity probability of $\sB$.

\subsection{The Gaussian side}
For $\sG$, rotation invariance makes exact computations possible. Exploiting this, Edelman \cite{Ede88} determined the distribution of $\smin(\sG)$; in particular,
\[
\Prob\big(\sqrt n\,\smin(\sG)\le x\big)\le x\qquad\text{for all }n\ge1\text{ and }x\ge0.
\]
Independently, Szarek \cite{Sza91} gave two-sided estimates for the condition number of $\sG$. Going beyond centered matrices, Sankar, Spielman and Teng \cite{SST06} showed that the Gaussian bound survives an arbitrary deterministic shift up to a constant factor: $\Prob(\smin(\bar A+\sigma \sG)\le\varepsilon)\le C\sqrt n\,\varepsilon/\sigma$ for every fixed $n\times n$ matrix $\bar A$ and every $\sigma>0$. Estimates of this type are a basic input to the smoothed analysis of algorithms \cite{ST04}, which is the context in which \eqref{eq:ST} was proposed.

Moreover, the Gaussian law is universal: Tao and Vu \cite{TV10} proved that if the entries of $M$ are i.i.d.\ copies of a random variable with mean $0$, variance $1$ and a finite moment of sufficiently high order, then the law of $\sqrt n\,\smin(M)$ agrees with that of $\sqrt n\,\smin(\sG)$ up to an error $O(n^{-c})$. For $\sB$ in particular, this gives $\Prob(\sqrt n\,\smin(\sB)\le x)=1-e^{-x-x^2/2}+O(n^{-c})$ uniformly in $x\ge0$. Consequently, the constant $1$ in front of $x$ in \eqref{eq:ST} cannot be improved. Moreover, since $1-e^{-x-x^2/2}$ stays below $x$ by a margin of order $x^3$ for small $x$, the bound \eqref{eq:ST} holds for $x\ge n^{-c}$. More recently, Wang \cite{Wan22} obtained a quantitative version with an explicit error of order $n^{-1/2+\varepsilon}$, via a Gaussian smoothing argument.

However, universality concerns the leading order only. Edelman, Guionnet and P\'ech\'e \cite{EGP16} studied the first correction, of order $1/n$, to the hard-edge statistics and found that it depends on the fourth cumulant of the entries. This is where the specific distribution of the entries first becomes visible.

\subsection{The Bernoulli side}
In contrast with $\sG$, for $\sB$ the event $\{\smin(\sB)=0\}$ has positive probability. For instance, the first two rows of $\sB$ coincide up to sign with probability $2^{1-n}$. Hence $\Prob(\smin(\sB)=0)\ge2^{1-n}$, and thus some additive term in \eqref{eq:ST} is unavoidable.

Estimating $\Prob(\sB\text{ is singular})$ is a classical problem. Koml\'os \cite{Kom67} first showed that this probability tends to $0$, and Kahn, Koml\'os and Szemer\'edi \cite{KKS95} proved the first exponential bound $0.999^n$. This was subsequently improved by Tao and Vu to $0.939^n$ \cite{TV06} and to $(3/4+o(1))^n$ \cite{TV07}, and then by Bourgain, Vu and Wood \cite{BVW10} to $(1/\sqrt2+o(1))^n$. Finally, Tikhomirov \cite{Tik20} proved that $\Prob(\sB\text{ is singular})=(1/2+o(1))^n$, which identifies the exponential rate. Beyond the exponential rate, the finer, long-standing conjecture is that singularity is asymptotically caused only by two rows or two columns that are equal up to sign, that is, $\Prob(\sB\text{ is singular})=(1+o(1))\cdot4\binom{n}{2}2^{-n}$ (see \cite{KKS95}). In this direction, Jain, Sah and Sawhney \cite{JSS21} proved the analogous statement for every finitely supported entry distribution that is not uniform on its support, in which case a zero row or column also contributes; for distributions that are uniform on their support, which include the Rademacher case, they obtained the asymptotics up to a factor $(1+o(1))^n$. Recently, Hu, Song and Wu \cite{HSW26} proved the corresponding asymptotic for every distribution that is uniform on a finite set, and in particular resolved this conjecture in the Rademacher case. All these arguments are arithmetic in nature. The matrix $\sB$ is singular when some nonzero vector $v$ is orthogonal to all of its rows. The probability of this is governed by Littlewood--Offord type estimates \cite{LO43,Erd45} that relate the concentration of $\ip vX$ for a random sign vector $X$ to the additive structure of $v$.

The same circle of ideas also gives quantitative bounds on $\smin$. Rudelson \cite{Rud08} proved that $\smin(M)\ge cn^{-3/2}$ with probability close to $1$ when the entries of $M$ are i.i.d.\ centered subgaussian random variables, and Tao and Vu \cite{TV09} obtained polynomial lower bounds for discrete matrices from inverse Littlewood--Offord theorems. Subsequently, Rudelson and Vershynin \cite{RV08} proved that $\Prob(\sqrt n\,\smin(M)\le x)\le Cx+e^{-cn}$ whenever the entries of $M$ are i.i.d.\ subgaussian with mean $0$ and variance $1$; this is \eqref{eq:ST} up to the constant $C$. Their least common denominator, which measures the arithmetic structure of a vector, is also a key ingredient of the present paper (Section~\ref{sec:high}). For $\sB$ itself, Tikhomirov's method further gives $\Prob(\sqrt n\,\smin(\sB)\le x)\le Cx+(1/2+o(1))^n$ \cite{Tik20}, and Hu, Song and Wu \cite{HSW26} obtain a bound of the form $\Prob(\sqrt n\,\smin(\sB)\le x)\le Cx+O(n^22^{-n})$, whose additive term has the sharp order.

\subsection{Heuristics of the conjecture}
The conjecture \eqref{eq:ST} asks for both effects at once: the Gaussian constant $1$ in front of $x$, and an exponentially small additive term, uniformly over all scales $x\ge0$. However, each of the results above captures only one of them. On the one hand, the bounds of Rudelson--Vershynin \cite{RV08}, Tikhomirov \cite{Tik20} and Hu--Song--Wu \cite{HSW26} have an additive term of the right type but lose a constant factor in front of $x$. On the other hand, universality \cite{TV10,Wan22} gives the right constant, but only for $x\ge n^{-c}$, because its error is polynomial in $n$.

Recently, Sah, Sahasrabudhe and Sawhney \cite{SSS25} came within a factor $1+o(1)$ of the conjecture: they proved $\Prob(\sqrt n\,\smin(M)\le x)\le(1+o(1))x+e^{-cn}$ for every random matrix $M$ with i.i.d.\ subgaussian entries of mean $0$ and variance $1$, where the $o(1)$ term is $O((\log n)^{-1/16})$. Notably, they also argued that the sharp bound \eqref{eq:ST}, if true, is not a universal phenomenon but depends on specific properties of the uniform distribution on $\{-1,1\}$. This is in line with the dependence on the fourth cumulant found in \cite{EGP16}.

\subsection{Main result}
We prove the conjecture \eqref{eq:ST} with an additive error whose exponential rate matches that of the singularity probability.

\begin{theorem}\label{thm:main}
There are absolute constants $C>0$ and $\alpha\in(0,1)$ such that
\[
\Prob\big(\sqrt n\,\smin(\sB)\le x\big)\le x+2^{-n+Cn^{1-\alpha}}
\]
for every $n\ge1$ and every $x\ge0$. Moreover, for $x\ge b_n:=2^{-n+Cn^{1-\alpha}}$,
\[
\Prob\big(\sqrt n\,\smin(\sB)\le x\big)\le x.
\]
\end{theorem}

The conjecture \eqref{eq:ST} was proved independently by He and Cheng \cite{HC26} and in the first version of the present paper \cite[v1]{Gon26}, by closely related arguments and with an additive error of the form $e^{-cn}$. The new ingredient of the present version is the high-frequency analysis of Section~\ref{sec:sharp-rate}, which builds on the Fourier averaging method of Hu, Song and Wu \cite{HSW26} and yields the optimal exponential rate in Theorem~\ref{thm:main}.

Theorem~\ref{thm:main} is sharp in two respects. By universality \cite{TV10} the constant $1$ in front of $x$ cannot be improved. The additive error has the optimal exponential rate since at $x=0$ it is at least $\Prob(\sB\text{ is singular})=(1/2+o(1))^n$. Both features depend on the distribution of the entries. The constant $1$ in front of $x$ relies on the fourth cumulant $\kappa_4=-2$ of a uniform sign, which produces a negative correction to the Gaussian slope. The rate $2^{-n}$ reflects the probability $2^{1-n}$ that two given rows of $\sB$ coincide up to sign.

\subsection{Proof idea}\label{sec:proof-idea}
In the rest of the paper we write
\[
\mathcal P_\sB(x):=\Prob\big(\sqrt n\,\smin(\sB)\le x\big),\qquad x\ge0,
\]
for the distribution function of $\sqrt n\,\smin(\sB)$. Let $\chi_n$ be a chi random variable with $n$ degrees of freedom and put $a_n:=\E_{\chi_n}\chi_n/\sqrt n=1-\frac1{4n}+O(n^{-2})$. We will show the linear bound
\begin{equation}\label{eq:linear}
\mathcal P_\sB(x)\le\Big(1-\frac1{2n}+o\Big(\frac1n\Big)\Big)\max\{x,b_n\},\qquad 0\le x\le n^{-c_{\mathrm{TV}}/4},
\end{equation}
where $b_n=2^{-n+Cn^{1-\alpha}}$, $c_{\mathrm{TV}}>0$ is the exponent in the universality theorem of Tao and Vu \cite[Theorem~1.3]{TV10}, and $o(1/n)$ is uniform in $x$. We first compute the slope at the reference scale $x_0:=n^{-200}$. We then transfer it to all $b_n\le x\le n^{-100}$, and finally extend it to $x\le n^{-c_{\mathrm{TV}}/4}$.

\textbf{The reference scale $x_0$} (Section~\ref{sec:reference-slope}). We replace $\sB$ by $\sB_\tau=\sB+\tau\sG'$, where $\sG'$ has independent standard Gaussian entries and $\tau=n^{-50}$, and put $\mathcal P_\tau(x_0):=\Prob(\sqrt n\,\smin(\sB_\tau)\le x_0)$. For the smoothed matrix, which has a density $\rho$, we write a matrix as $\Phi(v,Y,s)$ in terms of its bottom right singular direction $v$, the matrix $Y$ of the remaining columns and its signed least singular value $s$ (Lemma~\ref{lem:coarea}). By the coarea formula, $\mathcal P_\tau(x_0)$ becomes an integral over $v\in \mathbb S^{n-1}$, $Y$ and $|s|\le t_0$, where $t_0:=x_0/\sqrt n$. Since $t_0$ is very small, we expect the integrand to be almost constant in $s\in[-t_0,t_0]$, so that
\begin{equation}\label{eq:coarea-intro}
\mathcal P_\tau(x_0)\approx t_0\int_{\mathbb S^{n-1}}\int_{\R^{n\times(n-1)}}\rho\big(\Phi(v,Y,0)\big)\det(Y^{\mathsf T}Y)^{1/2}\,\mathrm{d}Y\,\mathrm{d}S(v).
\end{equation}
The right-hand side of \eqref{eq:coarea-intro} is an integral over the set $\{s=0\}$ of singular matrices, and it remains to estimate it. We do this in Lemmas~\ref{lem:coarea-bound} and~\ref{lem:spherical}. The rows of $\sB_\tau$ are independent copies of $X_\tau:=X+\tau g$, where $X$ is uniform on $\{-1,1\}^n$ and $g\sim N(0,I_n)$; let $p_v$ be the density of $\ip v{X_\tau}$. On $\{s=0\}$ every row of the matrix $\Phi(v,Y,0)$ is orthogonal to $v$, and therefore $\rho(\Phi(v,Y,0))$ factorizes into $p_v(0)^n$ and the conditional density of the rows given $\ip v{X_\tau}=0$. Integrating over $Y$ therefore gives $p_v(0)^n\,\E\det(Y^{\mathsf T}Y)^{1/2}$, where $Y$ is now a random $n\times(n-1)$ matrix whose rows are independent with this conditional density. We add an independent standard Gaussian column to $Y$ to obtain an $n\times n$ matrix with independent rows. Lemma~\ref{lem:vitale} in Appendix~\ref{app:results} then bounds its expected absolute determinant by the Gaussian one, $\E|\det\sG|$, times $(\E\|(Y_1,\gamma)\|_2/\E\chi_n)^n$, where $(Y_1,\gamma)$ is a row of the new matrix. The projection of a sign row onto $v^\perp$ has length at most $\sqrt n$, and hence $\E\|(Y_1,\gamma)\|_2\le\E_\gamma\sqrt{n+\gamma^2}+\tau\sqrt n$. Finally, writing $\mathrm{d}S=|\mathbb S^{n-1}|\,\mathrm{d}\nu$ and $p_v(0)^n=\varphi(0)^n(p_v(0)/\varphi(0))^n$, all the constants combine to $\E\chi_n=\sqrt n\,a_n$, and $t_0\sqrt n\,a_n=x_0a_n$. Therefore
\[
\mathcal P_\tau(x_0)\le x_0\cdot a_n\cdot\Big(\frac{\E_\gamma\sqrt{n+\gamma^2}}{\E_{\chi_n}\chi_n}\Big)^n\cdot\int_{\mathbb S^{n-1}}\Big(\frac{p_v(0)}{\varphi(0)}\Big)^nd\nu(v)\cdot\Big(1+o\Big(\frac1n\Big)\Big),
\]
where $\gamma\sim N(0,1)$. The last two factors reflect two features of the sign distribution. The first of them is a radial cost coming from Lemma~\ref{lem:vitale}: it is the ratio of the mean length of a row of the augmented matrix to its Gaussian value $\E_{\chi_n}\chi_n$, raised to the power $n$. Conditionally on $\ip vX=0$, a sign row $X$ keeps its full length $\sqrt n$ when projected onto $v^\perp$, and thus together with the added Gaussian coordinate $\gamma$ its length is $\sqrt{n+\gamma^2}$. A Gaussian row $g$ conditioned on $\ip vg=0$ is shorter on average. This gives
\[
\Big(\frac{\E_\gamma\sqrt{n+\gamma^2}}{\E_{\chi_n}\chi_n}\Big)^n=e^{3/4-1/(2n)+O(n^{-2})}.
\]
The second is a gain from the fourth cumulant. Since $\kappa_4=-2$, $p_v(0)$ is smaller than $\varphi(0)$ by a factor $1-\frac14\sum_iv_i^4+\cdots$. For a typical $v$ we have $\sum_iv_i^4\approx3/n$, and averaging the $n$-th power over the sphere gives $e^{-3/4+1/(4n)+o(1/n)}$. The factors $e^{\pm3/4}$ cancel, and together with $a_n=1-\frac1{4n}+O(n^{-2})$ the slope at $x_0$ is $1-\frac1{2n}+o(\frac1n)$.

\textbf{Transfer to $b_n\le x\le n^{-100}$} (Section~\ref{sec:sharp-rate}). To pass from $x_0$ to other small scales, we condition on the first $n-1$ rows. Let $A$ be the $(n-1)\times n$ matrix formed by these rows, called the \emph{core}, and let $X$ be the last row. Let $P$ be the orthogonal projection onto the left singular space of $\smin(\sB)$, and put $p_n:=P_{nn}/\tr P$. Since the rows of $\sB$ are exchangeable,
\begin{equation}\label{eq:exchange-intro}
\mathcal P_\sB(x)=n\,\E_\sB\big[p_n\one\{\smin(\sB)\le x/\sqrt n\}\big].
\end{equation}
Let $v$ be a unit vector with $Av=0$, let $Q_0$ be the pseudo-inverse of $A^{\mathsf T}A$, and put $\chi_0^2:=1+X^{\mathsf T}Q_0X$. If the least nonzero singular value of $A$ is at least a negative power of $n$, then $p_n\approx\chi_0^{-2}$ by Lemma~\ref{lem:weight}, and $\smin(\sB)\approx|\ip vX|/\chi_0$ by Lemma~\ref{lem:schur}(b). Hence
\[
n\,\E_X\big[p_n\one\{\smin(\sB)\le x/\sqrt n\}\big]\approx n\,\E_X\Big[\chi_0^{-2}\one\Big\{|\ip vX|\le x\chi_0/\sqrt n\Big\}\Big].
\]
We split the range of $\chi_0^2$ by a smooth partition of unity into intervals of small relative width. On each interval we show that the probability of the window $|\ip vX|\le x\chi_0/\sqrt n$, divided by its width $2x\chi_0/\sqrt n$, is almost the same as for $x_0$ in place of $x$. In other words, $\ip vX$ has almost the same average density near $0$ at the scales $x$ and $x_0$. The main difficulty is the size of the frequencies involved. To resolve a window of width $x\chi_0/\sqrt n$ with $x$ close to $b_n\approx2^{-n}$, Fourier inversion needs frequencies up to about $2^n$. For frequencies up to $e^{cn}$, the least common denominator of Rudelson and Vershynin gives pointwise decay of the characteristic function $\E_Xe^{\mathbf i\theta\ip vX}$ (Proposition~\ref{prop:high}). The remaining range $e^{cn}\le|\theta|\lesssim2^n$ is needed only for the optimal rate. There we follow the Fourier averaging method of Hu, Song and Wu \cite[Section~4]{HSW26}. We do not show that the characteristic function is small for every frequency $\theta$. Instead, we show that its average over each dyadic band $[\Theta,2\Theta]$ is small, which is all that Fourier inversion requires. We first prove this for a Gaussian direction $G\sim N(0,I_n/n)$ in place of $v$ (Lemma~\ref{rate:lem:gauss}). Expanding an even power $k$ of the band integral produces the factors $e^{\mathbf i\ip G{S\theta}}$, where $\theta=(\theta_1,\dots,\theta_k)$ and $S$ is the $n\times k$ matrix whose columns are independent copies of $X$. Averaging over $G$ replaces each factor by the characteristic function of $G$ at $S\theta$, namely $\exp(-\|S\theta\|_2^2/(2n))$. This factor is small unless $\theta$ lies near the kernel of $S$. If this kernel has dimension $\ell$, the corresponding set of $\theta$ has volume about $\Theta^\ell$, while by the Erd\H{o}s--Littlewood--Offord inequality the probability that $k$ random sign vectors satisfy $\ell$ independent linear relations is at most about $2^{-\ell n}$. The resulting contribution is about $(\Theta/2^n)^\ell$, which is small for all $\Theta$ up to $2^n\exp(-Cn^{1-\alpha})$. Finally, the directions violating this bound have exponentially small Gaussian measure. A Gaussian version of the inversion of randomness argument of Tikhomirov \cite{Tik20} (see also \cite[Section~5]{HSW26}) then shows that with high probability over $A$ the bound holds for every approximate null vector of the core, namely every $y$ with small $\|Ay\|_2$. In particular it holds for $v$ (Lemmas~\ref{rate:lem:normal} and~\ref{rate:sl:near}). Hence the window probabilities at the scales $x$ and $x_0$ divided by their widths almost agree on each interval for most cores $A$ (Lemma~\ref{rate:lem:compare}). Summing over the intervals and averaging over $A$ then gives, for $b_n\le x\le n^{-100}$ (see \eqref{rate:eq:maintransfer}),
\[
\mathcal P_\sB(x)\le\frac x{x_0}\Big(1+o\Big(\frac1n\Big)\Big)\mathcal P_\sB(x_0)+o\Big(\frac xn\Big)\le\Big(1-\frac1{2n}+o\Big(\frac1n\Big)\Big)x\,.
\]

\textbf{Intermediate scales, $n^{-100}\le x\le n^{-c_{\mathrm{TV}}/4}$} (Section~\ref{sec:poly}). Here we extend the linear bound from small to intermediate scales. Put $t:=x/\sqrt n$, so that \eqref{eq:exchange-intro} reads $\mathcal P_\sB(x)=n\,\E_\sB[p_n\one\{\smin(\sB)\le t\}]$. Fix the core $A$, and let $\sigma_1(A)$ be its least singular value. When $t<\sigma_1(A)$, the kernel of $A$ is spanned by $v$, and we define $\chi_s,W_s$ by \eqref{eq:chi-W}. For $0\le s\le t$, Lemma~\ref{lem:schur} identifies $\{\smin(\sB)\le s\}$ with $\{|\ip vX|\le s\chi_s\}$. On $\{\smin(\sB)\le t\}$, Lemma~\ref{lem:weight} gives $p_n=W_{\smin(\sB)}$. Integrating the derivative of $W_s$ gives
\[
p_n\one\{\smin(\sB)\le t\}=W_t\one\{|\ip vX|\le t\chi_t\}+\int_0^t(-\partial_sW_s)\one\{|\ip vX|\le s\chi_s\}\,\mathrm{d}s .
\]
We apply Fourier inversion to the indicators and integrate by parts in $s$; the identity $W_s\,\partial_s(s\chi_s)=\chi_s^{-1}$ of Lemma~\ref{lem:weight} then gives (Lemmas~\ref{lem:weighted-fourier} and~\ref{lem:weighted-rep})
\[
n\,\E_X\big[p_n\one\{\smin(\sB)\le t\}\big]\approx\frac n\pi\int_0^t\int_{-\log n}^{\log n}\E_X\big[\chi_s^{-1}\cos(\theta s\chi_s)\,e^{\mathbf{i}\theta\ip vX}\big]\,\mathrm{d}\theta\,\mathrm{d}s,
\]
where the integrand is bounded by $1$ because $\chi_s\ge1$. For $s\le t$ the product $s\chi_s$ is typically small, and therefore $\cos(\theta s\chi_s)\approx1$ for $|\theta|\le\log n$. If the $\theta$-integral ran over all of $\R$, then $\int_\R e^{\mathbf{i}\theta z}\,\mathrm{d}\theta=2\pi\delta_0(z)$ would turn the inner integral into
\[
2\pi\,\E_X\big[\chi_s^{-1}\delta_0(\ip vX)\big],
\]
that is, $2\pi$ times a $\chi_s^{-1}$-weighted density of $\ip vX$ at zero. Since $\ip vX$ is discrete, we replace $\delta_0$ by the Gaussian density $\varphi_\beta(z):=\beta^{-1}\varphi(z/\beta)$ at the exponentially small scale $\beta=e^{-cn}$ and put $\Lambda_s(A):=\E_X[\chi_s^{-1}\varphi_\beta(\ip vX)]$. This costs little because $\E_X[\chi_s^{-1}e^{\mathbf{i}\theta\ip vX}]$ is negligible for $\log n\le|\theta|\le\beta^{-2}$ (Lemma~\ref{lem:medium} and Proposition~\ref{prop:high}). To leading order the inner integral is therefore $2\pi\Lambda_s(A)$ (Lemma~\ref{lem:curvature}). Moreover $\Lambda_s(A)\le\Lambda_0(A)$, and the two are close because $\chi_s\approx\chi_0$ for small $s$. Integrating over $s\in[0,t]$ and using $nt=\sqrt n\,x$, we find that
\begin{equation}\label{eq:slope-intro}
n\,\E_X\big[p_n\one\{\smin(\sB)\le t\}\big]\approx2\sqrt n\,x\,\Lambda_0(A),
\end{equation}
and since $\Lambda_s(A)\le\Lambda_0(A)$, the left-hand side of \eqref{eq:slope-intro} is at most its right-hand side up to small errors.

The slope $\Lambda_0(A)$ is independent of $x$. To bound its average over the admissible cores $\cA$ (Definition~\ref{def:good-data}), we evaluate at the reference scale $x_0$. At this scale the approximation above is sharp in both directions, and comparing with Lemma~\ref{lem:reference-slope} gives
\[
2\sqrt n\,x_0\,\E_A\big[\one_\cA\Lambda_0(A)\big]-o\Big(\frac{x_0}n\Big)\le\mathcal P_\sB(x_0)\le\Big(1-\frac1{2n}+o\Big(\frac1n\Big)\Big)x_0.
\]
Dividing by $x_0$ gives $2\sqrt n\,\E_A[\one_\cA\Lambda_0(A)]\le1-\frac1{2n}+o(\frac1n)$ (Lemma~\ref{lem:calibration}), and thus the slope found at small scales persists at intermediate scales. Finally, the expansion of the cosine also produces a second-order term in $s$. It is negative and absorbs the contribution of cores whose least singular value is small (Lemma~\ref{lem:small-gaps}).

\textbf{Large scales, $x\ge n^{-c_{\mathrm{TV}}/4}$} (Section~\ref{sec:proofs}). Here we use the same theorem \cite[Theorem~1.3]{TV10}, in the form $\mathcal P_\sB(x)=1-e^{-x-x^2/2}+O(n^{-c_{\mathrm{TV}}})$, together with the elementary inequality $1-e^{-x-x^2/2}\le x-x^3/12$ for $0\le x\le1$.

\subsection{Organization of the paper}
Section~\ref{sec:prelim} introduces notation and collects estimates for the core, identities for the last row and a high-frequency estimate (Proposition~\ref{prop:high}). Section~\ref{sec:small} proves \eqref{eq:linear} for $x\le n^{-100}$: it computes the slope at the reference scale $x_0$ and transfers it to all $x\ge b_n$. Sections~\ref{sec:poly} and~\ref{sec:proofs} treat intermediate and large scales and complete the proof of Theorem~\ref{thm:main}. Section~\ref{sec:high} proves Proposition~\ref{prop:high}. The appendices collect auxiliary results.

\section{Notation and preliminaries}\label{sec:prelim}

\subsection{Notation}
We write $\|u\|_p$ for the $\ell^p$ norm of a vector ($p=1,2,\infty$), $\|M\|_{\mathrm{op}}$ for the operator norm of a matrix, $\|f\|_1=\|f\|_{L^1}=\int|f|$ for functions, $\|\xi\|_{\psi_2}=\inf\{t>0:\E e^{\xi^2/t^2}\le2\}$ for the subgaussian norm, and $\ip\cdot\cdot$ for the Euclidean inner product. Let $\mathbb S^{n-1}$ be the unit sphere in $\R^n$ and $\nu$ the uniform probability measure on it, that is, the normalized Hausdorff measure. Singular values of a $k\times n$ matrix with $k\le n$ are listed in increasing order. The letters $c,C$ denote positive constants that depend only on named fixed parameters and may change from line to line; constants with subscripts are fixed. Unless stated otherwise, $n\ge n_0$ for a sufficiently large $n_0$, and $o(1)$ refers to $n\to\infty$ uniformly in all other parameters.

We use the Fourier convention $\widehat f(\theta)=\int_\R f(z)e^{-\mathbf{i}\theta z}\,\mathrm{d}z$. We write $\varphi(z)=(2\pi)^{-1/2}e^{-z^2/2}$ for the standard Gaussian density and $\varphi_\beta(z)=\beta^{-1}\varphi(z/\beta)$. For $y\in\R^k$ and $S\subset\R^k$ let $\dist(y,S)=\inf_{z\in S}\|y-z\|_2$. In particular $\dist(a,\pi\Z)\le\pi/2$ for $a\in\R$ and $\dist(y,\pi\Z^n)^2=\sum_i\dist(y_i,\pi\Z)^2$. A \emph{Rademacher vector} has independent coordinates uniform on $\{-1,1\}$.

\subsection{Compressibility and the least common denominator}

\begin{definition}\label{def:lcd}
Let $\rho_1,\rho_2,\gamma\in(0,1)$ and $\alpha_{\mathrm{LCD}}>0$. Let $\mathsf{Sparse}(\rho_1):=\{x\in\R^n:|\supp x|\le\rho_1n\}$ be the set of vectors with at most $\rho_1n$ nonzero coordinates. The sets of \emph{compressible} and \emph{incompressible} vectors are
\[
\Comp(\rho_1,\rho_2):=\big\{u\in\mathbb S^{n-1}:\dist(u,\mathsf{Sparse}(\rho_1))\le\rho_2\big\},\qquad\Incomp(\rho_1,\rho_2):=\mathbb S^{n-1}\setminus\Comp(\rho_1,\rho_2).
\]
The \emph{least common denominator} of $u\in \mathbb S^{n-1}$ is
\[
\LCD_{\alpha_{\mathrm{LCD}},\gamma}(u):=\inf\big\{q>0:\ \dist(qu,\Z^n)<\min(\gamma q,\alpha_{\mathrm{LCD}}\sqrt n)\big\}.
\]
When these parameters are fixed, we omit them from the notation and write $\Comp$, $\Incomp$ and $\LCD(u)$. By definition $\dist(qu,\Z^n)\ge\min(\gamma q,\alpha_{\mathrm{LCD}}\sqrt n)$ whenever $0<q<\LCD(u)$. By Dirichlet's simultaneous approximation theorem \cite[Chapter~II, Theorem~1A]{Sch80}, for every $\varepsilon>0$ there is an integer $q\ge1$ with $\dist(qu,\Z^n)<\varepsilon$, and therefore $\LCD(u)<\infty$.
\end{definition}

\subsection{The rectangular core}\label{sec:core}
For an $n\times n$ matrix $M$ we write
\[
M=\begin{pmatrix}A\\ X^{\mathsf T}\end{pmatrix},\qquad A\in\R^{(n-1)\times n},\quad X\in\R^n,
\]
and call $A$ the \emph{core} of $M$. Let $K_0\ge1$ and let $\xi$ be a random variable with $\E\xi=0$, $\E\xi^2=1$ and $\|\xi\|_{\psi_2}\le K_0$. Let $A$ be an $(n-1)\times n$ matrix with i.i.d.\ entries distributed as $\xi$. We write $\sigma_1\le\dots\le\sigma_{n-1}$ for its singular values, $v_1,\dots,v_{n-1}$ for corresponding right singular vectors, and, when $\sigma_1>0$, $v$ for a unit vector spanning $\ker A$ (defined up to sign). Put $d:=\lfloor n^{4/5}\rfloor$. We consider the following conditions on a deterministic $(n-1)\times n$ matrix $A$:
\begin{enumerate}[label=(H\arabic*)]
\item\label{H1} $\|A\|_{\mathrm{op}}\le C_0\sqrt n$;
\item\label{H2} $\sigma_{d+1}\ge c_0d/\sqrt n$;
\item\label{H3} $\|Au\|_2\ge c_0\sqrt n$ for every $u\in\Comp$;
\item\label{H4} $\|Au\|_2\ge c_1n/\LCD(u)$ for every $u\in\Incomp$ with $\LCD(u)\le e^{c_2n}$.
\end{enumerate}

\begin{lemma}\label{lem:core}
There are $\rho_1,\rho_2,\alpha_{\mathrm{LCD}},\gamma,c_0,c_1,c_2,C_0>0$ depending only on $K_0$ such that the following hold, where $c,C$ also depend only on $K_0$.
\begin{enumerate}[label=(\alph*)]
\item $A$ satisfies \ref{H1}--\ref{H4} with probability at least $1-e^{-cn}$.
\item $\Prob(\sqrt n\,\sigma_1\le r)\le Cr^2+e^{-cn}$ for all $r\ge0$.
\item $\Prob(\sigma_k<c_0k/\sqrt n)\le e^{-k^2/8}+2e^{-cn}$ for all $k\ge1$.
\end{enumerate}
Suppose moreover that $\xi$ is a Rademacher variable. There are absolute constants $c_3,C>0$ and, for each fixed $\zeta\in(0,1/10)$, a constant $C_\zeta>0$ such that the following two conclusions hold simultaneously with probability at least $1-n^{-1281}$ for all sufficiently large $n$:
\begin{enumerate}[label=(\alph*),resume]
\item every unit vector $u$ with $\|Au\|_2<1$ satisfies $\|u\|_\infty\le Cn^{-c_3}$;
\item $\sigma_k\le C_\zeta k/\sqrt n$ for all $n^\zeta\le k\le n^{1/2}$.
\end{enumerate}
\end{lemma}

From now on we fix $\rho_1,\rho_2,\alpha_{\mathrm{LCD}},\gamma$ as in Lemma~\ref{lem:core}.

\begin{proof}
All parts are known, and we only give references. For (a), we show that each of \ref{H1}--\ref{H4} fails with probability at most $e^{-cn}$. \ref{H1} holds by \cite[Lemma~2.4]{RV08}. \ref{H2} follows from \cite[Theorem~6.3]{SSS25} with $k=d+1$, since $e^{-(d+1)^2/8}\le e^{-n}$. \ref{H3} is \cite[Lemma~2.6]{RV09} applied to $A$. For \ref{H4}, \cite[Lemma~4.8]{RV09} with codimension one shows that for each level set $S_D=\{u\in\Incomp:D\le\LCD(u)<2D\}$ with $D\le e^{c_2n}$ one has $\inf_{u\in S_D}\|Au\|_2\ge c_1n/D$ with probability at least $1-2e^{-n}$, and a union bound over dyadic $D$ gives \ref{H4}. Part~(b) is \cite[Theorem~1.1]{RV09} applied to $A^{\mathsf T}$. Part~(c) is \cite[Theorem~6.3]{SSS25}. Part~(d) is \cite[Lemma~7.5]{SSS25}. For (e), let $s_1\le\dots\le s_n$ be the singular values of the $n\times n$ matrix obtained by appending an independent row to $A$. The hard-edge rigidity estimate \cite[(2.11)]{AEK17}, applied to its normalized Gram matrix, bounds $s_{k+1}$, and the interlacing inequality $\sigma_k(A)\le s_{k+1}$ gives (e); see also \cite[Lemma~3.1]{Wan22}.
\end{proof}

We apply Lemma~\ref{lem:core} to $\xi=(\varepsilon+\tau g)/\sqrt{1+\tau^2}$ with $\tau\in[0,1]$, where $\varepsilon$ is a Rademacher variable and $g\sim N(0,1)$ is independent of $\varepsilon$.

\begin{lemma}[{\cite[Lemma~5.1]{SSS25}}]\label{lem:sss51}
Let $M$ be an $n\times n$ matrix with independent copies of $\xi$ as entries, and let $A$ be its first $n-1$ rows. Let $\cE$ be an event determined by $A$, let $0<x\le1$ and $\delta\in[x^{3/4},1]$. Then
\[
\Prob\big(\sqrt n\,\smin(M)\le x,\ \sqrt n\,\sigma_1(A)\ge\delta,\ \cE\big)\le Cn\frac{x}{\delta}\,\Prob(\cE)+e^{-cn}.
\]
\end{lemma}

\begin{lemma}[{\cite[Theorem~1.3]{TV10}}]\label{lem:tv}
There are absolute constants $c_{\mathrm{TV}},C>0$ such that $\mathcal P_\sB(x)\le1-e^{-x-x^2/2}+Cn^{-c_{\mathrm{TV}}}$ for all $x\ge0$.
\end{lemma}

\begin{proof}
\cite[Theorem~1.3]{TV10} gives $\Prob(n\,\smin(\sB)^2\le s)=\int_0^s\frac{1+\sqrt y}{2\sqrt y}e^{-y/2-\sqrt y}\,\mathrm{d}y+O(n^{-c_{\mathrm{TV}}})$ uniformly in $s\ge0$. The integral equals $1-e^{-s/2-\sqrt s}$; take $s=x^2$.
\end{proof}

The next lemma shows that a vector nearly annihilated by $A$ stays far from $\pi\Z^n$ unless it is exponentially long. In other words, $A$ has no approximate null vectors with arithmetic structure. Put $c_4:=\tfrac12\min(c_0,\pi c_1)$ and $c_5:=\min(\gamma,\pi\alpha_{\mathrm{LCD}})$.

\begin{lemma}\label{lem:arith}
Let $A$ satisfy \ref{H3} and \ref{H4}, and let $y\in\R^n$ satisfy $1\le\|y\|_2\le\pi e^{c_2n}$ and $\|Ay\|_2\le c_4\sqrt n\min(\|y\|_2,\sqrt n)$. Then $\dist(y,\pi\Z^n)\ge c_5\min(\|y\|_2,\sqrt n)$.

In particular, let $v$ span $\ker A$, let $w\perp v$ and $|\theta|\ge1$, and assume $\|\theta v+w\|_2\le\pi e^{c_2n}$ and $\|Aw\|_2\le c_4\sqrt n\min(|\theta|,\sqrt n)$. Then $\dist(\theta v+w,\pi\Z^n)\ge c_5\min(|\theta|,\sqrt n)$.
\end{lemma}

\begin{proof}
Let $u=y/\|y\|_2$. Then $\|Au\|_2\le c_4\sqrt n<c_0\sqrt n$, and hence $u\in\Incomp$ by \ref{H3}. Suppose that $\dist(y,\pi\Z^n)<c_5\min(\|y\|_2,\sqrt n)$ and put $q=\|y\|_2/\pi$. Then
\[
\dist(qu,\Z^n)=\pi^{-1}\dist(y,\pi\Z^n)<\pi^{-1}c_5\min(\|y\|_2,\sqrt n)\le\min(\gamma q,\alpha_{\mathrm{LCD}}\sqrt n),
\]
where the last inequality follows from the definition of $c_5$. Hence $\LCD(u)\le q\le e^{c_2n}$. By \ref{H4}, $\|Au\|_2\ge c_1n/q$, that is $\|Ay\|_2\ge\pi c_1n$. This contradicts $\|Ay\|_2\le c_4n<\pi c_1n$. For the second statement take $y=\theta v+w$; then $\|y\|_2\ge|\theta|$ and $Ay=Aw$.
\end{proof}

Now let $A$ be a deterministic $(n-1)\times n$ matrix with $\sigma_1>0$. For $X\in\R^n$ put
\[
Z:=\ip vX,\qquad Y_j:=\ip{v_j}X.
\]
For $0\le s<\sigma_1$ define
\begin{equation}\label{eq:chi-W}
\begin{gathered}
Q_s:=\sum_{j}\frac{v_jv_j^{\mathsf T}}{\sigma_j^2-s^2},\qquad
\chi_s(X):=\big(1+X^{\mathsf T}Q_sX\big)^{1/2},\qquad
T_s:=1+\tr Q_s,\\
W_s(X):=\Big(1+\sum_j\frac{\sigma_j^2Y_j^2}{(\sigma_j^2-s^2)^2}\Big)^{-1}.
\end{gathered}
\end{equation}
Thus $\chi_s^2=1+\sum_jY_j^2/(\sigma_j^2-s^2)$.
The next lemma characterizes $\smin(M)$ through the equation $|Z|=s\chi_s$.

\begin{lemma}\label{lem:schur}
Let $0\le t<\sigma_1$.
\begin{enumerate}[label=(\alph*)]
\item $\smin(M)\le t$ if and only if $|Z|\le t\chi_t(X)$.
\item If $|Z|\le t\chi_t(X)$, then $\smin(M)$ is a simple singular value of $M$, and it is the unique $s\in[0,t]$ with $|Z|=s\chi_s(X)$.
\end{enumerate}
\end{lemma}

\begin{proof}
(a) Write
\[
MM^{\mathsf T}-t^2 I
=\begin{pmatrix}AA^{\mathsf T}-t^2I&AX\\X^{\mathsf T}A^{\mathsf T}&\|X\|_2^2-t^2\end{pmatrix}.
\]
The upper-left block is positive definite, with Schur complement
\[
\|X\|_2^2-t^2-\sum_j\frac{\sigma_j^2Y_j^2}{\sigma_j^2-t^2}
=Z^2-t^2\chi_t^2 .
\]
Thus $MM^{\mathsf T}-t^2I$ is positive definite exactly when $|Z|>t\chi_t$, proving (a).

(b) The map $s\mapsto s\chi_s$ is continuous and strictly increasing on $[0,\sigma_1)$ and vanishes at $0$. Let $s_*\in[0,t]$ be the solution of $s_*\chi_{s_*}=|Z|$. By (a), $\smin(M)\le s$ if and only if $s\ge s_*$, for every $s\in[0,t]$; hence $\smin(M)=s_*$. By interlacing, the second smallest singular value of $M$ is at least $\sigma_1>t$.
\end{proof}

We now state a high-frequency estimate. It shows that the characteristic function of $\ip vX$, weighted by the functions of $\chi_s(X)$ that appear there, is exponentially small at high frequencies. Its proof is given in Section~\ref{sec:high}.

\begin{proposition}\label{prop:high}
Let $\eta\in(0,1/40]$ and $C_1\ge1$. There are $c,c_*>0$, depending only on $\eta$, $C_1$ and the constants of \ref{H1}--\ref{H4}, such that the following holds for sufficiently large $n$. Let $A$ satisfy \ref{H1}--\ref{H4} and $\sigma_1\ge n^{-C_1}$, and let $\chi_s$ be as in \eqref{eq:chi-W}. Let $X=X_0+\tau g$ with $\tau\in[0,1]$, where $X_0$ is a Rademacher vector and $g\sim N(0,I_n)$ is independent of $X_0$. Then for $0\le s\le\sigma_1/2$, $|r|\le n^{1/2+\eta}$ and $\sqrt n\le|\theta|\le e^{c_*n}$,
\[
\big|\E_X\big[e^{\mathbf{i}\theta\ip vX}\Psi(\chi_s(X))\big]\big|\le e^{-cn}\qquad\text{for }\Psi(\chi)\in\big\{\cos(r\chi),\ \sin(r\chi),\ \tfrac{\cos(r\chi)}\chi,\ \tfrac{\sin(r\chi)}\chi,\ \chi^{-2}\big\}.
\]
\end{proposition}

\subsection{The last-row weight}\label{sec:row-weight}
Let $P(\sB)$ be the orthogonal projection onto the left singular space of $\sB$ for $\smin(\sB)$, and put $p_i:=P(\sB)_{ii}/\tr P(\sB)$ for $1\le i\le n$. Then $p_i\ge0$ and $\sum_ip_i=1$, and permuting the rows of $\sB$ permutes $(p_i)$ in the same way. For $x\ge0$ and $t=x/\sqrt n$, row exchangeability gives
\begin{equation}\label{eq:exchange}
\mathcal P_\sB(x)=\E_\sB\Big[\sum_{i=1}^np_i\,\one\{\smin(\sB)\le t\}\Big]=n\,\E_\sB\big[p_n\one\{\smin(\sB)\le t\}\big].
\end{equation}
We also need a bound relating $p_n$ to the linear forms $\ip wX$. Let $w$ be a unit vector, and write $P=P(\sB)$ and $s=\smin(\sB)$. Since the last row of $\sB$ is $X$, we have
\[
\sB w=(Aw,0)+\ip wX\,e_n .
\]
We apply $P$ and take norms. Since $P$ projects onto the left singular space for $s$, we have $\|P\sB\|_{\mathrm{op}}=s$. Moreover, $\|Pe_n\|_2^2=P_{nn}=p_n\tr P\ge p_n$. Hence
\begin{equation}\label{eq:project-last}
 \sqrt{p_n}\,|\ip wX|\le|\ip wX|\,\|Pe_n\|_2=\|P\sB w-P(Aw,0)\|_2\le s+\|Aw\|_2 .
\end{equation}

If $\smin(\sB)$ is simple with unit left singular vector $u=(u_A,u_n)\in\R^{n-1}\times\R$, then $P(\sB)=uu^{\mathsf T}$ and $p_n=u_n^2$. The next lemma computes $u_n^2$ in terms of $X$, with $M=\sB$.

\begin{lemma}\label{lem:weight}
Let $0\le t<\sigma_1$ and $|Z|\le t\chi_t(X)$, and let $u=(u_A,u_n)\in\R^{n-1}\times\R$ be a unit left singular vector of $M$ for its least singular value $\smin(M)$. Then $u_n^2=W_{\smin(M)}(X)$. Moreover, for $0\le s<\sigma_1$,
\begin{equation}\label{eq:jacobian-cancel}
W_s^{-1}=\chi_s^2+s\chi_s\,\partial_s\chi_s\ge\chi_s^2,\qquad W_0=\chi_0^{-2},\qquad W_s\,\partial_s(s\chi_s)=\chi_s^{-1},
\end{equation}
and $s\mapsto W_s$ is nonincreasing.
\end{lemma}

\begin{proof}
Write $s=\smin(M)$. By Lemma~\ref{lem:schur}(b), $s\le t<\sigma_1$. The first block of $MM^{\mathsf T}u=s^2u$ gives $(AA^{\mathsf T}-s^2I)u_A=-u_nAX$. In the left singular basis of $A$,
\[
 \|u_A\|_2^2=u_n^2\|(AA^{\mathsf T}-s^2I)^{-1}AX\|_2^2
            =u_n^2\sum_j\frac{\sigma_j^2Y_j^2}{(\sigma_j^2-s^2)^2}.
\]
Since $\|u_A\|_2^2+u_n^2=1$, we get $u_n^2=W_{\smin(M)}(X)$. Next, $2\chi_s\partial_s\chi_s=\sum_j2sY_j^2(\sigma_j^2-s^2)^{-2}$, and hence
\[
\chi_s^2+s\chi_s\partial_s\chi_s=1+\sum_jY_j^2\frac{(\sigma_j^2-s^2)+s^2}{(\sigma_j^2-s^2)^2}=W_s^{-1},
\]
and $\partial_s(s\chi_s)=\chi_s+s\partial_s\chi_s=W_s^{-1}\chi_s^{-1}$. The remaining claims are immediate.
\end{proof}

\subsection{Small singular values on compressible vectors}
\begin{lemma}\label{lem:compressible-tail}
There are absolute constants $\delta_*,\nu_*,\eta>0$ such that, for all sufficiently large $n$, $0<\delta_1\le\delta_*$, $0<\delta_2\le\nu_*$ and $0\le r\le1$,
\[
 \Prob\Big(\inf_{w\in\Comp(\delta_1,\delta_2)}\|\sB w\|_2\le r\Big)
 \le n(n-1)2^{-n}+(r+2^{-n})e^{-\eta n}.
\]
\end{lemma}
\begin{proof}
Let $\delta_0,\rho_0,\eta>0$ be the constants of \cite[Theorem~1.5]{JSS21} for $\xi$ uniform on $\{-1,1\}$. Let $\mathsf{Cons}(\delta_0,\rho_0)$ be the set of unit vectors $w$ for which there is $\lambda\in\R$ with $|w_i-\lambda|\le\rho_0/\sqrt n$ for at least $(1-\delta_0)n$ indices $i$ \cite[Definition~3.1]{JSS21}. That theorem states that, for all large $n$ and $0\le t\le1$,
\begin{equation}\label{eq:jss}
\Prob\Big(\inf_{w\in\mathsf{Cons}(\delta_0,\rho_0)}\|\sB w\|_2\le t\Big)\le n\,\Prob(\sB e_1=0)+\binom n2\sum_\pm\Prob\big(\sB(e_1\pm e_2)=0\big)+\Big(t+\Prob\big(\sB(e_1-e_2)=0\big)\Big)e^{-\eta n}.
\end{equation}
Since $\sB e_1\neq0$ and $\Prob(\sB(e_1\pm e_2)=0)=2^{-n}$, the right-hand side of \eqref{eq:jss} equals $n(n-1)2^{-n}+(t+2^{-n})e^{-\eta n}$.

Put $\delta_*:=\delta_0/2$ and $\nu_*:=\rho_0\sqrt{\delta_0/2}$. It remains to show that $\Comp(\delta_1,\delta_2)\subset\mathsf{Cons}(\delta_0,\rho_0)$. Let $w\in\Comp(\delta_1,\delta_2)$. There is a set $I$ with $|I|\le\delta_1n\le\delta_0n/2$ and $\sum_{i\notin I}w_i^2\le\delta_2^2$. Each $i\notin I$ with $|w_i|>\rho_0/\sqrt n$ contributes more than $\rho_0^2/n$ to this sum, and hence
\[
 \#\{i\notin I:\ |w_i|>\rho_0/\sqrt n\}\le\frac{n\delta_2^2}{\rho_0^2}\le\frac{\delta_0n}2 .
\]
Thus $|w_i|\le\rho_0/\sqrt n$ for at least $(1-\delta_0)n$ indices, and therefore $w\in\mathsf{Cons}(\delta_0,\rho_0)$ with $\lambda=0$. Taking $t=r$ proves the lemma.
\end{proof}

\section{Small scales}\label{sec:small}

\begin{proposition}\label{prop:small}
There are absolute constants $C>0$ and $\alpha\in(0,1)$ such that, with $b_n=2^{-n+Cn^{1-\alpha}}$, uniformly for $0\le x\le n^{-100}$,
\[
 \mathcal P_\sB(x)\le\Big(1-\frac1{2n}+o(n^{-1})\Big)\max\{x,b_n\}.
\]
\end{proposition}

We first compute the slope at the reference scale $x_0=n^{-200}$, and then we transfer it to all $b_n\le x\le n^{-100}$. The proof of Proposition~\ref{prop:small} is given at the end of this section.

\subsection{The slope at the reference scale}\label{sec:reference-slope}

\begin{lemma}\label{lem:reference-slope}
For $x_0=n^{-200}$,
\begin{equation}\label{rate:eq:input}
 \frac{\mathcal P_\sB(x_0)}{x_0}\le1-\frac1{2n}+o(n^{-1}).
\end{equation}
\end{lemma}

For the proof put $t_0:=x_0/\sqrt n$, $\tau:=n^{-50}$ and $\sB_\tau:=\sB+\tau \sG'$, where $\sG'$ is an independent standard Gaussian matrix. Write $\mathcal P_\tau(z):=\Prob(\sqrt n\,\smin(\sB_\tau)\le z)$. For $\mathcal M\in\{\sB,\sB_\tau\}$ let $A$ be its first $n-1$ rows and $X$ its last row.

\begin{definition}\label{def:good-core}
$A$ is a \emph{good core} if it satisfies \ref{H1}--\ref{H4} and $\sqrt n\,\sigma_1(A)\ge n^{-5}$.
\end{definition}

For $v\in \mathbb S^{n-1}$ let $p_v$ be the density of $\ip v{X_\tau}$, where $X_\tau=X+\tau g$ is the last row of $\sB_\tau$. The ratio $p_v(0)/\varphi(0)$ compares this density at $0$ with the standard Gaussian density $\varphi(0)=(2\pi)^{-1/2}$. We also put
\[
\cS:=\big\{v\in\Incomp:\ \LCD(v)>n^2/\tau\big\},\qquad \mathfrak r_n:=\frac{\E_{\gamma}\sqrt{n+\gamma^2}+\tau\sqrt n}{\E_{\chi_n}\chi_n},\quad \gamma\sim N(0,1).
\]
Here, as in the introduction, $\chi_n$ is the Euclidean norm of a standard Gaussian vector in $\R^n$ and $a_n:=\E_{\chi_n}\chi_n/\sqrt n$.

We first state three estimates, then prove them in turn, and finally combine them to prove Lemma~\ref{lem:reference-slope}.

\begin{lemma}\label{lem:smoothing}
$|\mathcal P_\tau(x_0)-\mathcal P_\sB(x_0)|=o(x_0/n)$.
\end{lemma}

\begin{lemma}\label{lem:coarea-bound}
We have
\[
\mathcal P_\tau(x_0)\le x_0\,a_n\,e^{x_0 n^{101}}\,\mathfrak r_n^{\,n}\int_\cS\Big(\frac{p_v(0)}{\varphi(0)}\Big)^nd\nu(v)+e^{-cn}.
\]
\end{lemma}

\begin{lemma}\label{lem:spherical}
We have
\[
\int_\cS\Big(\frac{p_v(0)}{\varphi(0)}\Big)^nd\nu(v)\le\exp\Big(-\frac34+\frac1{4n}+o\Big(\frac1n\Big)\Big).
\]
\end{lemma}

\subsubsection{Removing the smoothing}\label{sec:smoothing}

Lemma~\ref{lem:smoothing} follows from two estimates. The first shows that cores with a small gap $\sigma_1(A)$ contribute little. The second shows that for good cores, the conditional probability $\Prob_X(\smin\le t_0)$ is given, up to a small error, by a Fourier integral that is stable under the perturbation $\sB\to \sB_\tau$.

\begin{lemma}\label{lem:gap}
Let $\mathcal M\in\{\sB,\sB_\tau\}$ and let $A$ be the $(n-1)\times n$ matrix formed by the first $n-1$ rows of $\mathcal M$, with smallest singular value $\sigma_1(A)$. Then
\[
\Prob\big(\sqrt n\,\smin(\mathcal M)\le x_0,\ \sqrt n\,\sigma_1(A)<3n^{-5}\big)\le Cx_0 n^{-4}+e^{-cn},
\]
and $\Prob(A\text{ violates \ref{H1}--\ref{H4}})\le e^{-cn}$.
\end{lemma}

\begin{lemma}\label{lem:fourier-rep}
For $\mathcal M\in\{\sB,\sB_\tau\}$ and every good core $A$,
\[
\Big|\Prob_X\big(\smin(\mathcal M)\le t_0\big)-\frac{t_0}\pi\int_{-n^9}^{n^9}\E_X\big[\chi_0(X)e^{\mathbf{i}\theta Z}\big]\mathrm{d}\theta\Big|=o\Big(\frac{x_0}n\Big),
\]
where $o(x_0/n)$ is uniform in $A$.
\end{lemma}

We first deduce Lemma~\ref{lem:smoothing} from these two lemmas, and prove them afterwards.

\begin{proof}[Proof of Lemma~\ref{lem:smoothing} assuming Lemmas~\ref{lem:gap} and~\ref{lem:fourier-rep}]
Write $A_\tau=A+\tau G'_A$ and $X_\tau=X+\tau g$ under the natural coupling, where $G'_A$ and $g^{\mathsf T}$ are the first $n-1$ rows and the last row of $\sG'$. Let $\mathcal G$ be the event that both cores $A,A_\tau$ are good and $\|G'_A\|_{\mathrm{op}}\le3\sqrt n$. On the event that both cores satisfy \ref{H1}--\ref{H4} and $\|G'_A\|_{\mathrm{op}}\le3\sqrt n$, Weyl's inequality gives
\[
 |\sigma_1(A)-\sigma_1(A_\tau)|\le3\tau\sqrt n .
\]
Thus if either core violates the gap condition in Definition~\ref{def:good-core}, both satisfy $\sqrt n\,\sigma_1<3n^{-5}$. By Lemma~\ref{lem:gap} and the Gaussian norm tail, for $\mathcal M=\sB,\sB_\tau$,
\[
 \Prob\big(\sqrt n\,\smin(\mathcal M)\le x_0,\ \mathcal G^c\big)
 \le Cx_0 n^{-4}+e^{-cn}.
\]

On $\mathcal G$, choose unit kernel vectors $v,v_\tau$ with $\ip v{v_\tau}\ge0$. Since $Av_\tau=(A-A_\tau)v_\tau$ and $\sigma_1(A)\ge n^{-11/2}$,
\[
 \|v_\tau-v\|_2\le\sqrt2\|(I-vv^{\mathsf T})v_\tau\|_2
 \le\sqrt2\,\frac{\|A_\tau-A\|_{\mathrm{op}}}{\sigma_1(A)}
 \le C\tau n^6.
\]
For the pseudoinverses $A^+,A_\tau^+$, the identities $AA^+=I_{n-1}$, $A_\tau^+A_\tau=I-v_\tau v_\tau^{\mathsf T}$ and $v^{\mathsf T}A^+=0$ give
\[
 A_\tau^+-A^+=A_\tau^+(A-A_\tau)A^+
             -v_\tau(v_\tau-v)^{\mathsf T}A^+ .
\]
Since both pseudoinverses have norm at most $n^{11/2}$, it follows that $\|A_\tau^+-A^+\|_{\mathrm{op}}\le C\tau n^{23/2}$.

Since $Q_0=A^+(A^+)^{\mathsf T}$, we have $\chi_0(X)=\|(1,(A^+)^{\mathsf T}X)\|_2$. With $\chi_0^{(\tau)}$ defined for $A_\tau$, the triangle inequality and $\E_{X,g}\|X_\tau\|_2\le C\sqrt n$ yield
\[
\begin{aligned}
\E_{X,g}|\chi_0^{(\tau)}(X_\tau)-\chi_0(X)|
 &\le \|A_\tau^+-A^+\|_{\mathrm{op}}\E_{X,g}\|X_\tau\|_2
       +\|A^+\|_{\mathrm{op}}\tau\E_g\|g\|_2
 \le C\tau n^{12},\\
\E_{X,g}|\ip{v_\tau}{X_\tau}-\ip vX|
 &\le\|v_\tau-v\|_2\,\E_{X,g}\|X_\tau\|_2+\tau\E_g\|g\|_2
 \le C\tau n^{13/2}.
\end{aligned}
\]
As $\chi_0(X)\le2n^6$, for $|\theta|\le n^9$ we obtain
\[
\left|\E_{X,g}[\chi_0^{(\tau)}(X_\tau)e^{\mathbf i\theta\ip{v_\tau}{X_\tau}}]
-\E_X[\chi_0(X)e^{\mathbf i\theta\ip vX}]\right|
\le C\tau n^{12}+Cn^6|\theta|\tau n^{13/2}\le C\tau n^{22}.
\]
Hence the two main terms in Lemma~\ref{lem:fourier-rep} differ by at most $Ct_0 n^9\tau n^{22}\le Cx_0 n^{-19}$ on $\mathcal G$. Adding the Fourier errors and the contribution on $\mathcal G^c$ proves the lemma, since $e^{-cn}=o(x_0 n^{-4})$.
\end{proof}

\begin{proof}[Proof of Lemma~\ref{lem:gap}]
The second claim follows from Lemma~\ref{lem:core}(a) applied to $A/\sqrt{1+\tau^2}$, with $\tau=0$ if $\mathcal M=\sB$. Multiplication by $\sqrt{1+\tau^2}\in[1,\sqrt2]$ preserves \ref{H2}--\ref{H4}, and it preserves \ref{H1} if $C_0$ is taken twice as large as in Lemma~\ref{lem:core}. For the first claim we split according to the size of $\sigma_1(A)$. When the gap is very small, Lemma~\ref{lem:core}(b) gives
\[
\Prob\big(\sqrt n\sigma_1\le x_0^{3/4}\big)\le Cx_0^{3/2}+e^{-cn}\le Cx_0 n^{-100}+e^{-cn}.
\]

For larger gaps we use dyadic ranges. Let $r_k=2^kx_0^{3/4}$ for $k\ge0$ with $r_k<3n^{-5}$. Since $x_0=n^{-200}$, there are $O(\log n)$ such $k$. Lemma~\ref{lem:sss51} with $\cE_k=\{\sqrt n\sigma_1<2r_k\}$ and $\delta=r_k$ gives
\[
\Prob\big(\sqrt n\smin(\mathcal M)\le x_0,\ r_k\le\sqrt n\sigma_1<2r_k\big)\le Cn\frac{x_0}{r_k}\big(Cr_k^2+e^{-cn}\big)+e^{-cn}\le Cnx_0r_k+e^{-cn}.
\]
Summing the geometric series over $k$ gives at most $Cnx_0\cdot n^{-5}+e^{-cn}$. For $\sB_\tau$ we apply these results to $\sB_\tau/\sqrt{1+\tau^2}$, which only changes constants.
\end{proof}

\begin{proof}[Proof of Lemma~\ref{lem:fourier-rep}]
Since $t_0=x_0/\sqrt n<\sigma_1/2$, Lemma~\ref{lem:schur} gives $\Prob_X(\smin(\mathcal M)\le t_0)=\E_X\one\{|Z|\le a\}$, where $a:=t_0\chi_{t_0}(X)$. With $L=n^{1+1/100}/x_0$, Lemma~\ref{lem:bs} and Fourier inversion yield
\begin{equation}\label{eq:fourier-x0}
\E_X f_-^{(a)}(Z)\le\Prob_X(\smin(\mathcal M)\le t_0)\le\E_Xf_+^{(a)}(Z),\qquad
\E_X f_\pm^{(a)}(Z)=\frac1{2\pi}\int_{-L}^L
 \E_X[\widehat{f_\pm^{(a)}}(\theta)e^{\mathbf i\theta Z}]\,\mathrm d\theta .
\end{equation}
For $n^9\le|\theta|\le L$, use Proposition~\ref{prop:high} with $r=\theta t_0$, $\eta=1/100$ and $C_1=6$. This is allowed since $|r|\le n^{1/2+1/100}$, $\sigma_1\ge n^{-11/2}$ and $L=n^{201+1/100}$ is polynomial in $n$. The sine and cosine expectations in Lemma~\ref{lem:bs} are each at most $e^{-cn}$ in modulus. Consequently, this part of the integral in \eqref{eq:fourier-x0} is bounded in modulus by
\[
 C e^{-cn}\int_{n^9\le|\theta|\le L}(|\theta|^{-1}+L^{-1})\,\mathrm d\theta
 \le e^{-c'n}.
\]

For $|\theta|\le n^9$, the definitions of $\chi_{t_0},\chi_0$ give
\[
 \chi_{t_0}^2\le1+2n^{11}\|X\|_2^2,\qquad
 0\le\chi_{t_0}-\chi_0\le\frac{2t_0^2\|X\|_2^2}{\sigma_1^4}.
\]
In particular $\E_X\chi_{t_0}^k\le C_kn^{6k}$ for $k=1,2,3$ and $\E_X|\chi_{t_0}-\chi_0|\le Cx_0^2n^{22}$, since $\E_X\|X\|_2^k\le C_kn^{k/2}$. Taylor expansion in the formula of Lemma~\ref{lem:bs} now gives
\[
 \widehat{f_\pm^{(a)}}(\theta)=2t_0\chi_0\pm c_L(\theta)+\mathcal T_\pm(\theta),
 \qquad
 |\mathcal T_\pm(\theta)|\le
 C\big(t_0|\chi_{t_0}-\chi_0|+\theta^2a^3+L^{-1}(|\theta|a+\theta^2a^2)\big).
\]
Using the preceding moment estimates, $a=t_0\chi_{t_0}$ and $L^{-1}=x_0 n^{-1-1/100}$,
\[
 \int_{|\theta|\le n^9}\E_X|\mathcal T_\pm(\theta)|\,\mathrm d\theta
 \le Cx_0^2n^{50}=o(x_0 n^{-1-1/100}).
\]
Finally, Lemmas~\ref{lem:arith} and~\ref{lem:cos}(a) with $w=0$ imply $\int_{|\theta|\le n^9}|\E_Xe^{\mathbf i\theta Z}|\,\mathrm d\theta\le C$. Hence the term $\pm c_L$ contributes $O(L^{-1})$. Inserting these estimates into both Fourier bounds gives the claimed approximation with error $O(x_0n^{-1-1/100})=o(x_0/n)$.
\end{proof}

\subsubsection{The coarea bound}\label{sec:coarea-bound}

The proof uses the following change of variables.

\begin{lemma}\label{lem:coarea}
For $v\in \mathbb S^{n-1}$ let $O_v\in\R^{n\times(n-1)}$ have orthonormal columns spanning $v^\perp$ (a \emph{frame} of $v^\perp$), depending smoothly on $v$ outside a null set. For $Y\in\R^{n\times(n-1)}$ of rank $n-1$ let $u(Y)$ be the unit normal to its column space with $\det[Y,u(Y)]>0$, and put
\[
\Phi(v,Y,s):=YO_v^{\mathsf T}+s\,u(Y)v^{\mathsf T},\qquad \Omega:=\{(v,Y,s):|s|<\smin(Y)\}.
\]
\begin{enumerate}[label=(\alph*)]
\item The singular values of $\Phi(v,Y,s)$ are those of $Y$ together with $|s|$. On $\Omega$, $\smin(\Phi)=|s|$ with right singular vectors $\pm v$.
\item If $M$ is a random $n\times n$ matrix with density $\rho$, then for every measurable $F\ge0$,
\[
\E F(M)=\frac12\int_\Omega F\big(\Phi(v,Y,s)\big)\,\rho\big(\Phi(v,Y,s)\big)\,J(Y,s)\,\mathrm{d}s\,\mathrm{d}Y\,\mathrm{d}S(v),
\]
where $\mathrm{d}S$ is the surface measure on $\mathbb S^{n-1}$ and
\begin{equation}\label{eq:J-def}
J(Y,s):=\frac{|\det(Y^{\mathsf T}Y-s^2I_{n-1})|}{\det(Y^{\mathsf T}Y)^{1/2}}\le\det(Y^{\mathsf T}Y)^{1/2}.
\end{equation}
\end{enumerate}
\end{lemma}

\begin{proof}
(a) Since $Y^{\mathsf T}u(Y)=0$ and $O_v^{\mathsf T}v=0$, we have $\Phi^{\mathsf T}\Phi=O_vY^{\mathsf T}YO_v^{\mathsf T}+s^2vv^{\mathsf T}$.

(b) If $\smin(M)$ is simple with right singular vectors $\pm v_*$, then by (a) every preimage in $\Omega$ has $v=\pm v_*$, and $Y=MO_v$ and $s\,u(Y)=Mv$ are then determined. Matrices with a multiple smallest singular value form a null set. Hence $\Phi|_\Omega$ is two-to-one onto $\R^{n\times n}$ up to null sets. By the area formula it suffices to show that the Jacobian of $\Phi$ with respect to $\mathrm{d}S(v)\,\mathrm{d}Y\,\mathrm{d}s$ and Lebesgue measure on $\R^{n\times n}$ equals $J(Y,s)$.

Changing the frame $O_v$ or replacing $M$ by $MQ^{\mathsf T}$ for a fixed $Q\in O(n)$ composes $\Phi$ with isometries, and hence we may assume $v=e_n$. Parametrize the sphere near $e_n$ by $v(w)=Ew+(1-|w|^2)^{1/2}e_n$, $w\in\R^{n-1}$, where $E:=[e_1,\dots,e_{n-1}]$. This map is isometric at $w=0$, and we choose the frame so that $O_{v(w)}=E-e_nw^{\mathsf T}+O(|w|^2)$. In the coordinates $(w,Y,s)\in\R^{n-1}\times\R^{n\times(n-1)}\times\R$, the map $\Phi$ goes from an open subset of $\R^{n^2}$ to $\R^{n\times n}\cong\R^{n^2}$, and we must compute $|\det\mathrm{d}\Phi|$ at $w=0$, where $\mathrm{d}\Phi$ is the linear map $(\mathrm{d}w,\mathrm{d}Y,\mathrm{d}s)\mapsto\mathrm{d}\Phi$ and matrices carry the Frobenius inner product. Write $u=u(Y)$. Differentiating $\Phi=YO_v^{\mathsf T}+s\,u\,v^{\mathsf T}$ gives
\[
\mathrm{d}\Phi=\mathrm{d}Y\,O_v^{\mathsf T}+Y\,\mathrm{d}O_v^{\mathsf T}+(u\,\mathrm{d}s+s\,\mathrm{d}u)\,v^{\mathsf T}+s\,u\,\mathrm{d}v^{\mathsf T}.
\]
At $w=0$ we have $O_v=E$, $v=e_n$, $\mathrm{d}O_v=-e_n\,\mathrm{d}w^{\mathsf T}$ and $\mathrm{d}v=E\,\mathrm{d}w$. Since $[E,e_n]=I_n$, the first $n-1$ columns of $\mathrm{d}\Phi$ are $\mathrm{d}\Phi\,E$ and the last column is $\mathrm{d}\Phi\,e_n$, and therefore
\[
\mathrm{d}\Phi=\big[\,\mathrm{d}Y+s\,u\,\mathrm{d}w^{\mathsf T},\ \ u\,\mathrm{d}s+s\,\mathrm{d}u-Y\,\mathrm{d}w\,\big].
\]
Let $W\in\R^{n\times(n-1)}$ have orthonormal columns spanning $u^\perp$, which is the column space of $Y$, and put $S:=W^{\mathsf T}Y$, so that $Y=WS$ and $S^{\mathsf T}S=Y^{\mathsf T}Y$. Differentiating $u^{\mathsf T}u=1$ and $Y^{\mathsf T}u=0$ gives $u^{\mathsf T}\mathrm{d}u=0$ and $W^{\mathsf T}\mathrm{d}u=-S^{-\mathsf T}\mathrm{d}Y^{\mathsf T}u$, respectively. Multiplying on the left by the orthogonal matrix $[u,W]^{\mathsf T}$ therefore gives
\begin{equation}\label{eq:dPhi-blocks}
[u,W]^{\mathsf T}\,\mathrm{d}\Phi=\begin{pmatrix}u^{\mathsf T}\mathrm{d}Y+s\,\mathrm{d}w^{\mathsf T}&\mathrm{d}s\\W^{\mathsf T}\mathrm{d}Y&-S\,\mathrm{d}w-s\,S^{-\mathsf T}\mathrm{d}Y^{\mathsf T}u\end{pmatrix}.
\end{equation}
We now write the Jacobian matrix in orthonormal coordinates. On the input side we record $\mathrm{d}Y$ by the pair $(\mathrm{d}Y^{\mathsf T}u,\,W^{\mathsf T}\mathrm{d}Y)$, and on the output side we record $\mathrm{d}\Phi$ by the four blocks of $[u,W]^{\mathsf T}\mathrm{d}\Phi$. Both are isometries, and thus they do not change $|\det\mathrm{d}\Phi|$. By \eqref{eq:dPhi-blocks}, the Jacobian matrix of $\Phi$ with respect to $(\mathrm{d}Y^{\mathsf T}u,\ \mathrm{d}w,\ W^{\mathsf T}\mathrm{d}Y,\ \mathrm{d}s)$ is
\[
\begin{pmatrix}I_{n-1}&s\,I_{n-1}&0&0\\-s\,S^{-\mathsf T}&-S&0&0\\0&0&I_{(n-1)^2}&0\\0&0&0&1\end{pmatrix}.
\]
It is block diagonal, and the Schur complement formula applied to its upper left $2\times2$ block gives
\[
|\det\mathrm{d}\Phi|=\big|\det(-S+s^2S^{-\mathsf T})\big|=\frac{|\det(S^{\mathsf T}S-s^2I_{n-1})|}{|\det S|},
\]
which is $J(Y,s)$. The inequality in \eqref{eq:J-def} holds because $0\le\sigma^2-s^2\le\sigma^2$ for every singular value $\sigma$ of $Y$ when $(v,Y,s)\in\Omega$.
\end{proof}

\begin{proof}[Proof of Lemma~\ref{lem:coarea-bound}]
On $\{\smin(\sB_\tau)\le t_0\}$, its least right singular vector $v_{\min}$ satisfies $\|A_\tau v_{\min}\|_2\le t_0$. If $A_\tau$ satisfies \ref{H3}--\ref{H4}, then $v_{\min}\in\Incomp$ and
\[
 \LCD(v_{\min})\ge\min(e^{c_2n},c_1n/t_0)>n^2/\tau.
\]
Thus the directions outside $\cS$ contribute at most $e^{-cn}$ by Lemma~\ref{lem:gap}.

The density of a row of $\sB_\tau$ is
\[
 p(z)=\E_\epsilon\big[(2\pi\tau^2)^{-n/2}e^{-\|z-\epsilon\|_2^2/(2\tau^2)}\big],
\]
where $\epsilon$ is a Rademacher vector. For $y\perp v$ and $h\in\R$, comparing the Gaussian densities before averaging gives
\[
 p(y+hv)\le p(y)e^{|h|\sqrt n/\tau^2},
\]
since $\|y+hv-\epsilon\|_2^2\ge\|y-\epsilon\|_2^2-2|h|\sqrt n$. In the coordinates of Lemma~\ref{lem:coarea}, the rows of $\Phi(v,Y,s)$ are $O_vY_i+su_i(Y)v$. By $\|u(Y)\|_1\le\sqrt n$, the joint density is bounded by
\[
 \prod_i p(O_vY_i+su_i(Y)v)
 \le e^{|s|n/\tau^2}\prod_i p(O_vY_i).
\]
Using the Jacobian bound $J(Y,s)\le\det(Y^{\mathsf T}Y)^{1/2}$ and integrating over $|s|\le t_0$ in the two-to-one parametrization, we obtain
\begin{equation}\label{eq:coarea-step}
 \mathcal P_\tau(x_0)\le
 t_0\,e^{x_0n^{101}}\int_{\cS}\int\det(Y^{\mathsf T}Y)^{1/2}
 \prod_i p(O_vY_i)\,\mathrm dY\,\mathrm dS(v)+e^{-cn},
\end{equation}
where $t_0n/\tau^2\le x_0n^{101}$.

For fixed $v$, the conditional distribution of $O_v^{\mathsf T}X_\tau$ given $\ip v{X_\tau}=0$ has density $q_v(y)=p(O_v y)/p_v(0)$. This conditional law is that of $O_v^{\mathsf T}\bar\epsilon+\tau\bar g$, with independent $\bar g\sim N(0,I_{n-1})$ and
\[
 \Prob(\bar\epsilon=\epsilon)=\frac{2^{-n}\varphi_\tau(\ip v\epsilon)}{p_v(0)}
 \qquad(\epsilon\in\{-1,1\}^n).
\]
Let $\mathbf Y$ have independent rows of density $q_v$. The inner integral in \eqref{eq:coarea-step} equals $p_v(0)^n\,\E\det(\mathbf Y^{\mathsf T}\mathbf Y)^{1/2}$. Appending an independent standard Gaussian column $\gamma'\in\R^n$ and applying Lemma~\ref{lem:vitale} to the resulting independent rows gives
\begin{equation}\label{eq:vitale-step}
\begin{aligned}
 \E_{\mathbf Y}\det(\mathbf Y^{\mathsf T}\mathbf Y)^{1/2}
 &=\sqrt{\pi/2}\,\E_{\mathbf Y,\gamma'}|\det[\mathbf Y,\gamma']|\\
 &\le\sqrt{\pi/2}\,\E_\sG|\det\sG|
 \left(\frac{\E_{\mathbf Y_1,\gamma'_1}\|(\mathbf Y_1,\gamma'_1)\|_2}{\E\chi_n}\right)^n\\
 &\le\sqrt{\pi/2}\,\E_\sG|\det\sG|\,\mathfrak r_n^{\,n}.
\end{aligned}
\end{equation}
The last step follows from $\|O_v^{\mathsf T}\bar\epsilon\|_2\le\sqrt n$ and the triangle inequality, giving $\E\|(\mathbf Y_1,\gamma'_1)\|_2\le\E_\gamma\sqrt{n+\gamma^2}+\tau\sqrt n$. Finally the Bartlett decomposition and the Gaussian radial moments give
\begin{equation}\label{eq:bartlett}
 |\mathbb S^{n-1}|\varphi(0)^n\sqrt{\pi/2}\,\E_\sG|\det\sG|
 =\sqrt2\,\frac{\Gamma((n+1)/2)}{\Gamma(n/2)}=\sqrt n\,a_n .
\end{equation}
Substituting \eqref{eq:vitale-step} and \eqref{eq:bartlett} in \eqref{eq:coarea-step} and using $t_0\sqrt n=x_0$ proves the lemma.
\end{proof}

\subsubsection{The spherical integral}\label{sec:spherical}

For $v\in \mathbb S^{n-1}$ write $\mu_k:=\sum_iv_i^k$, and fix $\gamma_0\in(0,1/4)$. We split $\cS$ according to the size of the coordinates of $v$:
\begin{gather*}
\cS_{\rm large}:=\{v\in\cS:\|v\|_\infty>n^{-\gamma_0}\},\qquad
\cS_{\rm mid}:=\Big\{v\in\cS:\frac{\log n}{\sqrt n}<\|v\|_\infty\le n^{-\gamma_0}\Big\},\\
\cS_{\rm flat}:=\Big\{v\in\cS:\|v\|_\infty\le\frac{\log n}{\sqrt n}\Big\}.
\end{gather*}
Lemma~\ref{lem:spherical} follows from the next two lemmas, because adding $o(1/n)$ to $\exp(-\frac34+\frac1{4n}+o(\frac1n))$ only changes the $o(1/n)$ term in the exponent.

\begin{lemma}\label{lem:sph-nonflat}
$\displaystyle\int_{\cS_{\rm large}\cup\,\cS_{\rm mid}}\Big(\frac{p_v(0)}{\varphi(0)}\Big)^nd\nu(v)=o\Big(\frac1n\Big)$.
\end{lemma}

\begin{lemma}\label{lem:sph-flat}
$\displaystyle\int_{\cS_{\rm flat}}\Big(\frac{p_v(0)}{\varphi(0)}\Big)^nd\nu(v)\le\exp\Big(-\frac34+\frac1{4n}+o\Big(\frac1n\Big)\Big)$.
\end{lemma}

Recall that $p_v$ is the density of $\ip v{X_\tau}=\ip vX+\tau\ip vg$. Here $X$ is a Rademacher vector and $\ip vg\sim N(0,1)$ is independent of $X$. Hence $\ip v{X_\tau}$ has characteristic function $e^{-\tau^2\theta^2/2}\prod_i\cos(\theta v_i)$, and Fourier inversion gives
\begin{equation}\label{eq:pv-fourier}
p_v(0)=\frac1{2\pi}\int_\R e^{-\tau^2\theta^2/2}\prod_i\cos(\theta v_i)\,\mathrm{d}\theta .
\end{equation}
Both lemmas use \eqref{eq:pv-fourier} and the tail bound of Lemma~\ref{lem:sph-tail}, proved in Appendix~\ref{app:sec5}.

\begin{proof}[Proof of Lemma~\ref{lem:sph-nonflat}]
For $v\in\cS_{\rm large}$ let $J=\{i:|v_i|>n^{-\gamma_0}\}$ and $\ell_J=\sum_{i\notin J}v_i^2$. Then $1\le|J|\le n^{2\gamma_0}$ and $\ell_J>\rho_2^2$ by incompressibility. Fix $i_0\in J$. For $|\theta|\le(\pi/2)n^{\gamma_0}$, bounding the cosine factors outside $J$ by $e^{-\theta^2 v_i^2/2}$ gives
\begin{equation}\label{eq:cos-J}
 \left|\prod_i\cos(\theta v_i)\right|\le
 |\cos(\theta v_{i_0})|e^{-\ell_J\theta^2/2}.
\end{equation}
By \eqref{eq:cos-J} on $|\theta|\le T:=(\pi/2)n^{\gamma_0}$ and \eqref{eq:tail} on $|\theta|\ge T$, \eqref{eq:pv-fourier} gives
\begin{equation}\label{eq:pv-J}
 p_v(0)\le\frac1{2\pi}\int_\R|\cos(\theta v_{i_0})|\,e^{-\ell_J\theta^2/2}\,\mathrm d\theta+Ce^{-cn^{2\gamma_0}}.
\end{equation}
Since $\sqrt{\ell_J/(2\pi)}\,e^{-\ell_J\theta^2/2}$ is the density of $N(0,1/\ell_J)$, the integral in \eqref{eq:pv-J} equals $\sqrt{2\pi}\,\ell_J^{-1/2}\E_\gamma|\cos(a\gamma)|$, where $a:=v_{i_0}\ell_J^{-1/2}$ and $\gamma\sim N(0,1)$. Dividing by $\varphi(0)=(2\pi)^{-1/2}$ gives
\[
 \frac{p_v(0)}{\varphi(0)}
 \le\ell_J^{-1/2}\E_\gamma|\cos(a\gamma)|+Ce^{-cn^{2\gamma_0}}.
\]
By Cauchy--Schwarz, $\E_\gamma|\cos(a\gamma)|\le((1+e^{-2a^2})/2)^{1/2}\le 1-ca^2$ for $|a|\le\rho_2^{-1}$. Since $|a|>n^{-\gamma_0}$, we obtain
\[
 \left(\frac{p_v(0)}{\varphi(0)}\right)^n
 \le \ell_J^{-n/2}e^{-cn^{1-2\gamma_0}} .
\]
For each fixed $J$, writing $z=(v_i)_{i\in J}$, its density under $\nu$ is
\[
 \frac{\Gamma(n/2)}{\pi^{|J|/2}\Gamma((n-|J|)/2)}
 (1-\|z\|_2^2)^{(n-|J|-2)/2}
 \le (Cn)^{|J|/2}\ell_J^{(n-|J|-2)/2}.
\]
Multiplying this density by $\ell_J^{-n/2}$ leaves a factor $\ell_J^{-(|J|+2)/2}\le\rho_2^{-|J|-2}$. Summing over the at most $(n+1)^{n^{2\gamma_0}}$ possible $J$ therefore gives
\[
 \int_{\cS_{\rm large}}\Big(\frac{p_v(0)}{\varphi(0)}\Big)^n\,\mathrm d\nu(v)
 \le\exp\big(Cn^{2\gamma_0}\log n-cn^{1-2\gamma_0}\big)=o(n^{-1}),
\]
where we used $\gamma_0<1/4$.

For $v\in\cS_{\rm mid}$ the same cosine bound with $J=\emptyset$ gives $p_v(0)/\varphi(0)\le1+Ce^{-cn^{2\gamma_0}}$. Its $n$-th power is at most $2$ for large $n$, and $\nu(\|v\|_\infty>\log n/\sqrt n)\le2ne^{-c(\log n)^2}$. Thus the contribution of $\cS_{\rm mid}$ is also $o(n^{-1})$.
\end{proof}

\begin{proof}[Proof of Lemma~\ref{lem:sph-flat}]
On $\cS_{\rm flat}$ we have $\mu_{2k}\le(\log n)^{2k-2}/n^{k-1}$. For $|\theta|\le\log n$, expanding $\log\cos$ gives
\[
 \prod_i\cos(\theta v_i)
 =e^{-\theta^2/2}\exp\left(-\frac{\theta^4\mu_4}{12}
                         -\frac{\theta^6\mu_6}{45}
                         +O(\theta^8\mu_8)\right).
\]
Using the tail estimate \eqref{eq:tail} in \eqref{eq:pv-fourier}, we may restrict the integral to $|\theta|\le\log n$ at error $O(e^{-c(\log n)^2})$. The integrand there is positive, and hence we may drop the factor $e^{-\tau^2\theta^2/2}\le1$. With $u=\theta^4\mu_4/12+\theta^6\mu_6/45$, use $e^{-u}\le1-u+u^2/2$ and $\theta^8\mu_8=o(1)$. Since $1-u+u^2/2$ is nonnegative, extending the Gaussian integral to $\R$ gives, with $\gamma\sim N(0,1)$,
\[
 \frac{p_v(0)}{\varphi(0)}
 \le 1-\frac{\mu_4}4-\frac{\mu_6}3+\frac{35}{96}\mu_4^2
       +O(\mu_4\mu_6+\mu_6^2+\mu_8+e^{-c(\log n)^2}).
\]
Here we used $\E\gamma^4=3$, $\E\gamma^6=15$ and $\E\gamma^8=105$. Expanding the logarithm, and using the flatness bounds on the moments, we obtain
\begin{equation}\label{eq:edgeworth}
 n\log\frac{p_v(0)}{\varphi(0)}
 \le-\frac{n\E_\nu\mu_4}{4}+\Xi_1+\Xi_2+o(n^{-1}),
 \quad
 \Xi_1=-\frac n4(\mu_4-\E_\nu\mu_4),\quad
 \Xi_2=\frac n3(\mu_4^2-\mu_6).
\end{equation}
The error is uniform on $\cS_{\rm flat}$, since the logarithm expansion before multiplying by $n$ has error $O(n^{-3}(\log n)^8)$. Also $\Xi_2\le0$ by $\mu_4^2\le\mu_6$.

Under $\nu$ the vector $(v_i^2)$ is Dirichlet with parameters $1/2$. In particular,
\[
 \E_\nu\mu_4=\frac3{n+2},\quad
 \E_\nu\mu_6=\frac{15}{(n+2)(n+4)},\quad
 \mathrm{Var}_\nu(\mu_4)=\frac{24(n-1)}{(n+2)^2(n+4)(n+6)}.
\]
Consequently
\[
 \E_\nu\Xi_1=0,\quad \E_\nu\Xi_1^2=\frac3{2n}+O(n^{-2}),\quad
 \E_\nu\Xi_2=-\frac2n+O(n^{-2}),\quad
 \E_\nu\Xi_2^2=O(n^{-2}).
\]
Moreover, $\E_\nu|\Xi_1|^3=O(n^{-3/2})$ follows from $v=g/\|g\|_2$: on $\{\|g\|_2^2\ge n/2\}$, $|n\mu_4-3|$ is bounded by $C(|n^{-1}\sum_i g_i^4-3|+|n^{-1}\sum_i g_i^2-1|)$, whose third moment is $O(n^{-3/2})$ by the fourth moment bound for sums of independent centered variables. The complementary event has exponentially small probability. Similarly, $|\Xi_2|\le n\mu_6/3$ and the sphere moments give $\E_\nu|\Xi_2|^k=O(n^{-k})$ for $k=2,3$.

Since $\Xi_1+\Xi_2\le3/4$, Taylor expansion of the exponential and Cauchy--Schwarz yield
\[
 \E_\nu e^{\Xi_1+\Xi_2}
 \le1+\E_\nu\Xi_2+\tfrac12\E_\nu\Xi_1^2+O(n^{-3/2})
 =1-\frac5{4n}+O(n^{-3/2}).
\]
Finally, extending the positive majorant in \eqref{eq:edgeworth} to the whole sphere, and using $-n\E_\nu\mu_4/4=-3/4+3/(2n)+O(n^{-2})$, we conclude
\[
 \begin{aligned}
 \int_{\cS_{\rm flat}}\left(\frac{p_v(0)}{\varphi(0)}\right)^n\,\mathrm d\nu(v)
 &\le\exp\left(-\frac34+\frac3{2n}+o(n^{-1})\right)
      \left(1-\frac5{4n}+O(n^{-3/2})\right)\\
 &=\exp\left(-\frac34+\frac1{4n}+o(n^{-1})\right).
 \end{aligned}
\]
\end{proof}

\subsubsection{Proof of Lemma~\ref{lem:reference-slope}}

Combine Lemmas~\ref{lem:smoothing} and~\ref{lem:coarea-bound} and divide by $x_0$. Since $x_0n^{101}=n^{-99}$ and $e^{-cn}/x_0=o(n^{-1})$, this gives
\begin{equation}\label{eq:ref-slope-pre}
 \frac{\mathcal P_\sB(x_0)}{x_0}
 \le a_n\mathfrak r_n^{\,n}\int_\cS\Big(\frac{p_v(0)}{\varphi(0)}\Big)^n\mathrm d\nu(v)+o(n^{-1}).
\end{equation}
By Lemma~\ref{lem:expansions}, $\log a_n=-\frac1{4n}+O(n^{-2})$ and $n\log\mathfrak r_n=\frac34-\frac1{2n}+O(n^{-2})$, and by Lemma~\ref{lem:spherical} the integral in \eqref{eq:ref-slope-pre} is at most $\exp(-\frac34+\frac1{4n}+o(n^{-1}))$. Hence the right-hand side of \eqref{eq:ref-slope-pre} is at most
\[
 \exp\Big(-\frac1{4n}+\frac34-\frac1{2n}-\frac34+\frac1{4n}+o(n^{-1})\Big)+o(n^{-1})
 =1-\frac1{2n}+o(n^{-1}).
\]
This proves Lemma~\ref{lem:reference-slope}.

\subsection{Transfer from the reference scale}\label{sec:sharp-rate}

In this subsection we show that the slope of $\mathcal P_\sB$ at the reference scale $x_0=n^{-200}$ controls its slope at every scale $b_n\le x\le n^{-100}$, both below and above $x_0$. Precisely, we prove that
\begin{equation}\label{eq:small-normalized}
 \frac{\mathcal P_\sB(x)}x\le\big(1+o(n^{-1})\big)\frac{\mathcal P_\sB(x_0)}{x_0}+o(n^{-1}),
 \qquad b_n\le x\le n^{-100},
\end{equation}
with both $o(n^{-1})$ terms uniform in $x$.

As before, $A$ denotes the first $n-1$ rows of $\sB$ and $X$ its last row. In this section $\E$ and $\Prob$ without subscripts refer to the joint law of $A$ and $X$. When $A$ has full row rank, let $v$ be a unit vector spanning $\ker A$, and recall $Z=\ip vX$, $Q_s$ and $\chi_s(X)$ from \eqref{eq:chi-W}. In particular, $Q_0=(A^{\mathsf T}A)^+$ and $\chi_0(X)^2=1+X^{\mathsf T}Q_0X$.

We now fix the parameters of this section. Let $c_3$ be the exponent of Lemma~\ref{lem:core}(d), and let $\delta_*,\nu_*$ be as in Lemma~\ref{lem:compressible-tail}. We put
\[
0<\kappa<\min(c_3,1/20),\qquad\alpha:=\kappa/5,\qquad k_*:=\lceil n^{1-\kappa/4}\rceil,
\]
and
\[
\delta_1:=\min(\delta_*,\rho_1),\qquad\delta_2:=\min(\nu_*,\rho_2/4).
\]
By \cite[Theorem~4.4.5]{Ver18} with $t=2\sqrt n$, after enlarging $C_0$ in \ref{H1}, we have
\begin{equation}\label{rate:eq:norm}
\Prob\big(\|A\|_{\mathrm{op}}>C_0\sqrt n\big)\le4^{-n}.
\end{equation}

The proof has four steps. In Section~\ref{rate:sec:fourier} we show that the band integrals $\int_\Theta^{2\Theta}m(\theta)\,\E_Xe^{\mathbf i\theta\ip zX}\,\mathrm d\theta$ are small for $n^{30}\le\Theta\le2^ne^{-Hn^{1-\alpha}}$, where $H$ is a large constant, first for a Gaussian direction $z$ and then for every approximate null vector $z$ of $A$. Along the way we obtain small-ball bounds for $\ip zX$. In Section~\ref{rate:sec:setup} we restrict to typical cores, on which $p_n\approx\chi_0^{-2}$, and show that the other cores and the small values of $\chi_0$ contribute $o(x/n)$. In Section~\ref{rate:bin:section} we split the range of $\chi_0^2$ into short intervals and write the weight on each interval in the form $\int e^{\mathbf i\ip wX}\,\mathrm d\mu(w)$, where $\mu$ is a complex measure supported on vectors $w$ with $\|Aw\|_2$ small. In Section~\ref{rate:sec:window} we combine these results to compare the windows at the scales $x$ and $x_0$, which proves \eqref{eq:small-normalized}.

\subsubsection{Fourier integrals and small-ball estimates}\label{rate:sec:fourier}
For a Rademacher vector $X$ independent of $A$ and a measurable $m$ supported on $[\Theta,2\Theta]$ with $|m|\le1$, set
\begin{equation}\label{rate:eq:Idef}
\mathcal I(z;m):=\int_\Theta^{2\Theta}m(\theta)\,\E_X e^{\mathbf i\theta\ip zX}\,\mathrm d\theta,\qquad z\in\R^n.
\end{equation}

Put $k_n=2\lfloor n^\alpha/32\rfloor$, so that $16n^{1-\alpha}\le n/k_n\le32n^{1-\alpha}$ for large $n$.
\begin{lemma}\label{rate:lem:gauss}
Let $G\sim N(0,I_n/n)$ and $D>0$. There is $H>0$ such that for all large $n$ and every deterministic $m$ as above,
\begin{equation}\label{rate:sl:gauss}
 \Prob_G\big(|\mathcal I(G;m)|>e^{-n/k_n}\big)\le e^{-Dn}
 \qquad\big(n^{30}\le\Theta\le2^ne^{-Hn^{1-\alpha}}\big).
\end{equation}
\end{lemma}
\begin{proof}
Take an even $k$: $k=k_0$, fixed below, when $\Theta\le2^{n/2}$, and $k=k_n$ otherwise. Since $X$ and $-X$ have the same law, $\E_Xe^{\mathbf i\theta\ip zX}$ is real. Let $S$ be an $n\times k$ matrix whose columns are independent copies of $X$. Writing $|\mathcal I(G;m)|^k=\mathcal I(G;m)^{k/2}\,\overline{\mathcal I(G;m)}^{k/2}$ as a $k$-fold integral, we obtain
\[
|\mathcal I(G;m)|^k=\int_{[\Theta,2\Theta]^k}\prod_{a\le k/2}m(\theta_a)\prod_{a>k/2}\overline{m(\theta_a)}\;\E_S\,e^{\mathbf i\ip G{S\theta}}\,\mathrm d\theta .
\]
Since $G\sim N(0,I_n/n)$, we have $\E_Ge^{\mathbf i\ip Gy}=e^{-\|y\|_2^2/(2n)}$ for $y\in\R^n$. Taking expectation over $G$ and using $|m|\le1$ gives
\begin{equation}\label{rate:eq:moment}
\E_G|\mathcal I(G;m)|^k\le \E_S\int_{[\Theta,2\Theta]^k} e^{-\|S\theta\|_2^2/(2n)}\,\mathrm d\theta .
\end{equation}
The rows of $S$ are independent and uniform on $\{-1,1\}^k$, and $\|S\theta\|_2^2$ is the sum of $\ip r\theta^2$ over the rows $r$ of $S$. Let $V\subseteq\R^k$ be the row span of $S$, and put $j:=\dim V$ and $\ell:=k-j$. We first fix $S$. Choose $j$ linearly independent rows of $S$, and let $S'$ be the $j\times k$ matrix they form, so that $\|S\theta\|_2\ge\|S'\theta\|_2$. Since $S'$ has rank $j$, there is a set $I$ of $j$ columns such that the $j\times j$ submatrix $S'_I$ is invertible. As $S'_I$ has integer entries, $|\det S'_I|\ge1$. Write $\theta=(\theta_I,\theta_{I^c})$. For fixed $\theta_{I^c}$, we enlarge the range of $\theta_I$ to $\R^j$ and substitute $y=S'\theta$, whose Jacobian in $\theta_I$ is $|\det S'_I|$. This gives
\[
\int_{\R^j}e^{-\|S'\theta\|_2^2/(2n)}\,\mathrm d\theta_I=\frac{(2\pi n)^{j/2}}{|\det S'_I|}\le(2\pi n)^{j/2}.
\]
Integrating over $\theta_{I^c}\in[\Theta,2\Theta]^\ell$, we obtain
\begin{equation}\label{rate:eq:rowspan}
\int_{[\Theta,2\Theta]^k}e^{-\|S\theta\|_2^2/(2n)}\,\mathrm d\theta\le(2\pi n)^{j/2}\Theta^\ell .
\end{equation}

Suppose first that some coordinate vector $e_i$ lies in $V$. Then there is $c\in\R^j$ with $e_i=S'^{\mathsf T}c$, and restricting to the coordinates in $I$ gives $(S'_I)^{\mathsf T}c=(e_i)_I$. By Cramer's rule, each coordinate $c_m$ of $c$ is the determinant of $(S'_I)^{\mathsf T}$ with one column replaced by $(e_i)_I$, divided by $\det S'_I$. The columns of that matrix have Euclidean norm at most $\sqrt j$, and hence Hadamard's inequality $|\det M|\le\prod_m\|Me_m\|_2$ bounds its determinant by $j^{j/2}$. Since $|\det S'_I|\ge1$, we get $\|c\|_2\le\sqrt j\,j^{j/2}\le\sqrt k\,k^{k/2}$. For $\theta\in[\Theta,2\Theta]^k$ it follows that
\[
\Theta\le|\theta_i|=|\ip c{S'\theta}|\le\|c\|_2\|S'\theta\|_2\le\|c\|_2\|S\theta\|_2 ,
\]
Hence $\|S\theta\|_2^2\ge\Theta^2/k^{k+1}$ on $[\Theta,2\Theta]^k$. Therefore,
\[
\int_{[\Theta,2\Theta]^k}e^{-\|S\theta\|_2^2/(2n)}\,\mathrm d\theta\le\Theta^k\exp\big(-\Theta^2/(2nk^{k+1})\big)\le e^{-n^2}.
\]
The last inequality follows from $\Theta^2/(2nk^{k+1})\ge n^2+k\log\Theta$. Here $n^{30}\le\Theta\le2^n$ by \eqref{rate:sl:gauss}, and hence $n^2+k\log\Theta\le n^2+kn=O(n^2)$. If $\Theta\le2^{n/2}$, then $k=k_0$ is fixed, and $\Theta^2/(2nk^{k+1})\ge n^{59}/(2k_0^{k_0+1})$. If $\Theta>2^{n/2}$, then $k=k_n$ and $k^{k+1}=e^{o(n)}$, and hence $\Theta^2/(2nk^{k+1})\ge2^ne^{-o(n)}$.

If there is no coordinate vector $e_i$ in $V$, then $V\ne\R^k$, and $V\ne\{0\}$ because the rows of $S$ are nonzero. Hence $1\le\ell<k$. For any such fixed $V$, the probability that all rows of $S$ lie in $V$ is $p(V)^n$, where $p(V)=2^{-k}\#(V\cap\{-1,1\}^k)$. Since $\dim V=k-\ell$, the subspace $V$ is the solution set of $\ell$ independent linear equations. Write $z\in\R^k$ as $z=(x,y)$ with $x\in\R^\ell$ and $y\in\R^{k-\ell}$. After Gaussian elimination and a permutation of coordinates, these equations take the form $x+\Gamma y=0$ for a real $\ell\times(k-\ell)$ matrix $\Gamma$, so that
\[
V=\big\{(x,y)\in\R^\ell\times\R^{k-\ell}:\ x=-\Gamma y\big\}.
\]
The vectors $e_1,\dots,e_\ell$ do not lie in $V$, and $e_{\ell+i}\in V$ if and only if the $i$-th column of $\Gamma$ vanishes. Since no coordinate vector lies in $V$, every column of $\Gamma$ is nonzero. Hence $\Gamma$ has at least $k-\ell$ nonzero entries. Let $h$ be a row of $\Gamma$ with at least $\lceil(k-\ell)/\ell\rceil$ nonzero entries. For each $y\in\{-1,1\}^{k-\ell}$, the vector $(-\Gamma y,y)$ is the only point of $V$ with last coordinates $y$, and it is a sign vector if and only if $\Gamma y\in\{-1,1\}^\ell$. Thus, for $\epsilon$ uniform on $\{-1,1\}^{k-\ell}$,
\[
p(V)=2^{-\ell}\Prob\big(\Gamma\epsilon\in\{-1,1\}^\ell\big)\le2^{-\ell}\Prob\big(\ip h\epsilon\in\{-1,1\}\big).
\]
By the Erd\H{o}s--Littlewood--Offord inequality \cite{Erd45}, the last probability is at most $C\sqrt{\ell/(k-\ell)}$, where $C$ is an absolute constant. Hence
\[
p(V)\le\beta_{k,\ell}:=2^{-\ell}\min\big(1,C\sqrt{\ell/(k-\ell)}\big).
\]
The row span $V$ has a basis consisting of $j=\dim V\le k$ rows of $S$, which are vectors in $\{-1,1\}^k$. Hence $V$ is determined by the choice of $j\in\{0,\dots,k\}$ and of $j$ vectors in $\{-1,1\}^k$. For each $j$ there are at most $(2^k)^j=2^{kj}$ such choices, and hence $V$ takes at most $\sum_{j=0}^k2^{kj}\le(k+1)2^{k^2}$ values. We split $\E_S$ in \eqref{rate:eq:moment} according to the value of $V$. If $V$ contains a coordinate vector, the integral is at most $e^{-n^2}$. Otherwise, it is at most $(2\pi n)^{j/2}\Theta^\ell\le(2\pi n)^{k/2}\Theta^\ell$ by \eqref{rate:eq:rowspan}, and this value of $V$ occurs with probability at most $p(V)^n\le\beta_{k,\ell}^n$. Summing over all possible row spans, we obtain
\[
\E_G|\mathcal I(G;m)|^k\le e^{-n^2}+(k+1)2^{k^2}(2\pi n)^{k/2}\max_{1\le\ell<k}\Theta^\ell\beta_{k,\ell}^n
\le e^{-n^2}+\exp\big(O(k^2+k\log n)\big)\max_{1\le\ell<k}\Theta^\ell\beta_{k,\ell}^n.
\]

Choose $\epsilon\in(0,1/2)$ with $C\sqrt{\epsilon/(1-\epsilon)}\le e^{-(D+6)}$ and put $\Delta:=\log(2^n/\Theta)\ge0$. Choose the fixed even moment order $k_0$ and $H$ so that
\[
\epsilon k_0(\log2)/2\ge D+6,\qquad \epsilon H/32\ge D+6.
\]
For $\Theta\le2^{n/2}$ we have $k=k_0$ and $\Delta\ge n(\log2)/2$. For $\Theta>2^{n/2}$ we have $k=k_n\ge n^\alpha/32$ and $\Delta\ge H n^{1-\alpha}$. Thus $\epsilon k\Delta\ge(D+6)n$ throughout. Since $\Theta^\ell\beta_{k,\ell}^n=e^{-\ell\Delta}\min\big(1,C\sqrt{\ell/(k-\ell)}\big)^n$, it follows that
\[
\Theta^\ell\beta_{k,\ell}^n\le
\begin{cases}
 e^{-\ell\Delta}e^{-(D+6)n},&\ell\le\epsilon k,\\
 e^{-\ell\Delta}\le e^{-(D+6)n},&\ell>\epsilon k.
\end{cases}
\]
Recall that $\alpha=\kappa/5<1/100$. Since $k\le\max(k_0,n^\alpha)$, we have $k^2+k\log n=o(n)$, and hence $\E_G|\mathcal I|^k\le e^{-(D+5)n}$ for large $n$. As $k\le k_n$, Markov's inequality gives
\[
\Prob_G\big(|\mathcal I|>e^{-n/k_n}\big)\le e^{kn/k_n}e^{-(D+5)n}\le e^{-Dn},
\]
which proves \eqref{rate:sl:gauss}.
\end{proof}

We now deduce small-ball estimates from Lemma~\ref{rate:lem:gauss}. For $z\in\R^n$ and $h>0$, write
\[
 \mathcal L(z,h):=\sup_{a\in\R}\Prob_X\big(|\ip zX-a|\le h\big)
\]
for the concentration function of $\ip zX$. Its characteristic function is $\E_Xe^{\mathbf i\theta\ip zX}=\prod_{i=1}^n\cos(\theta z_i)$.
\begin{lemma}\label{rate:lem:gauss-small}
There is $L_*>0$ depending only on $\delta_1,\delta_2$ with the following property. Let $D>0$. There is $H'>0$ such that, for all large $n$, every $2^{-n}e^{H'n^{1-\alpha}}\le h\le1$ and $G\sim N(0,I_n/n)$,
\[
 \Prob_G\!\left(\tfrac12\le\|G\|_2\le2,\quad G/\|G\|_2\in\Incomp(\delta_1,\delta_2/2),
                        \quad \mathcal L(G,h)>L_*h\right)\le e^{-Dn}.
\]
\end{lemma}
\begin{proof}
Fix $z\in\R^n$ with $\frac12\le\|z\|_2\le2$ and $z/\|z\|_2\in\Incomp(\delta_1,\delta_2/2)$. We first reduce $\mathcal L(z,h)$ to finitely many centers. Since $\|X\|_2=\sqrt n$, we have $|\ip zX|\le2\sqrt n$, and hence $\Prob_X(|\ip zX-a|\le h)=0$ unless $|a|\le2\sqrt n+h$. For such $a$, a nearest point $a'\in h\Z$ satisfies $|a-a'|\le h/2$ and $|a'|\le3\sqrt n$. Therefore
\begin{equation}\label{rate:eq:centers}
\mathcal L(z,h)\le\max_{a\in h\Z\cap[-3\sqrt n,3\sqrt n]}\Prob_X\big(|\ip zX-a|\le2h\big).
\end{equation}
Next we bound each of these probabilities by a Fourier integral. The triangular Fourier kernel satisfies
\[
 h\int_{-1/h}^{1/h}(1-h|\theta|)e^{\mathbf i\theta w}\,\mathrm d\theta
 =\left(\frac{\sin(w/(2h))}{w/(2h)}\right)^2,
\]
which is nonnegative everywhere and at least $\sin^21$ for $|w|\le2h$. We take $w=\ip zX-a$ and average over $X$. Since $\E_Xe^{\mathbf i\theta\ip zX}=\prod_i\cos(\theta z_i)$ is real and even in $\theta$, we obtain, for each such center $a$,
\begin{equation}\label{rate:eq:conc-fourier}
 \Prob_X(|\ip zX-a|\le2h)\le
 Ch\left|\int_0^{1/h}(1-h\theta)e^{-\mathbf i a\theta}\prod_{i=1}^n\cos(\theta z_i)\,\mathrm d\theta\right|.
\end{equation}
For an interval $I\subseteq[0,1/h]$ we write
\[
\Psi_a(z;I):=\int_I(1-h\theta)e^{-\mathbf i a\theta}\prod_{i=1}^n\cos(\theta z_i)\,\mathrm d\theta ,
\]
so that the right-hand side of \eqref{rate:eq:conc-fourier} is $Ch|\Psi_a(z;[0,1/h])|$. We bound $\Psi_a$ on three ranges of $\theta$.

Let $J$ index the $\lfloor\delta_1n\rfloor$ largest coordinates of $z$ in modulus, and let $z_J$ agree with $z$ on $J$ and vanish elsewhere. Since $z_J/\|z\|_2\in\mathsf{Sparse}(\delta_1)$ and $z/\|z\|_2\in\Incomp(\delta_1,\delta_2/2)$, we have $\|z-z_J\|_2\ge\frac{\delta_2}2\|z\|_2\ge\frac{\delta_2}4$, that is, $\sum_{i\notin J}z_i^2\ge\delta_2^2/16$. Moreover, for $i\notin J$, $|z_i|$ is at most $|z_j|$ for every $j\in J$, and hence $\lfloor\delta_1n\rfloor z_i^2\le\|z\|_2^2\le4$. Thus $\max_{i\notin J}|z_i|\le3/\sqrt{\delta_1n}$ for large $n$. Let $c_{\delta_1}:=\sqrt{\delta_1}/3$. For $0\le\theta\le c_{\delta_1}\sqrt n$ and $i\notin J$ we have $|\theta z_i|\le1$, and $|\cos u|\le e^{-u^2/2}$ for $|u|\le1$. Bounding the factors with $i\in J$ by $1$, we get
\[
\prod_i|\cos(\theta z_i)|\le\exp\Big(-\frac{\theta^2}2\sum_{i\notin J}z_i^2\Big)\le e^{-\delta_2^2\theta^2/32}\qquad(0\le\theta\le c_{\delta_1}\sqrt n).
\] Since $|1-h\theta|\le1$ and $|e^{-\mathbf ia\theta}|=1$, it follows that
\begin{equation}\label{rate:eq:psi-low}
|\Psi_a(z;[0,c_{\delta_1}\sqrt n])|\le\int_0^\infty e^{-\delta_2^2\theta^2/32}\,\mathrm d\theta=:C_{\delta_2}.
\end{equation}

The bound \eqref{rate:eq:psi-low} holds for every $z$ as above. For the remaining two ranges we take $z=G$ and argue outside an exceptional event for $G$. For $y\in\R^n$ let $\bar y\in[-\pi/2,\pi/2]^n$ be the vector with $\bar y_i-y_i\in\pi\Z$ for every $i$, so that
\[
\dist(y,\pi\Z^n)=\|\bar y\|_2 .
\]
Fix $\theta\in[c_{\delta_1}\sqrt n,n^{30}]$. The coordinates of $\theta G$ are independent with law $N(0,\theta^2/n)$, and $\theta^2/n\ge c_{\delta_1}^2$. Hence the coordinates of $\overline{\theta G}$ are independent, and each has a density on $[-\pi/2,\pi/2]$ bounded by a constant $C_{\delta_1}$. Since the ball of radius $r$ in $\R^n$ has volume $\pi^{n/2}r^n/\Gamma(n/2+1)\le(5r/\sqrt n)^n$, it follows that, for $r>0$,
\[
\Prob_G\big(\dist(\theta G,\pi\Z^n)\le r\big)=\Prob_G\big(\|\overline{\theta G}\|_2\le r\big)\le\big(5C_{\delta_1}r/\sqrt n\big)^n .
\]
Let $\mathcal N\subseteq[c_{\delta_1}\sqrt n,n^{30}]$ be a set of at most $n^{30}$ points such that every $\theta\in[c_{\delta_1}\sqrt n,n^{30}]$ satisfies $|\theta-\theta'|\le1$ for some $\theta'\in\mathcal N$. Taking $r=30\sqrt{\log n}$ and a union bound over $\mathcal N$, we obtain
\[
\Prob_G\Big(\min_{\theta'\in\mathcal N}\dist(\theta'G,\pi\Z^n)\le30\sqrt{\log n}\Big)\le n^{30}\big(150C_{\delta_1}\sqrt{(\log n)/n}\big)^n=e^{-\Omega(n\log n)}.
\]
Outside this event and on $\{\|G\|_2\le2\}$, every $\theta\in[c_{\delta_1}\sqrt n,n^{30}]$ has some $\theta'\in\mathcal N$ with $|\theta-\theta'|\le1$, and
\[
\dist(\theta G,\pi\Z^n)\ge\dist(\theta'G,\pi\Z^n)-|\theta-\theta'|\,\|G\|_2\ge30\sqrt{\log n}-2\ge15\sqrt{\log n}.
\]
By Lemma~\ref{lem:cos}(a), $\prod_i|\cos(\theta G_i)|\le e^{-\dist(\theta G,\pi\Z^n)^2/5}\le n^{-45}$ for all such $\theta$. Therefore
\begin{equation}\label{rate:eq:psi-mid}
|\Psi_a(G;[c_{\delta_1}\sqrt n,n^{30}])|\le n^{30}\cdot n^{-45}=n^{-15}.
\end{equation}

For the last range, we cover $[n^{30},1/h]$ by dyadic intervals. Let $j_0$ be the largest integer with $2^{j_0}n^{30}<1/h$, and put $\Theta_j:=2^jn^{30}$ for $0\le j\le j_0$. Then
\[
[n^{30},1/h]\subseteq\bigcup_{j=0}^{j_0}[\Theta_j,2\Theta_j],
\]
and $j_0\le n$ since $1/h\le2^n$. For each $j$ and each center $a\in h\Z\cap[-3\sqrt n,3\sqrt n]$ from \eqref{rate:eq:centers}, put
\[
m_{a,j}(\theta):=(1-h\theta)_+e^{-\mathbf ia\theta}\qquad(\Theta_j\le\theta\le2\Theta_j).
\]
Then $|m_{a,j}|\le1$, and $m_{a,j}(\theta)=0$ for $\theta\ge1/h$. Since $\E_Xe^{\mathbf i\theta\ip GX}=\prod_i\cos(\theta G_i)$, it follows that
\[
\Psi_a\big(G;[n^{30},1/h]\big)=\sum_{j=0}^{j_0}\mathcal I(G;m_{a,j}),
\]
where $\mathcal I(G;m_{a,j})$ is defined with $\Theta=\Theta_j$. There are at most $e^{2n}$ pairs $(a,j)$. Taking $H'$ large, Lemma~\ref{rate:lem:gauss} and a union bound over these pairs give $|\mathcal I(G;m_{a,j})|\le e^{-n/k_n}$ for all of them, outside an event of probability $e^{-(D+2)n}$. Therefore
\begin{equation}\label{rate:eq:psi-high}
|\Psi_a(G;[n^{30},1/h])|\le O(n)e^{-n/k_n}=o(1).
\end{equation}

Outside the two exceptional events above, whose total probability is at most $e^{-\Omega(n\log n)}+e^{-(D+2)n}\le e^{-Dn}$, the bounds \eqref{rate:eq:psi-low}, \eqref{rate:eq:psi-mid} and \eqref{rate:eq:psi-high} give $|\Psi_a(G;[0,1/h])|\le C_{\delta_2}+n^{-15}+o(1)\le2C_{\delta_2}$ for every center $a$. By \eqref{rate:eq:centers} and \eqref{rate:eq:conc-fourier} with $z=G$, $\mathcal L(G,h)\le2CC_{\delta_2}h$. This proves the lemma with $L_*:=2CC_{\delta_2}$, which depends only on $\delta_2$ and not on $D$.
\end{proof}

The next lemma bounds $\mathcal L(u,h)$ for every $u\in\Incomp(\delta_1,\delta_2)$ with $\|Au\|_2$ small.

\begin{lemma}\label{rate:lem:normal}
Fix $K_1\ge1$ and $D_1>0$. There are $H=H(K_1,D_1)>0$ and
$K_2>0$, the latter depending only on $\delta_1,\delta_2$, with the
following property. For all sufficiently large $n$ and each
$r\in[2^{-n}\exp(Hn^{1-\alpha}),1]$, outside an event determined by $A$ with
probability at most $e^{-D_1n}$, the following hold whenever
$\|A\|_{\mathrm{op}}\le C_0\sqrt n$.
\begin{enumerate}[label=(\alph*)]
\item Every $u\in\Incomp(\delta_1,\delta_2)$ such that
$\|Au\|_2\le3K_1r\sqrt n$ satisfies
$\mathcal L(u,h)\le K_2h$ for all $h\ge r$.
\item If $1/3\le\|z\|_2\le3$, $z/\|z\|_2\in\Incomp(\delta_1,\delta_2)$,
and $\|Az\|_2\le K_1r\sqrt n$, then
\begin{equation}\label{rate:sl:cap}
  \E_X\exp\big(-\ip zX^2/r^2\big)\le K_2r.
\end{equation}
\end{enumerate}
\end{lemma}

\begin{proof}
Let $L_*$ be the constant of Lemma~\ref{rate:lem:gauss-small}, fix $L_1>\max(4L_*,4/\delta_2,4)$, and put $K_2:=6L_1\sum_{j\ge0}(j+1)e^{-j^2}$, so that $K_2\ge2L_1$. For $T>0$ and $z\in\R^n$ put
\[
B_T(z):=\E_X\exp\big(-\ip zX^2/T^2\big).
\]

We first prove (a) with $2L_1$ in place of $K_2$. Suppose that some $u\in\Incomp(\delta_1,\delta_2)$ with $\|Au\|_2\le3K_1r\sqrt n$ satisfies $\mathcal L(u,h)>2L_1h$ for some $h\ge r$. Choose $i\ge0$ with $h\le2^ir<2h$. Then $\mathcal L(u,2^ir)\ge\mathcal L(u,h)>2L_1h>L_1\,2^ir$. Since $\mathcal L\le1$, every $i$ with $\mathcal L(u,2^ir)>L_1\,2^ir$ satisfies $2^ir<1/L_1$. Let $T$ be the largest radius of the form $2^ir$ with $\mathcal L(u,T)>L_1T$. Then
\begin{equation}\label{rate:eq:T-choice}
\mathcal L(u,T)>L_1T,\qquad\mathcal L(u,2T)\le2L_1T,\qquad r\le T<1/L_1 .
\end{equation}

Let $g\sim N(0,I_n)$ be independent of $X$, and put $\zeta:=u+Tg/(10\sqrt n)$. We show that, for an absolute constant $C'$,
\begin{equation}\label{rate:eq:zeta-good}
\Prob_g\Big(\|\zeta-u\|_2\le T,\quad\mathcal L(\zeta,2T)>L_1T/2,\quad B_T(\zeta)\le C'L_1T\Big)\ge\frac12 .
\end{equation}
Since $\|X\|_2^2=n$, for each fixed $X$ the variable $\ip{\zeta-u}X$ has law $N(0,T^2/100)$. Choose $a$ with $\Prob_X(|\ip uX-a|\le T)=\mathcal L(u,T)$, and put
\[
Y_g:=\Prob_X\big(|\ip uX-a|\le T,\ |\ip{\zeta-u}X|>T\big).
\]
Then $\E_gY_g\le\Prob(|N(0,1)|>10)\,\mathcal L(u,T)\le2e^{-50}\mathcal L(u,T)$, and hence $Y_g\le\mathcal L(u,T)/2$ with probability at least $1-4e^{-50}$. On this event, by \eqref{rate:eq:T-choice},
\[
\mathcal L(\zeta,2T)\ge\Prob_X\big(|\ip\zeta X-a|\le2T\big)\ge\mathcal L(u,T)-Y_g\ge\mathcal L(u,T)/2>L_1T/2 .
\]
Next, for each fixed $X$, a Gaussian computation gives
\[
\E_g\exp\big(-\ip\zeta X^2/T^2\big)=(1.02)^{-1/2}\exp\big(-\ip uX^2/(1.02\,T^2)\big).
\]
Every interval of length $2T$ has $\Prob_X$-probability at most $\mathcal L(u,2T)$, and hence, splitting according to the interval $[2kT,2(k+1)T)$, $k\in\Z$, that contains $\ip uX$,
\[
\E_gB_T(\zeta)\le\sum_{k\in\Z}e^{-4\min(k^2,(k+1)^2)/1.02}\,\mathcal L(u,2T)\le C\mathcal L(u,2T)\le2CL_1T
\]
for an absolute constant $C$. By Markov's inequality, $B_T(\zeta)\le16CL_1T$ with probability at least $7/8$. Finally, $\Prob_g(\|\zeta-u\|_2>T)=\Prob(\|g\|_2^2>100n)\le1/100$. Since $4e^{-50}+1/8+1/100<1/2$, this proves \eqref{rate:eq:zeta-good} with $C':=16C$.

Now assume $\|A\|_{\mathrm{op}}\le C_0\sqrt n$, and let $\zeta$ lie in the event of \eqref{rate:eq:zeta-good}. Since $T<1/L_1\le1/4$, we have $\frac12\le\|\zeta\|_2\le2$. Moreover,
\[
\Big\|\frac{\zeta}{\|\zeta\|_2}-u\Big\|_2\le2\|\zeta-u\|_2\le2T<\frac{\delta_2}2,
\]
and hence $\zeta/\|\zeta\|_2\in\Incomp(\delta_1,\delta_2/2)$. Since $r\le T$,
\[
\|A\zeta\|_2\le\|Au\|_2+\|A\|_{\mathrm{op}}\|\zeta-u\|_2\le(3K_1+C_0)T\sqrt n=:K'T\sqrt n .
\]
Consider the deterministic set
\[
\mathcal Z_T:=\Big\{z\in\R^n:\ \tfrac12\le\|z\|_2\le2,\ \ z/\|z\|_2\in\Incomp(\delta_1,\delta_2/2),\ \ \mathcal L(z,2T)>L_1T/2,\ \ B_T(z)\le C'L_1T\Big\}.
\]
We have shown that $\zeta\in\mathcal Z_T$, $\|A\zeta\|_2\le K'T\sqrt n$ and $\|\zeta-u\|_2\le T$ with probability at least $1/2$. Let $G\sim N(0,I_n/n)$. For $\|z-u\|_2\le T$ and $\|z\|_2\le2$, the density of $G$ at $z$ divided by the density of $\zeta$ at $z$ equals
\[
(T/10)^n\exp\Big(\frac{50n\|z-u\|_2^2}{T^2}-\frac{n\|z\|_2^2}2\Big)\ge(T/10)^ne^{-2n}.
\]
Therefore, with $c:=e^{-3}/10$,
\begin{equation}\label{rate:eq:FT-lower}
F_T(A):=\Prob_G\big(G\in\mathcal Z_T,\ \|AG\|_2\le K'T\sqrt n\big)\ge\tfrac12(T/10)^ne^{-2n}\ge(cT)^n .
\end{equation}
In summary, if $\|A\|_{\mathrm{op}}\le C_0\sqrt n$ and (a) fails with constant $2L_1$, then \eqref{rate:eq:FT-lower} holds for some $T=2^ir$ with $T<1/L_1$.

We now bound $\E_AF_T(A)$ for each such $T$. For fixed $z\in\mathcal Z_T$, the $n-1$ rows of $A$ are independent copies of $X$, and hence
\begin{equation}\label{rate:eq:row-indep}
\Prob_A\big(\|Az\|_2\le K'T\sqrt n\big)\le e^{(K')^2n}\,\E_A\exp\big(-\|Az\|_2^2/T^2\big)=e^{(K')^2n}B_T(z)^{n-1}\le e^{(K')^2n}(C'L_1T)^{n-1}.
\end{equation}
Moreover, $L_1T/2=(L_1/4)(2T)>L_*(2T)$ and $2T\le1$. Hence every $z\in\mathcal Z_T$ lies in the event of Lemma~\ref{rate:lem:gauss-small} at radius $2T$. Let $D>0$, and let $H'$ be the constant of Lemma~\ref{rate:lem:gauss-small} for this $D$. Taking $H\ge H'$, we have $2T\ge2r\ge2^{-n}e^{H'n^{1-\alpha}}$, and that lemma gives $\Prob_G(G\in\mathcal Z_T)\le e^{-Dn}$. Integrating \eqref{rate:eq:row-indep} over $z\in\mathcal Z_T$ with respect to the law of $G$, we get
\[
\E_AF_T(A)\le e^{(K')^2n}(C'L_1T)^{n-1}e^{-Dn}.
\]
By Markov's inequality and \eqref{rate:eq:FT-lower},
\[
\Prob_A\big(F_T(A)\ge(cT)^n\big)\le(cT)^{-n}e^{(K')^2n}(C'L_1T)^{n-1}e^{-Dn}\le T^{-1}K_4^ne^{-Dn},\qquad K_4:=e^{(K')^2}C'L_1/c .
\]
The constant $K_4$ depends on $K_1$, $C_0$ and $\delta_1,\delta_2$, but not on $D$ or $H$. Summing over $T=2^ir$ and using $\sum_{i\ge0}(2^ir)^{-1}=2/r\le2^{n+1}$, the probability that (a) fails with constant $2L_1$ and $\|A\|_{\mathrm{op}}\le C_0\sqrt n$ is at most $2^{n+1}K_4^ne^{-Dn}$. Choosing $D:=D_1+\log(2K_4)+1$ and $H:=H'$ makes this at most $e^{-D_1n}$ for large $n$, which proves (a).

For (b), let $u:=z/\|z\|_2$. Then $u\in\Incomp(\delta_1,\delta_2)$ and $\|Au\|_2\le3\|Az\|_2\le3K_1r\sqrt n$, so (a) applies to $u$. Since $\|z\|_2\ge1/3$, the event $|\ip zX|<(j+1)r$ implies $|\ip uX|\le3(j+1)r$. Splitting according to $jr\le|\ip zX|<(j+1)r$, $j\ge0$, we get
\[
B_r(z)\le\sum_{j\ge0}e^{-j^2}\,\mathcal L\big(u,3(j+1)r\big)\le\sum_{j\ge0}e^{-j^2}\cdot2L_1\cdot3(j+1)r=K_2r .
\]
This proves \eqref{rate:sl:cap}.
\end{proof}

The next lemma transfers Lemma~\ref{rate:lem:gauss} from a Gaussian direction to every approximate null vector of $A$, that is, to every vector $y$ with $\|Ay\|_2$ small.

\begin{lemma}\label{rate:sl:near}
Recall $\mathcal I(z;m)$ from \eqref{rate:eq:Idef}. Let $M>0$. There is $H>0$ such that the following holds for all sufficiently large $n$. Let $\mathcal F$ be a deterministic family of at most $e^{o(n)}$ pairs $(\Theta,m)$, where $m$ is measurable, supported on $[\Theta,2\Theta]$ and $|m|\le1$, with
\[
n^{30}\le\Theta\le2^ne^{-Hn^{1-\alpha}}.
\]
Then, outside an event of probability at most $e^{-Mn}$, if $\|A\|_{\mathrm{op}}\le C_0\sqrt n$, every pair in $\mathcal F$ and every $y\in\R^n$ with
\[
\tfrac12\le\|y\|_2\le2,\qquad y/\|y\|_2\notin\Comp(\delta_1,2\delta_2),\qquad\|Ay\|_2\le n^{1-\alpha/2}/\Theta
\]
satisfy $|\mathcal I(y;m)|\le e^{-8n^{1-\alpha}}$.
\end{lemma}

\begin{proof}
Recall $k_n=2\lfloor n^\alpha/32\rfloor$, so that $n/(2k_n)\ge8n^{1-\alpha}$ for large $n$. Put $r=n^{(1-\alpha)/2}/\Theta$. Fix a pair $(\Theta,m)\in\mathcal F$, and let $\mathcal B$ be the event that $\|A\|_{\mathrm{op}}\le C_0\sqrt n$ and some $y\in\R^n$ satisfies
\[
\tfrac12\le\|y\|_2\le2,\qquad y/\|y\|_2\notin\Comp(\delta_1,2\delta_2),\qquad\|Ay\|_2\le n^{1-\alpha/2}/\Theta,\qquad|\mathcal I(y;m)|>e^{-n/(2k_n)}.
\]
The event $\mathcal B$ is determined by $A$. Assume $\mathcal B$, and fix such a $y$. Let $g\sim N(0,I_n)$ and put
\[
\zeta:=y+\frac r{\sqrt n}\,g,\qquad\widetilde m(\theta):=m(\theta)\exp\big(\theta^2r^2/2-2n^{1-\alpha}\big).
\]
Since $\theta\le2\Theta$ on the support of $m$ and $r=n^{(1-\alpha)/2}/\Theta$, we have $|\widetilde m|\le1$. Since $\|X\|_2^2=n$ for $X\in\{-1,1\}^n$, averaging the characteristic function over $g$ gives the identity
\[
\E_g\,\mathcal I(\zeta;\widetilde m)=e^{-2n^{1-\alpha}}\,\mathcal I(y;m).
\]
Let $K_1:=1+4C_0$ and $D_1:=M+3$. Taking $H\ge H(K_1,D_1)$, the constant of Lemma~\ref{rate:lem:normal}, we have $2^{-n}\exp(H(K_1,D_1)n^{1-\alpha})\le r\le1$ since $n^{30}\le\Theta\le2^ne^{-Hn^{1-\alpha}}$. Let $F_1$ be the exceptional event of Lemma~\ref{rate:lem:normal} for $r$, $K_1$ and $D_1$, so that $\Prob(F_1)\le e^{-(M+3)n}$. Assume also $A\notin F_1$. Put $\tau:=e^{-n/(2k_n)-2n^{1-\alpha}}$ and
\[
\mathcal S:=\Big\{z\in\R^n:\ z\text{ satisfies }\eqref{rate:sl:cap},\ \ \|Az\|_2\le K_1r\sqrt n,\ \ |\mathcal I(z;\widetilde m)|>\tau/2\Big\}.
\]
We first show that
\begin{equation}\label{rate:eq:zeta-S}
\Prob_g\big(\zeta\in\mathcal S,\ \|\zeta-y\|_2\le4r\big)\ge e^{-4n}.
\end{equation}
By the identity above and $|\mathcal I(y;m)|>e^{-n/(2k_n)}$, we have $|\E_g\mathcal I(\zeta;\widetilde m)|>\tau$. Since $|\mathcal I(z;\widetilde m)|\le\Theta\le2^n$ for every $z$ and $\Prob(\|g\|_2>4\sqrt n)\le e^{-9n/2}$,
\[
\tau<2^n\,\Prob_g\big(|\mathcal I(\zeta;\widetilde m)|>\tau/2,\ \|g\|_2\le4\sqrt n\big)+\tau/2+2^ne^{-9n/2}.
\]
As $\tau\ge e^{-34n^{1-\alpha}}$, we have $2^ne^{-9n/2}\le\tau/4$ for large $n$, and hence $\Prob_g(|\mathcal I(\zeta;\widetilde m)|>\tau/2,\ \|g\|_2\le4\sqrt n)\ge2^{-n}\tau/4\ge e^{-4n}$. Note that $\|g\|_2\le4\sqrt n$ if and only if $\|\zeta-y\|_2\le4r$. If $\|\zeta-y\|_2\le4r$, then $r\le n^{-29}$ and $\|Ay\|_2\le r\sqrt n$ give $\frac13\le\|\zeta\|_2\le3$, $\zeta/\|\zeta\|_2\in\Incomp(\delta_1,\delta_2)$ and $\|A\zeta\|_2\le K_1r\sqrt n$. As $A\notin F_1$, Lemma~\ref{rate:lem:normal}(b) then shows that $\zeta$ satisfies \eqref{rate:sl:cap}. Hence $\zeta\in\mathcal S$ whenever $\|\zeta-y\|_2\le4r$ and $|\mathcal I(\zeta;\widetilde m)|>\tau/2$, which proves \eqref{rate:eq:zeta-S}.

The law of $\zeta$ is $N(y,(r^2/n)I_n)$. For $\|z-y\|_2\le4r$ we have $\|z\|_2\le3$, and the density of $N(0,I_n/n)$ at $z$ divided by the density of $\zeta$ at $z$ equals
\[
r^n\exp\big(n\|z-y\|_2^2/(2r^2)-n\|z\|_2^2/2\big)\ge r^ne^{-5n}.
\]
Integrating over $\{z\in\mathcal S:\|z-y\|_2\le4r\}$ and using \eqref{rate:eq:zeta-S}, we get
\begin{equation}\label{rate:eq:S-lower}
\Prob_G(G\in\mathcal S)\ge r^ne^{-9n},\qquad G\sim N(0,I_n/n).
\end{equation}

On the other hand, fix $z$ that satisfies \eqref{rate:sl:cap}. The rows $A_1,\dots,A_{n-1}$ of $A$ are independent copies of $X$, and $\one\{t\le K_1^2r^2n\}\le\exp(K_1^2n-t/r^2)$ for $t\ge0$. Hence
\begin{equation}\label{rate:eq:row-indep2}
\Prob_A\big(\|Az\|_2\le K_1r\sqrt n\big)\le e^{K_1^2n}\prod_{k=1}^{n-1}\E\exp\big(-\ip{A_k}z^2/r^2\big)\le e^{K_1^2n}(K_2r)^{n-1}.
\end{equation}
Put $F(A):=\Prob_G(G\in\mathcal S)$ with $G\sim N(0,I_n/n)$. Only the condition $\|Az\|_2\le K_1r\sqrt n$ in $\mathcal S$ depends on $A$, and hence \eqref{rate:eq:row-indep2} gives
\[
\E_AF(A)\le e^{K_1^2n}(K_2r)^{n-1}\,\Prob_G\big(|\mathcal I(G;\widetilde m)|>\tau/2\big).
\]
By \eqref{rate:eq:S-lower}, $F(A)\ge r^ne^{-9n}$ on $\mathcal B\setminus F_1$. Hence, by Markov's inequality,
\begin{equation}\label{rate:eq:markov}
\Prob\big(\mathcal B\setminus F_1\big)\le\Prob_A\big(F(A)\ge r^ne^{-9n}\big)\le r^{-n}e^{9n}\,\E_AF(A)\le r^{-1}K_3^n\,\Prob_G\big(|\mathcal I(G;\widetilde m)|>\tau/2\big),
\end{equation}
where $K_3:=e^{9+K_1^2}K_2$. It remains to control the Gaussian tail in \eqref{rate:eq:markov}. Since $K_3$ does not depend on $H$, we may choose $D>M+\log K_3+6$ and take $H$ at least the constant of Lemma~\ref{rate:lem:gauss} for this $D$. As $\tau/2\ge e^{-n/k_n}$ and $r^{-1}\le2^n$, \eqref{rate:sl:gauss} applied to $\widetilde m$ bounds the right-hand side of \eqref{rate:eq:markov} by $e^{-(M+4)n}$. Hence $\Prob(\mathcal B)\le\Prob(\mathcal B\setminus F_1)+\Prob(F_1)\le2e^{-(M+3)n}$, and a union bound over the $e^{o(n)}$ pairs in $\mathcal F$ proves the lemma, since $e^{-n/(2k_n)}\le e^{-8n^{1-\alpha}}$.
\end{proof}

\subsubsection{Retained cores and negligible events}\label{rate:sec:setup}
Let $H(1,2)$ and $K_2$ be the constants of Lemma~\ref{rate:lem:normal} with $K_1=1$ and $D_1=2$. We put $H_0:=\max\{1,H(1,2)\}$, $L_0:=K_2$ and $h_n:=2^{-n}\exp(H_0n^{1-\alpha})$.
Let $\sigma_1\le\dots\le\sigma_{n-1}$ be the singular values of $A$. When $A$ has full row rank, we choose an orthonormal basis $v_1,\dots,v_{n-1},v$ of right singular vectors, measurably in $A$, with $Av=0$. We call a core $A$ \emph{retained} if
\[
\|A\|_{\mathrm{op}}\le C_0\sqrt n,\qquad\sigma_1\ge n^{-3},\qquad\sigma_j\ge cj/\sqrt n\quad(k_*<j<n),\qquad\dist\big(v,\mathsf{Sparse}(\delta_1)\big)>4\delta_2,
\]
and if, for a Rademacher vector $X$ independent of $A$,
\begin{equation}\label{rate:eq:conc}
\sup_{z\in\R}\Prob_X\big(|\ip vX-z|\le r\big)\le L_0\max(r,h_n)\qquad(r\ge0).
\end{equation}
We write $\mathcal R$ for the set of retained cores. Recall the weight $p_n$ from Section~\ref{sec:row-weight} and the identity \eqref{eq:exchange}, $\mathcal P_\sB(x)=n\,\E[p_n\one\{\smin(\sB)\le x/\sqrt n\}]$.

\begin{lemma}\label{rate:lem:retained}
\begin{enumerate}[label=(\alph*)]
\item $\Prob(A\notin\mathcal R)=O(n^{-5})$.
\item If $A\in\mathcal R$, then $\chi_0(X)^2\le1+n^7$ for every $X\in\{-1,1\}^n$.
\item If $A\in\mathcal R$ and $0\le x\le2n^{-100}$, then for every $X\in\{-1,1\}^n$,
\begin{equation}\label{rate:eq:schurwt}
(1-n^{-4})^2\chi_0^{-2}\one\{\sqrt n|Z|\le x\chi_0\}\le p_n\,\one\{\sqrt n\,\smin(\sB)\le x\}\le\chi_0^{-2}\one\big\{\sqrt n|Z|\le x\chi_0/\sqrt{1-n^{-4}}\big\}.
\end{equation}
\end{enumerate}
\end{lemma}

\begin{proof}
(a) We bound the probability that each condition in the definition of $\mathcal R$ fails. The norm condition fails with probability at most $4^{-n}$ by \eqref{rate:eq:norm}. Lemma~\ref{lem:core}(b) gives $\Prob(\sigma_1<n^{-3})\le Cn^{-5}+e^{-cn}$, and Lemma~\ref{lem:core}(c) bounds the probability that $\sigma_j<cj/\sqrt n$ for some $k_*<j<n$ by $\sum_{j>k_*}(e^{-j^2/8}+2e^{-cn})=O(ne^{-cn})$, since $k_*\ge\sqrt n$. If $\dist(v,\mathsf{Sparse}(\delta_1))\le4\delta_2$, then $v\in\Comp(\rho_1,\rho_2)$ by $\delta_1\le\rho_1$ and $4\delta_2\le\rho_2$, and $\|Av\|_2=0$ contradicts \ref{H3}; hence this event has probability at most $e^{-cn}$ by Lemma~\ref{lem:core}(a). On its complement $v\in\Incomp(\delta_1,\delta_2)$. By \eqref{rate:eq:norm} and Lemma~\ref{rate:lem:normal}(a) with $r=h_n$, outside an event determined by $A$ with probability at most $4^{-n}+e^{-2n}\le2\cdot4^{-n}$, every unit vector $v\in\ker A\cap\Incomp(\delta_1,\delta_2)$ satisfies $\mathcal L(v,h)\le L_0h$ for all $h\ge h_n$. For $h<h_n$ we use $\mathcal L(v,h)\le\mathcal L(v,h_n)\le L_0h_n$. Since the left-hand side of \eqref{rate:eq:conc} is $\mathcal L(v,r)$, the condition \eqref{rate:eq:conc} fails with probability at most $2\cdot4^{-n}$. Summing these bounds proves (a).

(b) On $\mathcal R$ we have $\|Q_0\|_{\mathrm{op}}=\sigma_1^{-2}\le n^6$, and $\|X\|_2^2=n$. Hence $\chi_0^2=1+X^{\mathsf T}Q_0X\le1+n^7$.

(c) Let $t:=x/\sqrt n$. Since $t^2/\sigma_1^2\le4n^{-195}\le n^{-4}$, the definitions in \eqref{eq:chi-W} give
\[
\chi_0^2\le\chi_s^2\le\frac{\chi_0^2}{1-n^{-4}},\qquad(1-n^{-4})^2\chi_0^{-2}\le W_s(X)\le\chi_0^{-2}\qquad(0\le s\le t).
\]
By Lemma~\ref{lem:schur}, $\smin(\sB)\le t$ if and only if $|Z|\le t\chi_t$, and on this event $\smin(\sB)$ is a simple singular value of $\sB$. Hence $p_n=W_{\smin(\sB)}(X)$ on this event by Lemma~\ref{lem:weight}. Since $\{|Z|\le t\chi_0\}\subseteq\{|Z|\le t\chi_t\}\subseteq\{|Z|\le t\chi_0/\sqrt{1-n^{-4}}\}$, the bounds on $W_s$ give \eqref{rate:eq:schurwt}.
\end{proof}

We next bound the contribution of rare events determined by the core.
\begin{proposition}\label{rate:prop:rare}
For any event $E$ determined by $A$ with $\Prob(E)\le n^{-2}$, uniformly for $0\le x\le1$,
\[
 n\E[p_n\,\one_E\,\one\{\smin(\sB)\le x/\sqrt n\}]
 \le C\big(xn^{-3/2}+h_n\big).
\]
\end{proposition}

\begin{proof}
Choose a unit vector $v\in\ker A$ measurably in $A$, and set $Z=\ip vX$, $t=x/\sqrt n$. For $0\le r\le1$,
\begin{equation}\label{rate:eq:rare-small}
 \Prob(E,\ |Z|\le r)
 \le C(r+h_n)\Prob(E)+Cn^22^{-n}+r e^{-\eta n}.
\end{equation}
We split according to whether $v\in\Incomp(\delta_1,\delta_2)$. Let $F$ be the union of $\{\|A\|_{\mathrm{op}}>C_0\sqrt n\}$ and the exceptional event of Lemma~\ref{rate:lem:normal} with $K_1=1$, $D_1=2$ and $r=h_n$. By \eqref{rate:eq:norm}, $\Prob(F)\le4^{-n}+e^{-2n}\le2\cdot4^{-n}$. Outside $F$, Lemma~\ref{rate:lem:normal}(a) gives $\mathcal L(v,h)\le L_0h$ for all $h\ge h_n$ and every unit vector $v\in\ker A\cap\Incomp(\delta_1,\delta_2)$, since $Av=0$ and $L_0=K_2$. As $\mathcal L(v,h)$ is nondecreasing in $h$, every such $v$ satisfies \eqref{rate:eq:conc}. Since $X$ is independent of $A$, and $E$ and $v$ are determined by $A$,
\[
\Prob\big(E,\ |Z|\le r,\ v\in\Incomp(\delta_1,\delta_2)\big)
\le\E_A\big[\one_{E\setminus F}\,\Prob_X(|\ip vX|\le r)\big]+\Prob(F)
\le L_0(r+h_n)\Prob(E)+2\cdot4^{-n},
\]
where we used \eqref{rate:eq:conc} and $\max(r,h_n)\le r+h_n$. If $v\in\Comp(\delta_1,\delta_2)$, then $Av=0$ gives $\sB v=(0,\dots,0,Z)$, and hence $\|\sB v\|_2=|Z|$. Therefore
\[
\Big\{v\in\Comp(\delta_1,\delta_2),\ |Z|\le r\Big\}\subseteq\Big\{\inf_{w\in\Comp(\delta_1,\delta_2)}\|\sB w\|_2\le r\Big\}.
\]
Since $\delta_1\le\delta_*$ and $\delta_2\le\nu_*$, Lemma~\ref{lem:compressible-tail} bounds the probability of the right-hand side by $n(n-1)2^{-n}+(r+2^{-n})e^{-\eta n}$. Adding the two cases proves \eqref{rate:eq:rare-small}.

By \eqref{eq:project-last}, $\sqrt{p_n}\,|Z|\le \smin(\sB)$. On $\{\smin(\sB)\le t,\ p_n>u\}$ we therefore have $|Z|\le t/\sqrt u$. Write $n\E[p_n\one_E\one\{\smin(\sB)\le t\}]=n\int_0^1\Prob(E,\ \smin(\sB)\le t,\ p_n>u)\,\mathrm du$. For $u<t^2$ we bound the probability by $\Prob(E)$, and for $t^2\le u\le1$ we apply \eqref{rate:eq:rare-small} with $r=t/\sqrt u$. Since $\int_0^1u^{-1/2}\,\mathrm du=2$,
\[
\begin{aligned}
 n\E[p_n\one_E\one\{\smin(\sB)\le t\}]
 &\le n(t^2+Ct+Ch_n)\Prob(E)+Cn^32^{-n}+2nt e^{-\eta n}\\
 &\le C(xn^{-3/2}+h_n).
\end{aligned}
\]
Here $n\Prob(E)\le n^{-1}$ and $n^32^{-n}\le h_n$ for large $n$.
\end{proof}

The next lemma shows that the event $\chi_0^2\le2n^\kappa$ contributes $o(x/n)$.

\begin{lemma}\label{rate:lem:discard}
For $0<x\le2n^{-100}$,
\begin{equation}\label{rate:sm:discard}
n\E\big[\one_{\mathcal R}\,\chi_0^{-2}\one\{\chi_0^2\le2n^\kappa,\ \sqrt n|Z|\le x\chi_0\}\big]\le C\big(xn^{-3/2}+h_n\big).
\end{equation}
In particular, the left-hand side of \eqref{rate:sm:discard} is $o(x/n)$ uniformly for $x\ge2^{-n}\exp(2H_0n^{1-\alpha})$.
\end{lemma}

\begin{proof}
For $1\le i\le n$ let $p_i^{\mathsf L}$ and $p_i^{\mathsf R}$ be the $i$-th diagonal entries of the orthogonal projections onto the left and the right singular spaces of $\sB$ for $\smin(\sB)$, divided by their traces. Thus $p_n^{\mathsf L}$ is the weight $p_n$ of Section~\ref{sec:row-weight}, and $\sum_ip_i^{\mathsf L}=\sum_ip_i^{\mathsf R}=1$. Put $E_x:=\{\smin(\sB)\le x/\sqrt n\}$. On $\mathcal R$, Lemma~\ref{rate:lem:retained}(c) gives
\begin{equation}\label{rate:sm:transfer}
\sqrt n|Z|\le x\chi_0\quad\Longrightarrow\quad E_x\text{ holds and }p_n^{\mathsf L}\ge(1-n^{-4})^2\chi_0^{-2}.
\end{equation}

Let $C_3$ be the constant $C$ of Lemma~\ref{lem:core}(d), and let $\mathcal D$ be the event that some unit vector $w$ in the left singular space of $\sB$ for $\smin(\sB)$ satisfies $\|w\|_\infty>C_3n^{-c_3}$. We claim that $A\in\mathcal R$, $\sqrt n|Z|\le x\chi_0$ and $\chi_0^2\le2n^\kappa$ together imply $\mathcal D$. To see this, note that by \eqref{rate:sm:transfer} the last coordinate of a unit left singular vector $w$ for $\smin(\sB)$ satisfies
\[
|w_n|=(p_n^{\mathsf L})^{1/2}\ge(1-n^{-4})(2n^\kappa)^{-1/2}>C_3n^{-c_3}
\]
for large $n$, since $\kappa<c_3$. Hence $\mathcal D$ holds. Together with \eqref{rate:sm:transfer}, this gives
\begin{equation}\label{rate:sm:left}
n\E\big[\one_{\mathcal R}\,\chi_0^{-2}\one\{\chi_0^2\le2n^\kappa,\ \sqrt n|Z|\le x\chi_0\}\big]\le(1-n^{-4})^{-2}\,n\E\big[p_n^{\mathsf L}\one_{\mathcal D\cap E_x}\big].
\end{equation}

It seems natural to apply Proposition~\ref{rate:prop:rare} with $E=\mathcal D$. However, $\mathcal D$ depends on both $A$ and $X$, while Proposition~\ref{rate:prop:rare} requires an event determined by $A$. We therefore pass from rows to columns. The event $\mathcal D\cap E_x$ is invariant under permutations of the rows and of the columns of $\sB$, and the rows and the columns of $\sB$ are exchangeable. Since $\sum_ip_i^{\mathsf L}=\sum_ip_i^{\mathsf R}=1$, it follows that
\begin{equation}\label{rate:sm:exchange}
n\E\big[p_n^{\mathsf L}\one_{\mathcal D\cap E_x}\big]=\Prob(\mathcal D\cap E_x)=n\E\big[p_n^{\mathsf R}\one_{\mathcal D\cap E_x}\big].
\end{equation}

Now consider $\sB^{\mathsf T}$, which has the same law as $\sB$. Its core is the $(n-1)\times n$ matrix $A'$ formed by the first $n-1$ rows of $\sB^{\mathsf T}$, and its weight $p_n$ is $p_n^{\mathsf R}$. Let $E'$ be the event that some unit vector $w\in\R^n$ satisfies $\|A'w\|_2<1$ and $\|w\|_\infty>C_3n^{-c_3}$. This event is determined by $A'$, and Lemma~\ref{lem:core}(d), applied to $A'$, gives $\Prob(E')\le n^{-1281}$ for large $n$. On $\mathcal D\cap E_x$, the vector $w$ in the definition of $\mathcal D$ satisfies
\[
\|A'w\|_2\le\|\sB^{\mathsf T}w\|_2=\smin(\sB)\le x/\sqrt n<1,
\]
and hence $\mathcal D\cap E_x\subseteq E'\cap E_x$. Proposition~\ref{rate:prop:rare}, applied to $\sB^{\mathsf T}$ with $E=E'$, gives
\begin{equation}\label{rate:sm:right}
n\E\big[p_n^{\mathsf R}\one_{\mathcal D\cap E_x}\big]\le n\E\big[p_n^{\mathsf R}\one_{E'}\one_{E_x}\big]\le C\big(xn^{-3/2}+h_n\big).
\end{equation}
Combining \eqref{rate:sm:left}, \eqref{rate:sm:exchange} and \eqref{rate:sm:right} proves \eqref{rate:sm:discard}. Finally, $xn^{-3/2}=o(x/n)$, and for $x\ge2^{-n}\exp(2H_0n^{1-\alpha})$ we have $nh_n/x\le n\exp(-H_0n^{1-\alpha})=o(1)$.
\end{proof}

\subsubsection{Fourier representation of the weight on each interval}\label{rate:bin:section}
Recall $Z=\ip vX$ and $\chi_0(X)^2=1+X^{\mathsf T}Q_0X$ with $Q_0=\sum_j\sigma_j^{-2}v_jv_j^{\mathsf T}$ from \eqref{eq:chi-W}. In \eqref{rate:eq:schurwt}, both the weight $\chi_0^{-2}$ and the window $\sqrt n|Z|\le x\chi_0$ depend on $X$ through $\chi_0$. We split $\chi_0^2$ into bins of relative width $\rho:=n^{-1-\kappa/40}$, and on each bin we write the weight as a superposition of characters $e^{\mathbf i\ip wX}$ with $\|Aw\|_2$ small, as in \eqref{rate:bin:representation} below.

Pick a smooth $\eta\ge0$ supported on $[-1,1]$ with $\sum_{k\in\Z}\eta(y-k)=1$ for all $y\in\R$, and define, for $j\in\Z$, $S_j:=e^{j\rho}$ and
\[
f_j(q):=\frac{\eta(\rho^{-1}\log q-j)}q\quad(q>0),\qquad f_j(q):=0\quad(q\le0).
\]
Then $\sum_jf_j(q)=1/q$ for $q>0$. If $f_j(q)\ne0$, then $|\rho^{-1}\log q-j|\le1$ since $\eta$ is supported on $[-1,1]$, and hence $S_je^{-\rho}\le q\le S_je^\rho$. Put $\mathcal J:=\{j\in\Z:n^\kappa/2\le S_j\le n^8\}$, which has $O(\rho^{-1}\log n)$ elements.

We first truncate the Fourier integral of $f_j$.

\begin{lemma}\label{rate:lem:trunc}
Let $j\in\mathcal J$ and $D>0$, write $S=S_j$, and put $\Lambda:=n^{1+\kappa/20}/S$. For large $n$,
\begin{equation}\label{rate:bin:trunc}
\int_\R|\widehat{f_j}(\lambda)|\,\mathrm d\lambda\le\frac CS,\qquad f_j(q)=\frac1{2\pi}\int_{-\Lambda}^\Lambda\widehat{f_j}(\lambda)e^{\mathbf i\lambda q}\,\mathrm d\lambda+O_D(n^{-D})\quad(q\in\R).
\end{equation}
Here $C$ depends only on $\eta$, and the constant in $O_D(n^{-D})$ depends only on $\kappa$ and $D$.
\end{lemma}

\begin{proof}
Put $\bar f_j(t):=Sf_j(S+\rho St)$ for $t\in\R$. Since $\log S=j\rho$, for $t>-1/\rho$ we have
\[
\bar f_j(t)=\frac{\eta(u(t))}{1+\rho t},\qquad u(t):=\rho^{-1}\log(1+\rho t).
\]
Since $\eta$ is supported on $[-1,1]$, $\bar f_j(t)\ne0$ implies $|\log(1+\rho t)|\le\rho$, and hence $|t|\le(e^\rho-1)/\rho\le2$. On $[-2,2]$ we have $1+\rho t\in[\frac12,2]$ and $u^{(k)}(t)=(-\rho)^{k-1}(k-1)!\,(1+\rho t)^{-k}$ for $k\ge1$. By the chain rule and the Leibniz rule, $\|\bar f_j^{(N)}\|_\infty\le C_N$ for every $N\ge0$, where $C_N$ depends only on $N$ and $\eta$. As $\bar f_j$ is supported in $[-2,2]$, integrating by parts $N$ times gives $|\widehat{\bar f_j}(\xi)|\le4C_N|\xi|^{-N}$, and also $|\widehat{\bar f_j}(\xi)|\le4C_0$. Since $f_j(q)=S^{-1}\bar f_j((q-S)/(\rho S))$, the substitution $q=S+\rho St$ gives $\widehat{f_j}(\lambda)=\rho e^{-\mathbf i\lambda S}\widehat{\bar f_j}(\rho S\lambda)$. Hence, after enlarging $C_N$,
\begin{equation}\label{rate:bin:fhat}
|\widehat{f_j}(\lambda)|\le C_N\rho\,(1+\rho S|\lambda|)^{-N}\qquad(N\ge0,\ \lambda\in\R).
\end{equation}
Since $\rho S\Lambda=n^{\kappa/40}$, integrating \eqref{rate:bin:fhat} with $N=2$ over $\R$, and with $N\ge2$ over $\{|\lambda|>\Lambda\}$, gives
\[
\int_\R|\widehat{f_j}(\lambda)|\,\mathrm d\lambda\le\frac{2C_2}S,\qquad\int_{|\lambda|>\Lambda}|\widehat{f_j}(\lambda)|\,\mathrm d\lambda\le\frac{2C_N}{(N-1)S}(\rho S\Lambda)^{1-N}=\frac{2C_N}{(N-1)S}\,n^{-(N-1)\kappa/40}.
\]
We take $N>1+40(D+1)/\kappa$. Since $S\ge1$, the second bound is at most $n^{-D}$ for large $n$. As $f_j$ is continuous and $\widehat{f_j}$ is integrable, Fourier inversion gives \eqref{rate:bin:trunc}.
\end{proof}

Recall the set $\mathcal R$ of retained cores from Section~\ref{rate:sec:setup}. For the rest of this subsection let $A\in\mathcal R$ and $j\in\mathcal J$, write $S=S_j$, and let $\Lambda$ be as in Lemma~\ref{rate:lem:trunc}. Let $v_1,\dots,v_{n-1}$ be the right singular vectors of $A$ for $\sigma_1,\dots,\sigma_{n-1}$ from the definition of $\mathcal R$. For $X\in\R^n$ put
\[
z:=\big(\ip X{v_k}/\sigma_k\big)_{k\le k_*}\in\R^{k_*},\qquad Q_>:=\sum_{k>k_*}\sigma_k^{-2}v_kv_k^{\mathsf T}.
\]
Since $Q_0=\sum_{k<n}\sigma_k^{-2}v_kv_k^{\mathsf T}$, we have
\begin{equation}\label{rate:bin:split}
\chi_0(X)^2=1+\|z\|_2^2+X^{\mathsf T}Q_>X,\qquad e^{\mathbf i\lambda\chi_0(X)^2}=e^{\mathbf i\lambda}\,e^{\mathbf i\lambda\|z\|_2^2}\,e^{\mathbf i\lambda X^{\mathsf T}Q_>X}.
\end{equation}
The next two lemmas write the last two factors in the form $\int e^{\mathbf i\ip wX}\,\mathrm d\nu(w)$, up to small errors, with $\|Aw\|_2$ small on the support of $\nu$. The first factor has modulus one and is not integrable in $z$, so we multiply it by a cutoff.

\begin{lemma}\label{rate:lem:lowmodes}
Recall $\Lambda=n^{1+\kappa/20}/S$ from Lemma~\ref{rate:lem:trunc}. There is a measurable $\vartheta:\R^{k_*}\to[0,1]$ with $1-\vartheta(z)\le e^{-2n}$ for $\|z\|_2^2\le2S$, and, for each $\lambda\in[-\Lambda,\Lambda]$, a complex measure $\nu_\lambda$ on $\R^n$ with
\[
\|\nu_\lambda\|_{\mathrm{TV}}\le\exp\big(O(n^{1-\kappa/4}\log n)\big),\qquad\supp\nu_\lambda\subset\big\{w:\|Aw\|_2\le Cn^{1-9\kappa/20},\ \|w\|_2\le n^5\big\},
\]
such that, uniformly for $X\in\R^n$ and $|\lambda|\le\Lambda$,
\begin{equation}\label{rate:bin:lowlemma}
\int e^{\mathbf i\ip wX}\,\mathrm d\nu_\lambda(w)=\vartheta(z)\,e^{\mathbf i\lambda\|z\|_2^2}+O(e^{-n}).
\end{equation}
The constants depend only on $\kappa$, and $\nu_\lambda$ depends measurably on $(\lambda,A)$.
\end{lemma}

\begin{proof}
Put $a:=S/(100n)$, let $\varphi_a$ be the density of $N(0,aI_{k_*})$, and put
\[
\vartheta(z):=\int_{\|y\|_2\le2\sqrt S}\varphi_a(z-y)\,\mathrm dy=\Prob_\gamma\big(\|z+\sqrt a\,\gamma\|_2\le2\sqrt S\big),\qquad\gamma\sim N(0,I_{k_*}).
\]
Then $0\le\vartheta\le1$. For $r>0$, Markov's inequality and $\E e^{\|\gamma\|_2^2/4}=2^{k_*/2}$ give
\begin{equation}\label{rate:bin:gtail}
\Prob\big(\|\gamma\|_2\ge r\big)\le2^{k_*/2}e^{-r^2/4}\le2^{n/2}e^{-r^2/4}.
\end{equation}
If $\|z\|_2\le\sqrt{2S}$ and $\|z+\sqrt a\gamma\|_2>2\sqrt S$, then $\|\gamma\|_2>(2-\sqrt2)\sqrt{S/a}=10(2-\sqrt2)\sqrt n$, and $(10(2-\sqrt2))^2>33$. Hence \eqref{rate:bin:gtail} gives $1-\vartheta(z)\le2^{n/2}e^{-33n/4}\le e^{-2n}$ whenever $\|z\|_2^2\le2S$.

Put $g_\lambda(z):=\vartheta(z)e^{\mathbf i\lambda\|z\|_2^2}$. By Fubini, and substituting $z=y+\sqrt a\,\gamma$ in the integral over $z$,
\[
\widehat g_\lambda(\xi)=\int_{\R^{k_*}}g_\lambda(z)e^{-\mathbf i\ip\xi z}\,\mathrm dz=\int_{\|y\|_2\le2\sqrt S}\E_\gamma\exp\big(\mathbf i\lambda\|y+\sqrt a\,\gamma\|_2^2-\mathbf i\ip\xi{y+\sqrt a\,\gamma}\big)\,\mathrm dy.
\]
Since $\|y+\sqrt a\gamma\|_2^2=\|y\|_2^2+2\sqrt a\ip y\gamma+a\|\gamma\|_2^2$, the exponent equals
\[
\mathbf i\lambda\|y\|_2^2-\mathbf i\ip\xi y+\sum_{k\le k_*}\big(\mathbf i\lambda a\gamma_k^2+\mathbf i\sqrt a\,\beta_k\gamma_k\big),\qquad\beta_k:=2\lambda y_k-\xi_k.
\]
The coordinates $\gamma_k$ are independent, so the expectation factorizes over $k$. Put $c:=1-2\mathbf ia\lambda$, so that $\operatorname{Re}c=1$. For $c>0$, completing the square in the real Gaussian integral gives
\[
\E e^{\mathbf i\lambda a\gamma_k^2+\mathbf i\sqrt a\,\beta_k\gamma_k}=\frac1{\sqrt{2\pi}}\int_\R e^{-cx^2/2+\mathbf i\sqrt a\,\beta_kx}\,\mathrm dx=c^{-1/2}e^{-a\beta_k^2/(2c)},
\]
and both sides are analytic in $c$ on $\{\operatorname{Re}c>0\}$, with $c^{-1/2}$ the principal branch. Hence the identity holds for $c=1-2\mathbf ia\lambda$. Multiplying over $k\le k_*$ and using $\sum_k\beta_k^2=\|\xi-2\lambda y\|_2^2$, we obtain
\begin{equation}\label{rate:bin:ghat}
\widehat g_\lambda(\xi)=\int_{\|y\|_2\le2\sqrt S}e^{\mathbf i\lambda\|y\|_2^2-\mathbf i\ip\xi y}\,(1-2\mathbf ia\lambda)^{-k_*/2}\exp\Big(-\frac{a\|\xi-2\lambda y\|_2^2}{2(1-2\mathbf ia\lambda)}\Big)\,\mathrm dy.
\end{equation}
Put $b_\lambda^2:=a^{-1}+4a\lambda^2$. In \eqref{rate:bin:ghat}, the factor $e^{\mathbf i\lambda\|y\|_2^2-\mathbf i\ip\xi y}$ has modulus one, and $|(1-2\mathbf ia\lambda)^{-k_*/2}|=(1+4a^2\lambda^2)^{-k_*/4}$. Since $(1-2\mathbf ia\lambda)^{-1}=(1+2\mathbf ia\lambda)/(1+4a^2\lambda^2)$ has real part $(1+4a^2\lambda^2)^{-1}$, the last factor has modulus $\exp\big(-a\|\xi-2\lambda y\|_2^2/(2(1+4a^2\lambda^2))\big)$, and $a/(1+4a^2\lambda^2)=b_\lambda^{-2}$. Hence the integrand in \eqref{rate:bin:ghat} has absolute value
\begin{equation}\label{rate:bin:gabs}
(1+4a^2\lambda^2)^{-k_*/4}\exp\big(-\|\xi-2\lambda y\|_2^2/(2b_\lambda^2)\big).
\end{equation}
Its integral over $\xi\in\R^{k_*}$ is $(1+4a^2\lambda^2)^{-k_*/4}(2\pi b_\lambda^2)^{k_*/2}$. The ball $\{\|y\|_2\le2\sqrt S\}$ has volume at most $(4\sqrt S)^{k_*}$, and $\sqrt{S/a}=10\sqrt n$. For $|\lambda|\le\Lambda$ we have $a|\lambda|\le a\Lambda=n^{\kappa/20}/100$. Since $k_*\le2n^{1-\kappa/4}$, we get
\begin{equation}\label{rate:bin:gL1}
(2\pi)^{-k_*}\|\widehat g_\lambda\|_1\le\Big(\frac{4\sqrt S}{\sqrt{2\pi a}}\Big)^{k_*}(1+4a^2\lambda^2)^{k_*/4}\le(16\sqrt n)^{k_*}(1+n^{\kappa/10})^{k_*/4}=\exp\big(O(n^{1-\kappa/4}\log n)\big).
\end{equation}

We now discard the frequencies $\|\xi\|_2>T$, where $T:=32(n/\sqrt S+\Lambda\sqrt S)$. By \eqref{rate:bin:ghat} and \eqref{rate:bin:gabs},
\[
\int_{\|\xi\|_2>T}|\widehat g_\lambda(\xi)|\,\mathrm d\xi\le\int_{\|y\|_2\le2\sqrt S}(1+4a^2\lambda^2)^{-k_*/4}\int_{\|\xi\|_2>T}\exp\big(-\|\xi-2\lambda y\|_2^2/(2b_\lambda^2)\big)\,\mathrm d\xi\,\mathrm dy.
\]
Fix $y$ with $\|y\|_2\le2\sqrt S$. Substituting $\xi=2\lambda y+b_\lambda\eta$ with $\eta\in\R^{k_*}$, the inner integral equals
\begin{equation}\label{rate:bin:innerT}
(2\pi b_\lambda^2)^{k_*/2}\,\Prob_\gamma\big(\|2\lambda y+b_\lambda\gamma\|_2>T\big),\qquad\gamma\sim N(0,I_{k_*}).
\end{equation}
We bound this probability. Since $|\lambda|\le\Lambda$, we have $\|2\lambda y\|_2\le4\Lambda\sqrt S$, so $\|2\lambda y+b_\lambda\gamma\|_2>T$ implies $b_\lambda\|\gamma\|_2>T-4\Lambda\sqrt S=32n/\sqrt S+28\Lambda\sqrt S$. Moreover $b_\lambda\le a^{-1/2}+2a^{1/2}|\lambda|$, and by $a=S/(100n)$,
\[
\sqrt{10n}\,b_\lambda\le\sqrt{10n}\Big(\frac{10\sqrt n}{\sqrt S}+\frac{\Lambda\sqrt S}{5\sqrt n}\Big)=10\sqrt{10}\,\frac n{\sqrt S}+\frac{\sqrt{10}}5\Lambda\sqrt S\le\frac{32n}{\sqrt S}+28\Lambda\sqrt S.
\]
Hence $\|2\lambda y+b_\lambda\gamma\|_2>T$ implies $\|\gamma\|_2>\sqrt{10n}$, and \eqref{rate:bin:gtail} with $r=\sqrt{10n}$ bounds the probability in \eqref{rate:bin:innerT} by $2^{n/2}e^{-10n/4}\le e^{-2n}$. Integrating over $y$, and bounding the remaining integral as in \eqref{rate:bin:gL1},
\[
\begin{aligned}
(2\pi)^{-k_*}\int_{\|\xi\|_2>T}|\widehat g_\lambda(\xi)|\,\mathrm d\xi&\le e^{-2n}(2\pi)^{-k_*}\int_{\|y\|_2\le2\sqrt S}(1+4a^2\lambda^2)^{-k_*/4}(2\pi b_\lambda^2)^{k_*/2}\,\mathrm dy\\
&\le e^{-2n}\exp\big(O(n^{1-\kappa/4}\log n)\big)\le e^{-n}.
\end{aligned}
\]
The function $g_\lambda$ is continuous, since $\vartheta$ is a convolution with a Gaussian density, and $\widehat g_\lambda$ is integrable by \eqref{rate:bin:gL1}. Hence Fourier inversion $g_\lambda(z)=(2\pi)^{-k_*}\int_{\R^{k_*}}\widehat g_\lambda(\xi)e^{\mathbf i\ip\xi z}\,\mathrm d\xi$ holds for every $z$. Splitting the integral at $\|\xi\|_2=T$ and using the last bound, we obtain
\begin{equation}\label{rate:bin:low}
g_\lambda(z)=(2\pi)^{-k_*}\int_{\|\xi\|_2\le T}\widehat g_\lambda(\xi)e^{\mathbf i\ip\xi z}\,\mathrm d\xi+O(e^{-n}).
\end{equation}
Put $w(\xi):=\sum_{k\le k_*}\xi_kv_k/\sigma_k$. Then $\ip\xi z=\ip{w(\xi)}X$, and we define
\[
\nu_\lambda:=(2\pi)^{-k_*}\int_{\|\xi\|_2\le T}\widehat g_\lambda(\xi)\,\delta_{w(\xi)}\,\mathrm d\xi .
\]
By \eqref{rate:bin:low}, $\int e^{\mathbf i\ip wX}\,\mathrm d\nu_\lambda(w)=g_\lambda(z)+O(e^{-n})$, which is \eqref{rate:bin:lowlemma}. By \eqref{rate:bin:gL1}, $\|\nu_\lambda\|_{\mathrm{TV}}\le\exp(O(n^{1-\kappa/4}\log n))$. Since $S\ge n^\kappa/2$, we have $T\le Cn^{1-9\kappa/20}$. The vectors $Av_k/\sigma_k$ are orthonormal and $\sigma_1\ge n^{-3}$, so every $\|\xi\|_2\le T$ satisfies $\|Aw(\xi)\|_2=\|\xi\|_2\le Cn^{1-9\kappa/20}$ and $\|w(\xi)\|_2\le\|\xi\|_2/\sigma_1\le n^3T\le n^5$. Finally, $\nu_\lambda$ is given explicitly in terms of $\lambda$, $v_k$ and $\sigma_k$, which depend measurably on $A$.
\end{proof}

\begin{lemma}\label{rate:lem:highmodes}
Recall $\Lambda=n^{1+\kappa/20}/S$ from Lemma~\ref{rate:lem:trunc}. For each $\lambda\in[-\Lambda,\Lambda]$ there is a complex measure $\nu'_\lambda$ on $\R^n$ with
\[
\|\nu'_\lambda\|_{\mathrm{TV}}\le\exp\big(O(n^{1-\kappa/3}\log n)\big),\qquad\supp\nu'_\lambda\subset\big\{w:\|Aw\|_2\le Cn^{1-\kappa/6},\ \|w\|_2\le n\big\},
\]
such that, uniformly for $X\in\{-1,1\}^n$ and $|\lambda|\le\Lambda$,
\begin{equation}\label{rate:bin:highlemma}
\int e^{\mathbf i\ip wX}\,\mathrm d\nu'_\lambda(w)=e^{\mathbf i\lambda X^{\mathsf T}Q_>X}+O\big(e^{-n^{1-\kappa/3}}\big).
\end{equation}
The constants depend only on $\kappa$, and $\nu'_\lambda$ depends measurably on $(\lambda,A)$.
\end{lemma}

\begin{proof}
By the definition of $\mathcal R$, $\sigma_k\ge ck/\sqrt n$ for $k>k_*$. Since $\|X\|_2^2=n$, $k_*\ge n^{1-\kappa/4}$, and $|\lambda|\le\Lambda\le2n^{1-19\kappa/20}$ by $S\ge n^\kappa/2$, we get
\[
X^{\mathsf T}Q_>X\le\frac{\|X\|_2^2}{\sigma_{k_*+1}^2}\le\frac{n^2}{c^2k_*^2}\le c^{-2}n^{\kappa/2},
\qquad|\lambda X^{\mathsf T}Q_>X|\le2c^{-2}n^{1-9\kappa/20}.
\]
As $l!\ge(l/e)^l$, every integer $l\ge n^{1-\kappa/3}$ therefore satisfies $|\lambda X^{\mathsf T}Q_>X|^l/l!\le(2ec^{-2}n^{-7\kappa/60})^l\le e^{-l}$ for large $n$. Summing over these $l$ bounds the tail of the Taylor series of the exponential, so, uniformly for $X\in\{-1,1\}^n$ and $|\lambda|\le\Lambda$,
\begin{equation}\label{rate:bin:taylor}
 e^{\mathbf i\lambda X^{\mathsf T}Q_>X}
 =\sum_{0\le l<n^{1-\kappa/3}}\frac{(\mathbf i\lambda X^{\mathsf T}Q_>X)^l}{l!}+O\big(e^{-n^{1-\kappa/3}}\big).
\end{equation}
The sum in \eqref{rate:bin:taylor} has modulus at most $2$ and is a polynomial in $X$ of degree less than $2n^{1-\kappa/3}$. As $X_i^2=1$ on $\{-1,1\}^n$, it agrees there with a multilinear polynomial $\sum_{|J|<2n^{1-\kappa/3}}c_{\lambda,J}\prod_{i\in J}X_i$, where $J$ ranges over subsets of $\{1,\dots,n\}$. The monomials $\prod_{i\in J}X_i$ are orthonormal under the uniform measure on $\{-1,1\}^n$, so Parseval gives $\sum_J|c_{\lambda,J}|^2\le4$. There are at most $(n+1)^{2n^{1-\kappa/3}}$ such sets $J$, so by Cauchy--Schwarz
\[
\sum_J|c_{\lambda,J}|\le2(n+1)^{n^{1-\kappa/3}}=\exp\big(O(n^{1-\kappa/3}\log n)\big).
\]
For $X_i\in\{-1,1\}$ we have $e^{\mathbf i\pi X_i/2}=\mathbf iX_i$, and hence $\prod_{i\in J}X_i=\mathbf i^{-|J|}e^{\mathbf i\ip{\pi\one_J/2}X}$, where $\one_J\in\R^n$ is the indicator vector of $J$. Put $\nu'_\lambda:=\sum_{|J|<2n^{1-\kappa/3}}\mathbf i^{-|J|}c_{\lambda,J}\,\delta_{\pi\one_J/2}$. Then $\int e^{\mathbf i\ip wX}\,\mathrm d\nu'_\lambda(w)$ is the sum in \eqref{rate:bin:taylor}, which proves \eqref{rate:bin:highlemma}, and the bound on $\sum_J|c_{\lambda,J}|$ gives $\|\nu'_\lambda\|_{\mathrm{TV}}\le\exp(O(n^{1-\kappa/3}\log n))$. Every $J$ in the sum satisfies $\|\pi\one_J/2\|_2=\frac\pi2|J|^{1/2}\le Cn^{1/2-\kappa/6}\le n$, and hence $\|A(\pi\one_J/2)\|_2\le C_0\sqrt n\,\|\pi\one_J/2\|_2\le Cn^{1-\kappa/6}$. Finally, $c_{\lambda,J}$ is a polynomial in $\lambda$ whose coefficients are explicit in $v_k$ and $\sigma_k$, which depend measurably on $A$.
\end{proof}

Combining Lemmas~\ref{rate:lem:trunc}, \ref{rate:lem:lowmodes} and~\ref{rate:lem:highmodes}, we write $f_j(\chi_0^2)$ as a superposition of characters.

\begin{lemma}\label{rate:lem:representation}
Recall $\chi_0(X)=(1+X^{\mathsf T}Q_0X)^{1/2}$ from \eqref{eq:chi-W}. Let $A\in\mathcal R$, $j\in\mathcal J$ and $D>0$. For large $n$ there is a complex measure $\mu_{j,A}$ on $\R^n$ such that, uniformly for $X\in\{-1,1\}^n$,
\begin{equation}\label{rate:bin:representation}
f_j\big(\chi_0(X)^2\big)=\int e^{\mathbf i\ip wX}\,\mathrm d\mu_{j,A}(w)+O_D(n^{-D}),
\end{equation}
and
\begin{equation}\label{rate:bin:bounds}
\|\mu_{j,A}\|_{\mathrm{TV}}\le\exp\big(O(n^{1-\kappa/4}\log n)\big),\qquad\supp\mu_{j,A}\subset\big\{w:\|Aw\|_2\le n^{1-\kappa/10},\ \|w\|_2\le n^{12}\big\}.
\end{equation}
The constant in $O_D(n^{-D})$ depends only on $\kappa$ and $D$, and the constant in $O(n^{1-\kappa/4}\log n)$ depends only on $\kappa$. Moreover, $\mu_{j,A}$ can be chosen so that $A\mapsto\mu_{j,A}(E)$ is measurable for every Borel set $E\subseteq\R^n$; thus, for random $A$, $\mu_{j,A}$ is a random complex measure.
\end{lemma}

\begin{proof}
Let $\vartheta$, $\nu_\lambda$ and $\nu'_\lambda$ be as in Lemmas~\ref{rate:lem:lowmodes} and~\ref{rate:lem:highmodes}. We first insert the cutoff $\vartheta$. If $f_j(\chi_0^2)\ne0$, then $\chi_0^2\le Se^\rho$, since $f_j(q)\ne0$ implies $S_je^{-\rho}\le q\le S_je^\rho$. As $X^{\mathsf T}Q_>X\ge0$, \eqref{rate:bin:split} and $e^\rho\le2$ then give $\|z\|_2^2\le\chi_0^2-1<Se^\rho\le2S$, and hence $1-\vartheta(z)\le e^{-2n}$. Moreover $0\le f_j\le1$, since $\eta\le1$ and $f_j(q)\ne0$ implies $q\ge Se^{-\rho}\ge1$. Therefore $f_j(\chi_0^2)=\vartheta(z)f_j(\chi_0^2)+O(e^{-2n})$. Inserting \eqref{rate:bin:trunc} with $q=\chi_0^2$, and using $0\le\vartheta\le1$ and \eqref{rate:bin:split}, we obtain
\begin{equation}\label{rate:bin:localized}
f_j\big(\chi_0(X)^2\big)=\frac1{2\pi}\int_{-\Lambda}^\Lambda\widehat{f_j}(\lambda)e^{\mathbf i\lambda}\,\vartheta(z)e^{\mathbf i\lambda\|z\|_2^2}\,e^{\mathbf i\lambda X^{\mathsf T}Q_>X}\,\mathrm d\lambda+O_D(n^{-D}).
\end{equation}
Now put
\[
\mu_{j,A}:=\frac1{2\pi}\int_{-\Lambda}^\Lambda\widehat{f_j}(\lambda)e^{\mathbf i\lambda}\,(\nu_\lambda*\nu'_\lambda)\,\mathrm d\lambda,
\]
where $\nu_\lambda*\nu'_\lambda$ is the image of the product measure $\nu_\lambda\otimes\nu'_\lambda$ under the map $(w,w')\mapsto w+w'$. In particular, $\int e^{\mathbf i\ip wX}\,\mathrm d(\nu_\lambda*\nu'_\lambda)(w)=\int e^{\mathbf i\ip wX}\,\mathrm d\nu_\lambda(w)\cdot\int e^{\mathbf i\ip{w}X}\,\mathrm d\nu'_\lambda(w)$. By \eqref{rate:bin:lowlemma}, the first factor is $\vartheta(z)e^{\mathbf i\lambda\|z\|_2^2}+O(e^{-n})$ and has modulus at most $2$. By \eqref{rate:bin:highlemma}, the second factor is $e^{\mathbf i\lambda X^{\mathsf T}Q_>X}+O(e^{-n^{1-\kappa/3}})$, and $|e^{\mathbf i\lambda X^{\mathsf T}Q_>X}|=1$. Hence the product equals $\vartheta(z)e^{\mathbf i\lambda\|z\|_2^2}e^{\mathbf i\lambda X^{\mathsf T}Q_>X}+O(e^{-n^{1-\kappa/3}})$. By the definition of $\mu_{j,A}$ and Fubini's theorem, $\int e^{\mathbf i\ip wX}\,\mathrm d\mu_{j,A}(w)$ equals
\[
\frac1{2\pi}\int_{-\Lambda}^{\Lambda}\widehat{f_j}(\lambda)e^{\mathbf i\lambda}\Big(\vartheta(z)e^{\mathbf i\lambda\|z\|_2^2}e^{\mathbf i\lambda X^{\mathsf T}Q_>X}+O\big(e^{-n^{1-\kappa/3}}\big)\Big)\,\mathrm d\lambda.
\]
The main term is the integral in \eqref{rate:bin:localized}. Since $\int|\widehat{f_j}|\le C/S$ by \eqref{rate:bin:trunc} and $|e^{\mathbf i\lambda}|=1$, the error term contributes $O(e^{-n^{1-\kappa/3}})$. Comparing with \eqref{rate:bin:localized} proves \eqref{rate:bin:representation}.

By definition, $\nu_\lambda*\nu'_\lambda$ is supported in $\{w+w':w\in\supp\nu_\lambda,\ w'\in\supp\nu'_\lambda\}$ and $\|\nu_\lambda*\nu'_\lambda\|_{\mathrm{TV}}\le\|\nu_\lambda\|_{\mathrm{TV}}\|\nu'_\lambda\|_{\mathrm{TV}}$. By Lemmas~\ref{rate:lem:lowmodes} and~\ref{rate:lem:highmodes},
\[
\|A(w+w')\|_2\le Cn^{1-9\kappa/20}+Cn^{1-\kappa/6}\le n^{1-\kappa/10},\qquad\|w+w'\|_2\le n^5+n\le n^{12}.
\]
Similarly, \eqref{rate:bin:trunc} and the two lemmas give $\|\mu_{j,A}\|_{\mathrm{TV}}\le(C/S)\exp(O(n^{1-\kappa/4}\log n))$. This proves \eqref{rate:bin:bounds}. The measurability of $\mu_{j,A}$ follows from that of $\nu_\lambda$ and $\nu'_\lambda$ in $(\lambda,A)$.
\end{proof}

\subsubsection{Comparison of the two scales}\label{rate:sec:window}
Recall the reference scale $x_0=n^{-200}$. Recall also the constant $H_0\ge1$ and $h_n=2^{-n}\exp(H_0n^{1-\alpha})$ from Section~\ref{rate:sec:setup}, and the bin width $\rho=n^{-1-\kappa/40}$, the points $S_j=e^{j\rho}$ and the index set $\mathcal J=\{j\in\Z:n^\kappa/2\le S_j\le n^8\}$ from Section~\ref{rate:bin:section}. Let $H$ be the constant of Lemma~\ref{rate:sl:near} with $M=10$. Enlarging $H$ only shrinks the range of $\Theta$ allowed in that lemma, so we may assume $H\ge H_0$. Put
\[
L:=2^ne^{-Hn^{1-\alpha}},\qquad b_n:=2^{-n}e^{2Hn^{1-\alpha}}.
\]
Thus $L$ is the largest $\Theta$ allowed in Lemma~\ref{rate:sl:near}, and $b_n$ has the form $2^{-n+Cn^{1-\alpha}}$ of Theorem~\ref{thm:main} with $C=2H/\log2$.
Fix $x\in[b_n,n^{-100}]$ and put $x':=x/\sqrt{1-n^{-4}}$. For every $j\in\mathcal J$ put
\[
a_{x,j}:=x'\sqrt{S_je^\rho/n},\qquad a_{x_0,j}:=x_0\sqrt{S_je^{-\rho}/n},\qquad\text{so that}\qquad\frac{a_{x,j}}{a_{x_0,j}}=\frac{x'}{x_0}e^\rho.
\]
For $a>0$ let $D_a(z):=\one\{|z|\le a\}/(2a)$. Since $n^\kappa/2\le S_j\le n^8$ and $b_n\le \min(x,x_0)\le\max(x,x_0)\le n^{-100}$, both $a_{x,j}$ and $a_{x_0,j}$ lie in $[b_n/n,3n^{-96}]$ for large $n$.

\begin{lemma}\label{rate:lem:compare}
Outside an event determined by $A$ with probability at most $e^{-10n}$, which may depend on $x$, every core in $\mathcal R$ satisfies for every $j\in\mathcal J$
\[
\Big|\E_X\big[f_j(\chi_0^2)\big(D_{a_{x,j}}(Z)-D_{a_{x_0,j}}(Z)\big)\big]\Big|\le Cn^{-30}.
\]
The constant $C$ does not depend on $x\in[b_n,n^{-100}]$.
\end{lemma}

\begin{proof}
Fix $j\in\mathcal J$ and $a\in\{a_{x,j},a_{x_0,j}\}$. We first replace $D_a$ by a smooth function whose Fourier transform vanishes outside $[-L,L]$, so that only frequencies covered by Lemma~\ref{rate:sl:near} occur. Let $K$ be the probability density on $\R$ proportional to $(\sin(z/4)/(z/4))^4$, and put
\[
\widetilde D_a(z):=\int_\R D_a(z-y/L)\,K(y)\,\mathrm dy.
\]
The function $\sin(z/4)/(z/4)$ is the characteristic function of the uniform distribution on $[-1/4,1/4]$, so the sum of four independent such variables has a density supported on $[-1,1]$, and there $K$ is a constant multiple of characteristic function of the sum. By Fourier inversion, $\widehat K$ is a constant multiple of this density, so it is supported on $[-1,1]$, and $\widehat{\widetilde D_a}(\theta)=\widehat{D_a}(\theta)\widehat K(\theta/L)$ vanishes for $|\theta|>L$. Moreover, $\int|y|K(y)\,\mathrm dy<\infty$ since $K(y)=O(|y|^{-4})$.

We now show that this smoothing costs little. Fix $y\in\R$. The indicators of $[-a,a]$ and $[-a,a]+y$ differ only within distance $|y|$ of the endpoints $\pm a$, so the small-ball bound \eqref{rate:eq:conc}, which holds for every core in $\mathcal R$, gives
\[
\E_X|D_a(Z)-D_a(Z-y)|\le\frac{L_0\max(|y|,h_n)}a\le\frac{L_0(|y|+h_n)}a.
\]
Replacing $y$ by $y/L$ and integrating against $K(y)\,\mathrm dy$, we obtain
\[
\E_X|D_a(Z)-\widetilde D_a(Z)|\le\frac{C(L^{-1}+h_n)}a=O(n^{-80}),
\]
where the last step uses $a\ge b_n/n$ and $H\ge H_0$, which give $L^{-1}/a\le ne^{-Hn^{1-\alpha}}$ and $h_n/a\le ne^{-Hn^{1-\alpha}}$. In the same way, since $a\ge b_n/n\ge h_n$, \eqref{rate:eq:conc} gives $\E_XD_a(Z-y)=\Prob_X(|Z-y|\le a)/(2a)\le L_0$ for every $y$, and integrating over $y$ gives $\E_X\widetilde D_a(Z)\le L_0$.

Next, let $\mu_{j,A}$ be the measure of Lemma~\ref{rate:lem:representation} with $D=100$, and put $g_j(X):=\int e^{\mathbf i\ip wX}\,\mathrm d\mu_{j,A}(w)$. By \eqref{rate:bin:representation} and $0\le f_j\le1$, we have $f_j(\chi_0^2)=g_j(X)+O(n^{-100})$ and $|g_j(X)|\le2$ for $X\in\{-1,1\}^n$. Hence replacing $f_j(\chi_0^2)$ by $g_j(X)$ in $\E_X[f_j(\chi_0^2)\widetilde D_a(Z)]$ costs $O(n^{-100})$. Since $\widetilde D_a$ is continuous and its Fourier transform
\[
m_a(\theta):=\frac{\sin(a\theta)}{a\theta}\,\widehat K(\theta/L)\qquad\text{with }m_a(0):=1
\]
is bounded and vanishes for $|\theta|>L$, Fourier inversion gives $\widetilde D_a(z)=\frac1{2\pi}\int_{-L}^Lm_a(\theta)e^{\mathbf i\theta z}\,\mathrm d\theta$ for every $z\in\R$. Substituting $z=Z$, multiplying by $g_j(X)$ and taking $\E_X$, we obtain
\[
\E_X\big[g_j(X)\widetilde D_a(Z)\big]=\frac1{2\pi}\int_{-L}^{L} m_a(\theta)\,\E_X\big[g_j(X)e^{\mathbf i\theta Z}\big]\,\mathrm d\theta.
\]
Applying this with $a=a_{x,j}$ and with $a=a_{x_0,j}$ and subtracting, we get
\begin{equation}\label{rate:eq:windowdiff}
\E_X\big[g_j(X)\big(\widetilde D_{a_{x,j}}(Z)-\widetilde D_{a_{x_0,j}}(Z)\big)\big]
=\frac1{2\pi}\int_{-L}^{L}\big(m_{a_{x,j}}(\theta)-m_{a_{x_0,j}}(\theta)\big)\,\E_X\big[g_j(X)e^{\mathbf i\theta Z}\big]\,\mathrm d\theta.
\end{equation}
By the two replacements above, the quantity bounded in the lemma, $\E_X[f_j(\chi_0^2)(D_{a_{x,j}}(Z)-D_{a_{x_0,j}}(Z))]$, differs from the left-hand side of \eqref{rate:eq:windowdiff} by $O(n^{-80})$. It therefore suffices to bound the integral in \eqref{rate:eq:windowdiff}. We split it into the low frequencies $|\theta|\le n^{30}$, where the two multipliers nearly cancel, and the high frequencies $n^{30}<|\theta|\le L$, where we bound the terms with $m_{a_{x,j}}$ and $m_{a_{x_0,j}}$ separately.

For $|\theta|\le n^{30}$, both widths are at most $3n^{-96}$, so the factor $\sin(a\theta)/(a\theta)$ is close to $1$ for both. More precisely, $|\widehat K|\le1$ and $|\sin u/u-1|\le Cu^2$ give, for $a\in\{a_{x,j},a_{x_0,j}\}$,
\[
\big|m_a(\theta)-\widehat K(\theta/L)\big|\le\Big|\frac{\sin(a\theta)}{a\theta}-1\Big|\le Ca^2\theta^2\le Cn^{-192}\theta^2,
\]
and hence $|m_{a_{x,j}}(\theta)-m_{a_{x_0,j}}(\theta)|\le2Cn^{-192}\theta^2$. As $|g_j|\le2$, the part of the integral in \eqref{rate:eq:windowdiff} over $|\theta|\le n^{30}$ is at most $\frac1{2\pi}\int_{-n^{30}}^{n^{30}}4Cn^{-192}\theta^2\,\mathrm d\theta=O(n^{-102})$.

Next, split $[n^{30},L]$ into the dyadic intervals $I=[\Theta,2\Theta]$ with $\Theta=2^kn^{30}$, $k=0,1,2,\dots$, where the last one is replaced by $[\Theta,L]$. There are $O(n)$ such intervals, and each satisfies $I\subset[\Theta,2\Theta]$ and $n^{30}\le\Theta\le L$, as required in Lemma~\ref{rate:sl:near}. Fix such an interval and $w\in\supp\mu_{j,A}$. For $\frac12\le t\le1$ put $b_t=v+tw/\Theta$. By \eqref{rate:bin:bounds},
\[
\|b_t-v\|_2\le n^{-18},\qquad \|Ab_t\|_2\le n^{1-\kappa/10}/\Theta=n^{1-\alpha/2}/\Theta .
\]
Since $\dist(v,\mathsf{Sparse}(\delta_1))>4\delta_2$ on $\mathcal R$, each $b_t$ satisfies the hypotheses of Lemma~\ref{rate:sl:near}.

Since $g_j(X)=\int e^{\mathbf i\ip wX}\,\mathrm d\mu_{j,A}(w)$, Fubini's theorem gives, for each width $a$,
\[
\int_I m_a(\theta)\,\E_X\big[g_j(X)e^{\mathbf i\theta Z}\big]\,\mathrm d\theta=\int\Big(\int_I m_a(\theta)\,\E_Xe^{\mathbf i\theta Z+\mathbf i\ip wX}\,\mathrm d\theta\Big)\,\mathrm d\mu_{j,A}(w).
\]
We bound the inner integral for each fixed $w\in\supp\mu_{j,A}$ and then integrate against $\mu_{j,A}$. As $\theta Z+\ip wX=\theta\ip{v+w/\theta}X=\theta\ip{b_{\Theta/\theta}}X$, the inner integral has the form \eqref{rate:eq:Idef}, except that the direction $b_{\Theta/\theta}$ varies with $\theta$, whereas Lemma~\ref{rate:sl:near} concerns a fixed direction.

To separate $\theta$ from the direction, put $t(u):=(3+\cos u)/4$, which runs through $[\frac12,1]$ as $u$ runs through $[-\pi,\pi]$, and for $\theta\in I$ let $u_\theta:=\arccos(4\Theta/\theta-3)$, so that $t(u_\theta)=\Theta/\theta$. We show that, for $\theta\in I$, $X\in\{-1,1\}^n$ and $N:=n^{14}$,
\begin{equation}\label{rate:eq:fixeddir}
e^{\mathbf i\theta Z+\mathbf i\ip wX}=\sum_{|\ell|\le N}e^{\mathbf i\ell u_\theta}\int_{-\pi}^{\pi}e^{-\mathbf i\ell u}\,e^{\mathbf i\theta\ip{b_{t(u)}}X}\,\frac{\mathrm du}{2\pi}+O(e^{-8n}).
\end{equation}
On the right, each direction $b_{t(u)}$ does not depend on $\theta$, and $\theta$ enters otherwise only through the deterministic factor $e^{\mathbf i\ell u_\theta}$.

To prove \eqref{rate:eq:fixeddir}, fix $\theta\in I$ and $X$, and expand the $2\pi$-periodic function
\[
F(u):=\exp\big(\mathbf i(\theta/\Theta)t(u)\ip wX\big)=\sum_{\ell\in\Z}\widehat F(\ell)e^{\mathbf i\ell u},\qquad\widehat F(\ell)=\int_{-\pi}^{\pi}e^{-\mathbf i\ell u}F(u)\,\frac{\mathrm du}{2\pi}.
\]
Since $t(u_\theta)=\Theta/\theta$, we have $F(u_\theta)=e^{\mathbf i\ip wX}$. The periodic parametrization makes the Fourier coefficients of $F$ decay exponentially, as follows. First, every $w\in\supp\mu_{j,A}$ satisfies $\|w\|_2\le n^{12}$ by \eqref{rate:bin:bounds}, and $\|X\|_2=\sqrt n$, so the Cauchy--Schwarz inequality gives
\[
|\ip wX|\le\|w\|_2\|X\|_2\le n^{12}\sqrt n\le n^{13}.
\]
Next, $F$ extends to an entire function of $u$. For $u=x+\mathbf iy$ with $|y|\le1$ we have $\Im\cos u=-\sin x\sinh y$, so $|\Im t(u)|\le\sinh(1)/4$. Since $0<\theta/\Theta\le2$, it follows that
\[
|F(u)|=\exp\big(-(\theta/\Theta)\ip wX\,\Im t(u)\big)\le\exp\big(2n^{13}\sinh(1)/4\big)\le e^{n^{13}}\qquad(|\Im u|\le1).
\]
Now let $\ell\ne0$. The function $u\mapsto e^{-\mathbf i\ell u}F(u)$ is entire and $2\pi$-periodic, so by Cauchy's theorem we may move the segment of integration in $\widehat F(\ell)$ to the line $\Im u=-\operatorname{sgn}(\ell)$; the integrals over the two vertical sides of the rectangle cancel by periodicity. On that line $|e^{-\mathbf i\ell u}|=e^{-|\ell|}$, and hence $|\widehat F(\ell)|\le e^{n^{13}-|\ell|}$. This bound also holds for $\ell=0$, since $|F|=1$ on the real line. Consequently, uniformly for real $u$,
\[
\Big|F(u)-\sum_{|\ell|\le N}\widehat F(\ell)e^{\mathbf i\ell u}\Big|\le2\sum_{\ell>N}e^{n^{13}-\ell}\le4e^{n^{13}-n^{14}}\le e^{-8n}
\]
for large $n$. Taking $u=u_\theta$, we obtain
\[
e^{\mathbf i\ip wX}=F(u_\theta)=\sum_{|\ell|\le N}\widehat F(\ell)e^{\mathbf i\ell u_\theta}+O(e^{-8n}).
\]
Finally, since $\theta Z+(\theta/\Theta)t(u)\ip wX=\theta\ip{b_{t(u)}}X$, we have $e^{\mathbf i\theta Z}\widehat F(\ell)=\int_{-\pi}^{\pi}e^{-\mathbf i\ell u}e^{\mathbf i\theta\ip{b_{t(u)}}X}\,\frac{\mathrm du}{2\pi}$. Multiplying the last display by $e^{\mathbf i\theta Z}$ and inserting this identity proves \eqref{rate:eq:fixeddir}.

Now put $m_\ell(\theta):=\one_I(\theta)m_a(\theta)e^{\mathbf i\ell u_\theta}$, which is deterministic, supported on $I\subset[\Theta,2\Theta]$, and satisfies $|m_\ell|\le1$. Multiplying \eqref{rate:eq:fixeddir} by $m_a(\theta)$, integrating over $\theta\in I$ and taking $\E_X$, we obtain
\[
\int_I m_a(\theta)\E_X e^{\mathbf i\theta Z+\mathbf i\ip wX}\,\mathrm d\theta
=\sum_{|\ell|\le N}\int_{-\pi}^{\pi}e^{-\mathbf i\ell u}\,
 \mathcal I(b_{t(u)};m_\ell)\,\frac{\mathrm du}{2\pi}+O(|I|e^{-8n}).
\]
Over both widths, all $j\in\mathcal J$ and all intervals, these deterministic multipliers form a family of polynomial size, with $|m_\ell|\le1$. Lemma~\ref{rate:sl:near} bounds every $\mathcal I$ in the sum by $e^{-8n^{1-\alpha}}$ outside a single event of probability at most $e^{-10n}$. The same bound holds for negative frequencies by replacing $v$ by $-v$ and reflecting the multipliers. Summing over intervals and integrating against $\mu_{j,A}$ bounds the contribution of $n^{30}<|\theta|\le L$ by
\[
\|\mu_{j,A}\|_{\mathrm{TV}}\big(O(nN)e^{-8n^{1-\alpha}}+O(Le^{-8n})\big)=o(n^{-80}),
\]
because $\log\|\mu_{j,A}\|_{\mathrm{TV}}\le O(n^{1-\kappa/4}\log n)=o(n^{1-\alpha})$. Together with the low-frequency and smoothing bounds this proves the lemma.
\end{proof}

We now combine the results above to prove \eqref{eq:small-normalized}.
\begin{proof}[Proof of \eqref{eq:small-normalized}]
Fix $x\in[b_n,n^{-100}]$, and let $\mathcal R_x$ be the set of cores in $\mathcal R$ outside the exceptional event of Lemma~\ref{rate:lem:compare}. By Lemma~\ref{rate:lem:retained}(a), $\Prob(A\notin\mathcal R_x)\le n^{-2}$ for large $n$. By \eqref{eq:exchange},
\[
\mathcal P_\sB(x)=n\E\big[p_n\,\one\{\smin(\sB)\le x/\sqrt n\}\big].
\]
We split the expectation according to whether $A\in\mathcal R_x$. On $\mathcal R_x$, the upper bound in \eqref{rate:eq:schurwt} gives $p_n\one\{\smin(\sB)\le x/\sqrt n\}\le\chi_0^{-2}\one\{\sqrt n|Z|\le x'\chi_0\}$, and we further split according to whether $\chi_0^2\le2n^\kappa$. This gives
\begin{equation}\label{rate:eq:PBsplit}
\begin{aligned}
\mathcal P_\sB(x)\le{}&n\E\big[p_n\one\{A\notin\mathcal R_x\}\one\{\smin(\sB)\le x/\sqrt n\}\big]
+n\E\big[\one_{\mathcal R_x}\chi_0^{-2}\one\{\chi_0^2\le2n^\kappa,\ \sqrt n|Z|\le x'\chi_0\}\big]\\
&+n\E\big[\one_{\mathcal R_x}\chi_0^{-2}\one\{\chi_0^2>2n^\kappa,\ \sqrt n|Z|\le x'\chi_0\}\big].
\end{aligned}
\end{equation}
We bound the three terms in turn. By Proposition~\ref{rate:prop:rare} with $E=\{A\notin\mathcal R_x\}$, the first term is at most $C(xn^{-3/2}+h_n)$. By Lemma~\ref{rate:lem:discard} with $x'$ in place of $x$, so is the second term.

For the third term, Lemma~\ref{rate:lem:retained}(b) shows that $\chi_0^2\le1+n^7$ on $\mathcal R_x$, so only $2n^\kappa<\chi_0^2\le1+n^7$ matters. Then $\sum_{j\in\mathcal J}f_j(\chi_0^2)=\chi_0^{-2}$. If $f_j(\chi_0^2)>0$, then $S_je^{-\rho}\le\chi_0^2\le S_je^\rho$, and hence $\sqrt n|Z|\le x'\chi_0$ implies $|Z|\le a_{x,j}$, while $|Z|\le a_{x_0,j}$ implies $\sqrt n|Z|\le x_0\chi_0$. Since $\one\{|Z|\le a\}=2aD_a(Z)$, positivity and Lemma~\ref{rate:lem:compare} give
\[
\begin{aligned}
n\E\big[\one_{\mathcal R_x}\chi_0^{-2}\one\{\chi_0^2>2n^\kappa,\ \sqrt n|Z|\le x'\chi_0\}\big]
&\le n\sum_{j\in\mathcal J}\E\big[\one_{\mathcal R_x}f_j(\chi_0^2)\one\{|Z|\le a_{x,j}\}\big]\\
&\le\frac{x'}{x_0}e^\rho\,n\sum_{j\in\mathcal J}\E\big[\one_{\mathcal R_x}f_j(\chi_0^2)\one\{|Z|\le a_{x_0,j}\}\big]+O\Big(n^{-29}\sum_{j\in\mathcal J}a_{x,j}\Big)\\
&\le\frac{x'}{x_0}e^\rho\,n\E\big[\one_{\mathcal R_x}\chi_0^{-2}\one\{\sqrt n|Z|\le x_0\chi_0\}\big]+O(xn^{-20})\\
&\le\frac{x'}{x_0}e^\rho(1-n^{-4})^{-2}\,\mathcal P_\sB(x_0)+O(xn^{-20}).
\end{aligned}
\]
In the third step we used $\sum_{j\in\mathcal J}f_j(q)\le1/q$ and $\sum_{j\in\mathcal J}a_{x,j}\le Cn^{1+\kappa/40}\log n\cdot xn^4$. In the last step we used that, by \eqref{rate:eq:schurwt}, $\chi_0^{-2}\one\{\sqrt n|Z|\le x_0\chi_0\}\le(1-n^{-4})^{-2}p_n\,\one\{\smin(\sB)\le x_0/\sqrt n\}$ on $\mathcal R_x$, and that $n\E[p_n\,\one\{\smin(\sB)\le x_0/\sqrt n\}]=\mathcal P_\sB(x_0)$. Inserting the bounds for the three terms into \eqref{rate:eq:PBsplit} and using $x'=x/\sqrt{1-n^{-4}}$ and $xn^{-20}\le xn^{-3/2}$, we obtain
\begin{equation}\label{rate:eq:maintransfer}
\mathcal P_\sB(x)\le\frac x{x_0}\cdot\frac{e^\rho}{(1-n^{-4})^{5/2}}\,\mathcal P_\sB(x_0)+O\big(xn^{-3/2}+h_n\big).
\end{equation}

For $x\ge b_n$, we have $h_n/x\le e^{-Hn^{1-\alpha}}=o(n^{-1})$. Dividing \eqref{rate:eq:maintransfer} by $x$ and using $e^\rho(1-n^{-4})^{-5/2}=1+o(n^{-1})$ proves \eqref{eq:small-normalized}.
\end{proof}

\begin{proof}[Proof of Proposition~\ref{prop:small}]
By Lemma~\ref{lem:reference-slope}, $\mathcal P_\sB(x_0)/x_0\le 1-\frac1{2n}+o(n^{-1})$. Inserting this into \eqref{eq:small-normalized} gives the claimed bound for $b_n\le x\le n^{-100}$. For $0\le x<b_n$, monotonicity gives
\[
 \mathcal P_\sB(x)\le\mathcal P_\sB(b_n)\le\big(1-\tfrac1{2n}+o(n^{-1})\big)b_n.\qedhere
\]
\end{proof}

\section{Intermediate scales}\label{sec:poly}

In this section we extend the linear bound \eqref{eq:linear} from $x\le n^{-100}$ to $x\le n^{-c_{\mathrm{TV}}/4}$.

\begin{proposition}\label{prop:poly}
Let $c_{\mathrm{TV}}$ be the constant of Lemma~\ref{lem:tv}. Uniformly for $n^{-100}\le x\le n^{-c_{\mathrm{TV}}/4}$,
\[
\mathcal P_\sB(x)\le\Big(1-\frac1{2n}+o\Big(\frac1n\Big)\Big)x .
\]
\end{proposition}

Throughout this section $A$ is the matrix of the first $n-1$ rows of $\sB$ and $X$ is its last row, a Rademacher vector independent of $A$. We use the notation of Section~\ref{sec:core}: $\sigma_1\le\dots\le\sigma_{n-1}$ are the singular values of $A$, $v_1,\dots,v_{n-1}$ are corresponding right singular vectors, $v$ is a unit vector spanning $\ker A$, $Z=\ip vX$ and $Y_j=\ip{v_j}X$, and for $0\le s<\sigma_1$
\[
Q_s=\sum_j\frac{v_jv_j^{\mathsf T}}{\sigma_j^2-s^2},\qquad\chi_s=\big(1+X^{\mathsf T}Q_sX\big)^{1/2},\qquad T_s=1+\tr Q_s .
\]
Since $X$ is a Rademacher vector, $\E_X\chi_s^2=1+\tr Q_s=T_s$. Here $\E_X$ and $\Prob_X$ denote expectation and probability over $X$ with $A$ fixed.

We now fix the parameters. For $x\in[n^{-200},n^{-c_{\mathrm{TV}}/4}]$ we put $t:=x/\sqrt n$, so that $\sqrt n\,\smin(\sB)\le x$ if and only if $\smin(\sB)\le t$, and $L:=n^{1+1/100}/x$, as in Section~\ref{sec:small}. Let $\zeta:=\min(1/100,c_{\mathrm{TV}})/8$. Let $c_*$ and $c_8$ be the constants $c_*$ and $c$ of Proposition~\ref{prop:high} for $\eta=1/100$ and $C_1=199$; decreasing $c_*$ if necessary, we assume $c_*\le c_8/2$. Let $c_0$ be the constant of \ref{H2}--\ref{H3} and $c_3$ that of Lemma~\ref{lem:core}(d).

We restrict attention to the following class of cores.

\begin{definition}\label{def:good-data}
An $(n-1)\times n$ matrix $A$ is an \emph{admissible core} if it satisfies \ref{H1}--\ref{H4}, $\sqrt n\,\sigma_1\ge n^{-198}$, and
\begin{enumerate}[label=(D\arabic*)]
\item\label{D1} $\sigma_j\ge c_0j/\sqrt n$ for all $j\ge\log^2n$;
\item\label{D2} $\sigma_{d_0}\le Cd_0/\sqrt n$ and $\sigma_{d_1}\le Cd_1/\sqrt n$, where $d_0:=\lceil n^\zeta\rceil$ and $d_1:=\lceil n^{2\zeta}\rceil$;
\item\label{D3} $\|v\|_\infty+\max_{j\le d_1}\|v_j\|_\infty\le Cn^{-c_3}$.
\end{enumerate}
We write $\cA$ for the set of admissible cores.
\end{definition}

For $A\in\cA$ and a given $x$ we shall use the condition
\begin{equation}\label{eq:star}
\sigma_1\ge2t\qquad\text{and}\qquad t^2T_t(\log n)^6\le1 .
\end{equation}
Under \eqref{eq:star}, every $s\in[0,t]$ satisfies $s\le\sigma_1/2$, and hence $\chi_s$, $Q_s$ and $T_s$ are defined, $\sigma_j^2-s^2\ge\frac34\sigma_j^2$ for all $j$, and $T_s\le T_t$.

Finally, we introduce the slope functional. Fix $c_{\mathrm{sm}}\in(0,c_*/2)$ and set $\beta:=e^{-c_{\mathrm{sm}}n}$ and $\varphi_\beta(z):=\beta^{-1}\varphi(z/\beta)$. For $A\in\cA$ and $0\le s<\sigma_1$ put
\[
\Lambda_s(A):=\E_X\big[\chi_s(X)^{-1}\varphi_\beta(Z)\big],\qquad J_s(A):=\int_{-\log n}^{\log n}\theta^2\,\E_X\big[\chi_s(X)e^{\mathbf{i}\theta Z}\big]\mathrm{d}\theta .
\]
Neither $\cA$ nor $\Lambda_0(A)$ depends on $x$. Since $X$ and $-X$ have the same law, $\chi_s(-X)=\chi_s(X)$ and $\ip v{-X}=-Z$, the expectation $\E_X[\chi_se^{\mathbf{i}\theta Z}]$ is real, and so is $J_s(A)$.

\subsection{Proof of Proposition~\ref{prop:poly}}

By \eqref{eq:exchange} we split $\mathcal P_\sB(x)=\Sigma_1+\Sigma_2+\Sigma_3$ according to the core:
\[
\Sigma_k:=n\,\E_\sB\big[p_n\one\{\smin(\sB)\le t\}\one_{\mathcal K_k}\big],
\]
where
\[
\mathcal K_1:=\{A\notin\cA\},\qquad\mathcal K_2:=\{A\in\cA,\ \sqrt n\,\sigma_1<x^{9/10}\},\qquad\mathcal K_3:=\{A\in\cA,\ \sqrt n\,\sigma_1\ge x^{9/10}\}.
\]
Lemma~\ref{lem:good-data} gives $\Sigma_1\le n\Prob(A\notin\cA)\le Cn^{-395}$. For admissible cores, the following lemmas estimate the contribution at a large gap, its average slope, and the contribution at a small gap, respectively. Lemma~\ref{lem:small-gaps} is proved at the end of this subsection, and Lemmas~\ref{lem:large-gap} and~\ref{lem:calibration} are proved in Section~\ref{sec:large-gap}.

\begin{lemma}\label{lem:large-gap}
Let $x\in[n^{-100},n^{-c_{\mathrm{TV}}/4}]$ and let $A\in\cA$ with $\sqrt n\,\sigma_1\ge x^{9/10}$. Then
\[
n\E_X\big[p_n\one\{\smin(\sB)\le t\}\big]\le2nt\,\Lambda_0(A)-c\,x^3n^{-\zeta/2}+o\Big(\frac xn\Big),
\]
where $o(x/n)$ is uniform in $x$ and $A$.
\end{lemma}

\begin{lemma}\label{lem:calibration}
$\displaystyle2\sqrt n\,\E_A\big[\one_\cA(A)\Lambda_0(A)\big]\le1-\frac1{2n}+o\Big(\frac1n\Big)$.
\end{lemma}

\begin{lemma}\label{lem:small-gaps}
For $x\in[n^{-100},n^{-c_{\mathrm{TV}}/4}]$,
\[
\Sigma_2=n\,\E_\sB\big[p_n\one\{\smin(\sB)\le t\}\one\{A\in\cA,\ \sqrt n\,\sigma_1<x^{9/10}\}\big]\le Cx^{37/10}\log n+e^{-cn}.
\]
\end{lemma}

\begin{proof}[Proof of Proposition~\ref{prop:poly}]
Lemma~\ref{lem:good-data} and Lemma~\ref{lem:core}(b) give
\[
 \Prob(\mathcal K_3)\ge1-Cn^{-396}-Cx^{9/5}-e^{-cn}\ge\tfrac12 .
\]
Average Lemma~\ref{lem:large-gap} over $\mathcal K_3$. Since $\Lambda_0\ge0$ and $nt=\sqrt n\,x$, Lemma~\ref{lem:calibration} gives
\[
\begin{aligned}
 \Sigma_3
 &\le 2\sqrt n\,x\,\E_A[\one_\cA\Lambda_0]
       -c x^3n^{-\zeta/2}\Prob(\mathcal K_3)+o(x/n)\\
 &\le \big(1-\tfrac1{2n}+o(n^{-1})\big)x-\tfrac c2x^3n^{-\zeta/2}.
\end{aligned}
\]
By Lemma~\ref{lem:small-gaps} and the bound $\Sigma_1\le Cn^{-395}$,
\[
 \Sigma_1+\Sigma_2\le Cn^{-395}+Cx^{37/10}\log n+e^{-cn}=o(x^3n^{-\zeta/2})
\]
uniformly for $n^{-100}\le x\le n^{-c_{\mathrm{TV}}/4}$, since $\zeta=\frac18\min\{1/100,c_{\mathrm{TV}}\}$. Adding the three contributions proves the proposition.
\end{proof}

We now prove Lemma~\ref{lem:small-gaps}, which only needs a two-dimensional small-ball bound for $(Z,Y_1)$.
\begin{proof}[Proof of Lemma~\ref{lem:small-gaps}]
Fix $A\in\cA$ with $D:=\sqrt n\,\sigma_1<x^{9/10}$, and set $s=\smin(\sB)$ and $V=np_n\one\{s\le t\}$. Apply \eqref{eq:project-last} to $w=v,v_1$. Since $Av=0$ and $s\le\sigma_1$ by interlacing,
\[
 \sqrt{p_n}\,|Z|\le s,\qquad
 \sqrt{p_n}\,|Y_1|\le s+\sigma_1\le2\sigma_1.
\]
Consequently, for $0<h\le n$,
\[
 \{V>h\}\subseteq\{|Z|\le a,\ |Y_1|\le b\},\qquad
 a=\frac{x}{\sqrt h},\quad b=\frac{2D}{\sqrt h}.
\]

By Lemma~\ref{lem:esseen}, the probability over $X$ of this rectangle is at most
\[
 Cab\int_{|\theta|\le a^{-1}}\int_{|\lambda|\le b^{-1}}
 \big|\E_X e^{\mathbf{i}\ip{\theta v+\lambda v_1}X}\big|\,
 \mathrm d\lambda\,\mathrm d\theta.
\]
For these frequencies, $y=\theta v+\lambda v_1$ satisfies
\[
 \|Ay\|_2=\sigma_1|\lambda|\le\frac{\sqrt h}{2\sqrt n}\le1,\qquad
 \|y\|_2=\sqrt{\theta^2+\lambda^2}\le\sqrt h\left(\frac1x+\frac1{2D}\right)\le n^{199},
\]
since $x\ge n^{-100}$ and $D\ge n^{-198}$. For $\|y\|_2\ge1$, Lemmas~\ref{lem:arith} and~\ref{lem:cos}(a) give
$|\E_X e^{\mathbf{i}\ip yX}|\le e^{-c\min(\|y\|_2^2,n)}$. For $\|y\|_2<1$ the trivial bound $1$ suffices. Integrating the resulting bound $C(e^{-c(\theta^2+\lambda^2)}+e^{-cn})$ gives
\[
 \Prob_X(V>h)\le Cab+Ce^{-cn}\le \frac{CxD}{h}+Ce^{-cn}.
\]
Since $n^{-298}\le xD\le1$ and $V\le n$, integration over $h$ yields
\begin{equation}\label{eq:EV}
 \E_X V=\int_0^n\Prob_X(V>h)\,\mathrm dh
 \le xD+CxD\int_{xD}^n\frac{\mathrm dh}{h}+Cne^{-cn}
 \le CxD\log n+e^{-c'n}.
\end{equation}
Finally, Lemma~\ref{lem:core}(b) gives $\Prob_A(D<x^{9/10})\le Cx^{9/5}+e^{-cn}$. Averaging \eqref{eq:EV} over $\{A\in\cA,\ D<x^{9/10}\}$ gives
\[
 \Sigma_2\le Cx\log n\cdot x^{9/10}\big(Cx^{9/5}+e^{-cn}\big)+e^{-c'n}
 \le Cx^{37/10}\log n+e^{-c''n}.\qedhere
\]
\end{proof}

\subsection{Cores with a large gap}\label{sec:large-gap}

Lemma~\ref{lem:large-gap} follows from two estimates. The first is a Fourier representation of the weighted conditional probability as an integral over $s\in[0,t]$ and low frequencies $|\theta|\le\log n$. The second is a second-order expansion of the integrand in $s$, whose quadratic term has a definite sign. Both use a bound for medium frequencies, Lemma~\ref{lem:medium}, which is proved in Appendix~\ref{app:sec6}.

\begin{lemma}\label{lem:weighted-rep}
Let $x\in[n^{-200},n^{-c_{\mathrm{TV}}/4}]$ and let $A\in\cA$ satisfy \eqref{eq:star}. Then
\[
n\E_X\big[p_n\one\{\smin(\sB)\le t\}\big]=\frac n\pi\int_0^t\int_{-\log n}^{\log n}\E_X\big[\chi_s^{-1}\cos(\theta s\chi_s)e^{\mathbf{i}\theta Z}\big]\mathrm{d}\theta\,\mathrm{d}s+o\Big(\frac xn\Big),
\]
where $o(x/n)$ is uniform in $x$ and $A$.
\end{lemma}

\begin{lemma}\label{lem:curvature}
Let $A\in\cA$ and $t=x/\sqrt n$, and assume \eqref{eq:star}, that is, $\sigma_1\ge2t$ and $t^2T_t(\log n)^6\le1$. Let $0\le s\le t$. Recall that $X$ is the last row of $\sB$, that $v$ is a unit vector spanning $\ker A$, and that $v_j$ is the right singular vector corresponding to $\sigma_j$. Put
\[
Z=\ip vX,\qquad
\chi_s=\left(1+\sum_{j=1}^{n-1}\frac{\ip{v_j}X^2}{\sigma_j^2-s^2}\right)^{1/2},
\qquad T_s=\E_X\chi_s^2.
\]
For $\beta=e^{-c_{\mathrm{sm}}n}$ with $0<c_{\mathrm{sm}}<c_*/2$, recall the Gaussian density $\varphi_\beta(z)=(\sqrt{2\pi}\,\beta)^{-1}e^{-z^2/(2\beta^2)}$ and the functionals
\[
\begin{aligned}
\Lambda_s(A)&=\E_X[\chi_s^{-1}\varphi_\beta(Z)],\\
J_s(A)&=\int_{-\log n}^{\log n}\theta^2\,\E_X[\chi_se^{\mathbf{i}\theta Z}]\,\mathrm{d}\theta .
\end{aligned}
\]
Then the following estimates hold.
\begin{enumerate}[label=(\alph*)]
\item
\[
\begin{aligned}
\int_{-\log n}^{\log n}\E_X\big[\chi_s^{-1}\cos(\theta s\chi_s)e^{\mathbf{i}\theta Z}\big]\mathrm{d}\theta
&=2\pi\Lambda_s(A)-\frac{s^2}2J_s(A)\\
&\quad+O\big(s^4T_s^{3/2}(\log n)^5\big)+O(e^{-c(\log n)^2}).
\end{aligned}
\]
\item $0\le\Lambda_s(A)\le\Lambda_0(A)$.
\item $J_s(A)\ge c_7\sqrt{T_s}$ for an absolute $c_7>0$.
\end{enumerate}
\end{lemma}

\begin{proof}[Proof of Lemma~\ref{lem:large-gap}]
Condition \eqref{eq:star} holds by Lemma~\ref{lem:good-data}. Insert Lemma~\ref{lem:curvature}(a) into Lemma~\ref{lem:weighted-rep}. The integrated error $O(nt e^{-c(\log n)^2})$ is $o(xn^{-2})$, so
\begin{equation}\label{eq:lg-1}
\begin{aligned}
n\E_X\big[p_n\one\{\smin(\sB)\le t\}\big]
&=\frac n\pi\int_0^t\Big[2\pi\Lambda_s-\frac{s^2}2J_s+O\big(s^4T_s^{3/2}(\log n)^5\big)\Big]\mathrm{d}s\\
&\quad+o(x/n).
\end{aligned}
\end{equation}
By \eqref{eq:star} and $T_s\le T_t$, the error term in the bracket is small compared with the quadratic term:
\[
s^4T_s^{3/2}(\log n)^5=s^2\sqrt{T_s}\cdot s^2T_s(\log n)^5\le s^2\sqrt{T_s}\cdot t^2T_t(\log n)^5\le\frac{s^2\sqrt{T_s}}{\log n}.
\]
By Lemma~\ref{lem:curvature}(b),(c), $\Lambda_s\le\Lambda_0$ and $J_s\ge c_7\sqrt{T_s}$. Inserting these bounds into \eqref{eq:lg-1}, for $n\ge n_0$,
\[
n\E_X\big[p_n\one\{\smin(\sB)\le t\}\big]\le2nt\Lambda_0-\frac{c_7n}{4\pi}\int_0^ts^2\sqrt{T_s}\,\mathrm{d}s+o(x/n).
\]
Finally, by \ref{D2} and $d_0\le2n^\zeta$,
\[
T_s\ge T_0\ge\sum_{j\le d_0}\sigma_j^{-2}\ge\frac{d_0}{\sigma_{d_0}^2}\ge\frac n{C^2d_0}\ge cn^{1-\zeta},
\]
and hence, using $nt^3=x^3n^{-1/2}$,
\[
n\int_0^ts^2\sqrt{T_s}\,\mathrm{d}s\ge\frac{nt^3}3\,c\,n^{(1-\zeta)/2}=c\,x^3n^{-\zeta/2}.\qedhere
\]
\end{proof}

The proof of Lemma~\ref{lem:weighted-rep} is based on the following deterministic identity.

\begin{lemma}\label{lem:weighted-fourier}
Let $0\le t<\sigma_1$ and $L>0$. With $f_\pm^{(a)}$ from Lemma~\ref{lem:bs}, $W_s=W_s(X)$ and $\chi_s=\chi_s(X)$, define
\[
\Phi_\pm:=W_t\,f_\pm^{(t\chi_t)}(Z)+\int_0^t\big(-\partial_sW_s\big)f_\pm^{(s\chi_s)}(Z)\,\mathrm{d}s .
\]
Then $\Phi_-\le W_{\smin(M)}\one\{\smin(M)\le t\}\le\Phi_+$, and
\begin{equation}\label{eq:weighted-fourier}
\Phi_\pm=\frac1{2\pi}\int_{-L}^Le^{\mathbf{i}\theta Z}\Big[\big(2+\theta b_L(\theta)\big)\int_0^t\frac{\cos(\theta s\chi_s)}{\chi_s}\mathrm{d}s\pm c_L(\theta)\Big(\chi_0^{-2}-\theta\int_0^t\frac{\sin(\theta s\chi_s)}{\chi_s}\mathrm{d}s\Big)\Big]\mathrm{d}\theta .
\end{equation}
Since $\chi_s$ and $W_s$ depend on $X$ only through $Y_1,\dots,Y_{n-1}$, the coordinate $Z$ enters the right-hand side of \eqref{eq:weighted-fourier} only through the factor $e^{\mathbf{i}\theta Z}$.
\end{lemma}

\begin{proof}
By Lemma~\ref{lem:schur}, $\smin(M)\le s$ if and only if $|Z|\le s\chi_s$, for every $s\in[0,t]$. Writing $W_{\smin(M)}=W_t+\int_{\smin(M)}^t(-\partial_sW_s)\,\mathrm{d}s$ on $\{\smin(M)\le t\}$, we get
\[
W_{\smin(M)}\one\{\smin(M)\le t\}=W_t\one\{|Z|\le t\chi_t\}+\int_0^t(-\partial_sW_s)\one\{|Z|\le s\chi_s\}\,\mathrm{d}s .
\]
Since $W_t$ and $-\partial_sW_s$ are nonnegative by Lemma~\ref{lem:weight}, replacing each indicator $\one\{|Z|\le a\}$ by $f_-^{(a)}(Z)$, respectively by $f_+^{(a)}(Z)$, gives the two inequalities.

For \eqref{eq:weighted-fourier}, fix $\theta\in[-L,L]$ and put
\[
g^\pm_\theta(a):=\widehat{f_\pm^{(a)}}(\theta),\qquad \ell^\pm_\theta(s):=g^\pm_\theta(s\chi_s).
\]
By Lemma~\ref{lem:bs}, $g^\pm_\theta(a)=2\sin(a\theta)/\theta+b_L(\theta)\sin(a\theta)\pm c_L(\theta)\cos(a\theta)$, and thus
\[
g^\pm_\theta(0)=\pm c_L(\theta),\qquad \partial_ag^\pm_\theta(a)=\big(2+\theta b_L(\theta)\big)\cos(a\theta)\mp\theta c_L(\theta)\sin(a\theta).
\]
By Fourier inversion, $f_\pm^{(a)}(Z)=\frac1{2\pi}\int_{-L}^Lg^\pm_\theta(a)\,e^{\mathbf{i}\theta Z}\,\mathrm{d}\theta$. Inserting this into $\Phi_\pm$ and exchanging the order of integration gives $\Phi_\pm=\frac1{2\pi}\int_{-L}^Le^{\mathbf{i}\theta Z}I_\pm(\theta)\,\mathrm{d}\theta$, where, after an integration by parts in $s$,
\[
I_\pm(\theta):=W_t\,\ell^\pm_\theta(t)+\int_0^t(-\partial_sW_s)\,\ell^\pm_\theta(s)\,\mathrm{d}s=W_0\,\ell^\pm_\theta(0)+\int_0^tW_s\,\partial_s\ell^\pm_\theta(s)\,\mathrm{d}s .
\]
By \eqref{eq:jacobian-cancel}, $W_0\,\ell^\pm_\theta(0)=\pm c_L(\theta)\chi_0^{-2}$. By the chain rule and $W_s\,\partial_s(s\chi_s)=\chi_s^{-1}$,
\[
W_s\,\partial_s\ell^\pm_\theta(s)=\frac{(\partial_ag^\pm_\theta)(s\chi_s)}{\chi_s}=\big(2+\theta b_L(\theta)\big)\frac{\cos(\theta s\chi_s)}{\chi_s}\mp\theta c_L(\theta)\frac{\sin(\theta s\chi_s)}{\chi_s}.
\]
Integrating over $s\in[0,t]$ shows that $I_\pm(\theta)$ is the bracket in \eqref{eq:weighted-fourier}.
\end{proof}

\begin{proof}[Proof of Lemma~\ref{lem:weighted-rep}]
Fix $A\in\cA$ satisfying \eqref{eq:star}. By Lemma~\ref{lem:weighted-fourier},
\begin{equation}\label{eq:wr-sandwich}
 n\E_X\Phi_-\le n\E_X[p_n\one\{\smin(\sB)\le t\}]\le n\E_X\Phi_+,\qquad
 n\E_X\Phi_\pm=\frac n{2\pi}\int_{-L}^L I_\pm(\theta)\,\mathrm d\theta ,
\end{equation}
where
\[
\begin{aligned}
 I_\pm(\theta)
 ={}&(2+\theta b_L(\theta))\int_0^t
    \E_X[e^{\mathbf i\theta Z}\chi_s^{-1}\cos(\theta s\chi_s)]\,\mathrm ds\\
 &\mp\theta c_L(\theta)\int_0^t
    \E_X[e^{\mathbf i\theta Z}\chi_s^{-1}\sin(\theta s\chi_s)]\,\mathrm ds
 \ \pm c_L(\theta)\E_X[e^{\mathbf i\theta Z}\chi_0^{-2}].
\end{aligned}
\]
The coefficients satisfy $|2+\theta b_L(\theta)|+|\theta c_L(\theta)|\le2+4\pi$ and $|c_L(\theta)|\le4\pi/L$. On $\sqrt n\le|\theta|\le L$, Proposition~\ref{prop:high} applies with $r=\theta s$, $\eta=1/100$ and $C_1=199$, since $\sigma_1\ge n^{-199}$, $s\le\sigma_1/2$, $|r|\le Lt=n^{1/2+1/100}$ and $L\le n^{202}$. On $\log n\le|\theta|\le\sqrt n$, Lemma~\ref{lem:medium} applies since $|\theta s|\le x\le1$. Hence
\begin{equation}\label{eq:wr-high}
\begin{aligned}
 \frac n{2\pi}\int_{\sqrt n\le|\theta|\le L}|I_\pm(\theta)|\,\mathrm d\theta
 &\le Cn(Lt+1)e^{-c_8n},\\
 \frac n{2\pi}\int_{\log n\le|\theta|\le\sqrt n}|I_\pm(\theta)|\,\mathrm d\theta
 &\le Cn(t+L^{-1})\int_{\log n\le|\theta|\le\sqrt n}
    (e^{-c\theta^2}+e^{-n/8})\,\mathrm d\theta
 =O(e^{-c'(\log n)^2}).
\end{aligned}
\end{equation}
Both are $o(xn^{-1-1/200})$ uniformly for $x\ge n^{-200}$.

For $|\theta|\le\log n$, it remains to estimate the terms involving $b_L,c_L$. By the Hanson--Wright inequality \cite{RV13} and \ref{D2}, with probability at least $1-e^{-cd_0}$,
\[
 \chi_0^2\ge\frac1{\sigma_{d_0}^2}\sum_{j\le d_0}Y_j^2
 \ge\frac{d_0}{2\sigma_{d_0}^2}\ge cn/d_0.
\]
As $\chi_s\ge\chi_0\ge1$, this gives $\E_X\chi_s^{-1}\le Cn^{-1/2+\zeta/2}$ and $\E_X\chi_0^{-2}\le Cn^{-1+\zeta}$. Using also $|\sin(\theta s\chi_s)|/\chi_s\le|\theta s|$, the total error on this range is bounded by
\begin{equation}\label{eq:wr-low}
\begin{aligned}
&\frac n{2\pi}\int_{-\log n}^{\log n}
 \left|I_\pm(\theta)-2\int_0^t
       \E_X[e^{\mathbf i\theta Z}\chi_s^{-1}\cos(\theta s\chi_s)]\,\mathrm ds\right|\,\mathrm d\theta\\
&\quad\le\frac{Cn}{L}\big(t(\log n)^2 n^{-1/2+\zeta/2}
                    +t^2(\log n)^3+n^{-1+\zeta}\log n\big)
 =O(xn^{-1-1/200}).
\end{aligned}
\end{equation}
The last step uses $n/L=xn^{-1/100}$ and $\zeta\le1/800$. Combining \eqref{eq:wr-high} and \eqref{eq:wr-low} with \eqref{eq:wr-sandwich} proves the lemma, since $O(xn^{-1-1/200})=o(x/n)$.
\end{proof}

\begin{proof}[Proof of Lemma~\ref{lem:curvature}]
Fix $A\in\cA$ satisfying \eqref{eq:star} and $s\in[0,t]$. Recall that
\[
Q_s=\sum_{j=1}^{n-1}\frac{v_jv_j^{\mathsf T}}{\sigma_j^2-s^2},
\qquad \chi_s=(1+X^{\mathsf T}Q_sX)^{1/2},
\qquad T_s=1+\tr Q_s .
\]
We write $\Lambda_s=\Lambda_s(A)$ and $J_s=J_s(A)$.

(a) Put
\[
I_s=\int_{-\log n}^{\log n}\E_X[\chi_s^{-1}e^{\mathbf{i}\theta Z}]\,\mathrm{d}\theta .
\]
By Taylor expansion, $\cos u=1-u^2/2+R(u)$ with $|R(u)|\le |u|^4/24$. Taking $u=\theta s\chi_s$ gives
\[
\begin{aligned}
\int_{-\log n}^{\log n}\E_X[\chi_s^{-1}\cos(\theta s\chi_s)e^{\mathbf{i}\theta Z}]\,\mathrm{d}\theta
&=I_s-\frac{s^2}2J_s+\mathcal R_s,\\
|\mathcal R_s|&\le\frac{s^4}{24}\E_X\chi_s^3
\int_{-\log n}^{\log n}\theta^4\,\mathrm{d}\theta .
\end{aligned}
\]
For a positive semidefinite matrix $Q$, independence of the Rademacher coordinates gives
\[
\E_X(X^{\mathsf T}QX)^2=(\tr Q)^2+2\sum_{i\ne j}Q_{ij}^2
\le3(\tr Q)^2 .
\]
Consequently,
\begin{equation}\label{eq:Rs-bound}
\begin{aligned}
\E_X\chi_s^4&=1+2\tr Q_s+\E_X(X^{\mathsf T}Q_sX)^2\le3T_s^2,\\
\E_X\chi_s^3&\le(\E_X\chi_s^4)^{3/4}\le CT_s^{3/2},
\qquad |\mathcal R_s|\le Cs^4T_s^{3/2}(\log n)^5 .
\end{aligned}
\end{equation}

It remains to approximate $I_s$ by $2\pi\Lambda_s$. Recall $\Lambda_s=\E_X[\chi_s^{-1}\varphi_\beta(Z)]$, where $\beta=e^{-c_{\mathrm{sm}}n}$ and $\varphi_\beta$ is the $N(0,\beta^2)$ density. By Fourier inversion and Fubini's theorem,
\[
\begin{aligned}
2\pi\Lambda_s
&=\E_X\!\left[\chi_s^{-1}\int_\R e^{\mathbf{i}\theta Z}e^{-\beta^2\theta^2/2}\,\mathrm{d}\theta\right]\\
&=\int_\R\E_X[\chi_s^{-1}e^{\mathbf{i}\theta Z}]e^{-\beta^2\theta^2/2}\,\mathrm{d}\theta.
\end{aligned}
\]
On $|\theta|\le\log n$, using $\chi_s\ge1$ and $1-e^{-u}\le u$ for $u\ge0$,
\[
\left|I_s-\int_{|\theta|\le\log n}\E_X[\chi_s^{-1}e^{\mathbf{i}\theta Z}]
e^{-\beta^2\theta^2/2}\,\mathrm{d}\theta\right|
\le\frac{\beta^2}{2}\int_{-\log n}^{\log n}\theta^2\mathrm{d}\theta
\le C\beta^2(\log n)^3 .
\]
By Lemma~\ref{lem:medium},
\[
\int_{\log n\le|\theta|\le\sqrt n}
\big|\E_X[\chi_s^{-1}e^{\mathbf{i}\theta Z}]\big|e^{-\beta^2\theta^2/2}\,\mathrm{d}\theta
\le C\left(e^{-c(\log n)^2}+\sqrt n\,e^{-n/8}\right).
\]
By Proposition~\ref{prop:high} with $r=0$ and $\Psi(\chi)=\chi^{-1}$,
\[
\int_{\sqrt n\le|\theta|\le e^{c_*n}}
\big|\E_X[\chi_s^{-1}e^{\mathbf{i}\theta Z}]\big|e^{-\beta^2\theta^2/2}\,\mathrm{d}\theta
\le 2e^{(c_*-c_8)n}\le2e^{-c_8n/2}.
\]
For the remaining frequencies, since $c_{\mathrm{sm}}<c_*/2$,
\[
\int_{|\theta|\ge e^{c_*n}}e^{-\beta^2\theta^2/2}\,\mathrm{d}\theta
\le\frac{2}{\beta^2e^{c_*n}}\exp\!\left(-\frac12\beta^2e^{2c_*n}\right)
\le2\exp\!\left(-\frac12 e^{c_*n}\right).
\]
Combining the four frequency ranges, we get
\[
|I_s-2\pi\Lambda_s|\le Ce^{-c(\log n)^2}.
\]
Together with \eqref{eq:Rs-bound}, this proves (a).

(b) Since $\chi_s\ge\chi_0$ and $\varphi_\beta\ge0$, we have $0\le\Lambda_s\le\Lambda_0$.

(c) Put $C_s:=T_s^{-1/2}Q_s^{1/2}$ and $F(y):=T_s^{-1}+\|C_sy\|_2^2$, so that $F(X)^{1/2}=\chi_s(X)/\sqrt{T_s}$. We compare its joint Fourier integral with the Gaussian one.

Write $a_i=C_se_i$. By \ref{D1}--\ref{D3}, $s\le\sigma_1/2$ and $T_s\ge cn/d_0$,
\[
 \sum_i\|a_i\|_2^2\le1,\qquad
 \|a_i\|_2^2=\frac1{T_s}\sum_j\frac{v_{j,i}^2}{\sigma_j^2-s^2}
 \le Cn^{-2c_3}+\frac{Cn/d_1^2}{T_s}
 \le C(n^{-2c_3}+n^{-3\zeta}).
\]
In the second term we used $\sum_{j>d_1}v_{j,i}^2\le1$. With $\varepsilon:=\min(c_3,\zeta)>0$, it follows that
\[
 \sum_i\|a_i\|_2^4+\sum_i v_i^4\le Cn^{-2\varepsilon}.
\]

Let $g,g'\sim N(0,I_n)$ be independent of each other and of $X$. For $b\ge0$, the Gaussian Fourier identity gives
\[
 \E_X e^{-bF(X)+\mathbf i\theta Z}
 =e^{-b/T_s}\E_{g'}\prod_{i=1}^n
 \cos\big(\theta v_i+\sqrt{2b}\ip{a_i}{g'}\big).
\]
For $g$ in place of $X$ the factors $\cos y_i$ are replaced by $e^{-y_i^2/2}$. Using $|\cos u-e^{-u^2/2}|\le C|u|^4$ and telescoping the products of factors of modulus at most one gives
\[
 \left|\E_X e^{-bF(X)+\mathbf i\theta Z}
       -\E_g e^{-bF(g)+\mathbf i\theta\ip vg}\right|
 \le C\sum_i\E_{g'}\big|\theta v_i+\sqrt{2b}\ip{a_i}{g'}\big|^4
 \le Cn^{-2\varepsilon}(\theta^4+b^2).
\]
This also holds for $b=0$. To pass to the square root, use
\[
 F(y)^{1/2}=\frac1{2\sqrt\pi}\int_0^\infty (1-e^{-bF(y)})\,b^{-3/2}\,\mathrm db.
\]
Since $\E_X F(X)=\E_g F(g)=1$, the parts of the difference integral over $b<n^{-\varepsilon}$ and $b>n^\varepsilon$ contribute $O(n^{-\varepsilon/2})$, by $1-e^{-bF}\le\min(bF,1)$. On the intervening interval, the preceding Fourier estimate, also with $b=0$, gives an error at most
\[
 Cn^{-2\varepsilon}\int_{n^{-\varepsilon}}^{n^\varepsilon}
   (\theta^4+b^2)b^{-3/2}\,\mathrm db
 \le Cn^{-\varepsilon/2}(1+\theta^4).
\]
Thus, uniformly for $|\theta|\le\log n$,
\[
 \frac{\E_X[\chi_s e^{\mathbf i\theta Z}]}{\sqrt{T_s}}
 =\E_g[F(g)^{1/2}]e^{-\theta^2/2}
       +O\big(n^{-\varepsilon/2}(1+\theta^4)\big),
\]
where we used $C_sv=0$ and the Gaussian independence of $C_sg$ and $\ip vg$. Finally $\E_gF(g)=1$ and $\E_gF(g)^2\le3$ by the Gaussian quadratic-form moment formula. H\"older's inequality yields $\E_g F(g)^{1/2}\ge1/\sqrt3$. Integrating against $\theta^2$ therefore gives
\[
 \frac{J_s}{\sqrt{T_s}}
 \ge\frac1{\sqrt3}\int_{-\log n}^{\log n}\theta^2e^{-\theta^2/2}\,\mathrm d\theta
   -O\big(n^{-\varepsilon/2}(\log n)^7\big)\ge c_7>0 .
\]
\end{proof}

Finally, we deduce Lemma~\ref{lem:calibration} from Lemmas~\ref{lem:weighted-rep} and~\ref{lem:curvature}(a) at the reference scale $x_0=n^{-200}$, where every $A\in\cA$ satisfies \eqref{eq:star} by Lemma~\ref{lem:good-data}.
\begin{proof}[Proof of Lemma~\ref{lem:calibration}]
Set $x_0=n^{-200}$ and $t_0=x_0/\sqrt n$. For every $A\in\cA$ and $s\le t_0$, we have $s/\sigma_1\le n^{-2}$ and
$T_s\le1+2n/\sigma_1^2\le Cn^{398}$. Since
$\chi_0\le\chi_s\le\chi_0(1-s^2/\sigma_1^2)^{-1/2}$, the inequality $1-\cos u\le u^2/2$ gives, uniformly for $|\theta|\le\log n$,
\[
 \E_X\left|\frac{\cos(\theta s\chi_s)}{\chi_s}-\frac1{\chi_0}\right|
 \le\frac{s^2}{\sigma_1^2}+\frac{\theta^2s^2}{2}\sqrt{T_s}
 \le n^{-4}+Cn^{-202}(\log n)^2\le Cn^{-4}.
\]
Thus in Lemma~\ref{lem:weighted-rep} we may evaluate the integrand at $s=0$ at a cost of $O(nt_0 n^{-4}\log n)$. Lemma~\ref{lem:curvature}(a) at $s=0$ evaluates the resulting $\theta$-integral as $2\pi\Lambda_0(A)+O(e^{-c(\log n)^2})$. Since $nt_0=\sqrt n\,x_0$, we get
\[
 n\E_X[p_n\one\{\smin(\sB)\le t_0\}]
 =2\sqrt n\,x_0\Lambda_0(A)+o(x_0/n).
\]
In \eqref{eq:exchange}, the cores outside $\cA$ contribute nonnegatively. Averaging and applying the reference slope bound \eqref{rate:eq:input} gives
\[
 2\sqrt n\,\E_A[\one_\cA\Lambda_0]
 \le\frac{\mathcal P_\sB(x_0)}{x_0}+o(n^{-1})
 \le1-\frac1{2n}+o(n^{-1}).
\]
\end{proof}

\section{Large scales}\label{sec:proofs}

In this section we treat the large scales $x\ge n^{-c_{\mathrm{TV}}/4}$ and complete the proof of Theorem~\ref{thm:main}.

\begin{lemma}\label{lem:edelman-limit}
$1-e^{-x-x^2/2}\le x-x^3/12$ for $0\le x\le1$.
\end{lemma}

\begin{proof}
Both sides vanish at $x=0$. The derivative of the left side is $(1+x)e^{-x}e^{-x^2/2}\le e^{-x^2/2}\le1-\frac{x^2}2+\frac{x^4}8\le1-\frac{x^2}4$, which is the derivative of the right side.
\end{proof}

\begin{proof}[Proof of Theorem~\ref{thm:main}]
Let $b_n$ be as in Proposition~\ref{prop:small}. For large $n$, that proposition gives $\mathcal P_\sB(x)\le\max\{x,b_n\}$ up to $n^{-100}$, and Proposition~\ref{prop:poly} gives $\mathcal P_\sB(x)\le x$ from $n^{-100}$ to $n^{-c_{\mathrm{TV}}/4}$. For $n^{-c_{\mathrm{TV}}/4}\le x\le1$, Lemmas~\ref{lem:tv} and~\ref{lem:edelman-limit} give
\[
 \mathcal P_\sB(x)\le x-\frac{x^3}{12}+Cn^{-c_{\mathrm{TV}}}\le x
\]
because $x^3\ge n^{-3c_{\mathrm{TV}}/4}$. For $x\ge1$ the bound follows from $\mathcal P_\sB(x)\le1$. Thus $\mathcal P_\sB(x)\le\max\{x,b_n\}$ for every $x\ge0$, which gives both conclusions. Increasing the constant in $b_n$ makes $b_n\ge1$ for the finitely many remaining $n$.
\end{proof}

\section{Proof of the high-frequency estimate}\label{sec:high}

In this section we prove Proposition~\ref{prop:high}. Throughout, we assume its hypotheses, and $\E_X$ denotes expectation over $X$. Constants $c,C$ may depend on $\eta$, $C_1$ and the constants of \ref{H1}--\ref{H4}.

Let $d=\lfloor n^{4/5}\rfloor$ and $\widehat Y_j=\ip{v_j}X/\sqrt{\sigma_j^2-s^2}$. Then
\[
 \chi_s^2=1+\|\widehat Y_{\le d}\|_2^2+\chi_{\mathrm{high}}^2,\qquad
 \chi_{\mathrm{high}}^2:=\sum_{j>d}\widehat Y_j^2
 \le \frac{\|X\|_2^2}{\sigma_{d+1}^2-s^2}\le \frac{Cn}{d^2}\|X\|_2^2
\]
by \ref{H2} and $s\le\sigma_1/2$.
For $\xi\in\R^d$ define
\[
w(\xi):=\sum_{j\le d}\xi_j(\sigma_j^2-s^2)^{-1/2}v_j ,
\]
so that $w(\xi)\perp v$ and $\ip{w(\xi)}X=\ip\xi{\widehat Y_{\le d}}$. Moreover, since $s\le\sigma_1/2$,
\begin{equation}\label{eq:freq-map}
\|Aw(\xi)\|_2\le2\|\xi\|_2,\qquad \|w(\xi)\|_2\le2\|\xi\|_2/\sigma_1 .
\end{equation}

We call $u\perp v$ an \emph{admissible shift} if $\|Au\|_2\le c_4n/2$ and $\|u\|_2\le n^{C_1+2}$. For admissible $u$ and $\|\xi\|_2\le 1+|r|$, put $y=\theta v+u+w(\xi)$. By \eqref{eq:freq-map},
\[
\begin{aligned}
 \|Ay\|_2&\le c_4n/2+2(1+|r|)\le c_4n,\\
 \sqrt n\le|\theta|\le\|y\|_2&\le e^{c_2n/2}+n^{C_1+2}+2(1+|r|)n^{C_1}\le\pi e^{c_2n},
\end{aligned}
\]
where we take $c_*=c_2/2$. Lemma~\ref{lem:arith} therefore gives
\begin{equation}\label{eq:high-distance}
 \dist(y,\pi\Z^n)\ge c_5\sqrt n .
\end{equation}

\subsection{Proof of Proposition~\ref{prop:high}}\label{sec:high-proof}

Put $\psi_1(q)=\cos(r\sqrt q)$ and $\psi_2(q)=\sin(r\sqrt q)/\sqrt q$. We first reduce the proposition to the following estimate.

\begin{lemma}\label{lem:high-main}
There is $c_6>0$ such that for $\psi\in\{\psi_1,\psi_2\}$ and every admissible shift $u$,
\begin{equation}\label{eq:claimC}
\big|\E_X\big[e^{\mathbf{i}\ip{\theta v+u}X}\psi(\chi_s^2)\big]\big|\le e^{-c_6n}.
\end{equation}
\end{lemma}

\begin{proof}[Proof of Proposition~\ref{prop:high} assuming Lemma~\ref{lem:high-main}]
Lemma~\ref{lem:high-main} with $u=0$ gives the claims for $\psi_1(\chi_s^2)$ and $\psi_2(\chi_s^2)$. We treat the remaining weights by a Laplace representation. For $\psi\in\{1,\psi_1,\psi_2\}$ and $b\ge0$ put
\[
 I_b(\psi):=\E_X\big[e^{\mathbf i\theta Z-b\chi_s^2}\psi(\chi_s^2)\big].
\]
Let $g'\sim N(0,I_n)$ be independent of $X$. Since $\chi_s^2=1+X^{\mathsf T}Q_sX$, the Gaussian Fourier identity gives
\begin{equation}\label{eq:wb}
 e^{-b\chi_s^2}=e^{-b}\E_{g'}e^{\mathbf i\ip{u_b}X},
 \qquad u_b:=\sqrt{2b}\,Q_s^{1/2}g'.
\end{equation}
Thus $I_b(\psi)=e^{-b}\E_{g'}\E_X[e^{\mathbf i\ip{\theta v+u_b}X}\psi(\chi_s^2)]$. We have $u_b\perp v$ and, since $s\le\sigma_1/2$,
\begin{equation}\label{eq:wb-bounds}
 \|Au_b\|_2\le2\sqrt{2b}\|g'\|_2,\qquad
 \|u_b\|_2\le2\sqrt{2b}\|g'\|_2/\sigma_1.
\end{equation}
Hence $u_b$ is admissible when $b\le\kappa_1n$ and $\|g'\|_2\le2\sqrt n$, for a sufficiently small $\kappa_1>0$. Lemma~\ref{lem:high-main} bounds the inner expectation by $e^{-cn}$ on this event, including $\psi=1$ by taking $r=0$. Since $\Prob(\|g'\|_2>2\sqrt n)\le e^{-n/2}$ and $|\psi|\le n$, we obtain $|I_b(\psi)|\le e^{-b-cn}$ for $b\le\kappa_1n$. For $b>\kappa_1 n$ we use $|I_b(\psi)|\le ne^{-b}$. Together these bounds give
\begin{equation}\label{eq:wb-bound}
 |I_b(\psi)|\le e^{-cn-b/2}\qquad(b\ge0).
\end{equation}
Integrating \eqref{eq:wb-bound} against $(\pi b)^{-1/2}\mathrm db$ for $\psi=\psi_1$ and against $\mathrm db$ for $\psi=1$ proves the claims for $\chi_s^{-1}\cos(r\chi_s)$ and $\chi_s^{-2}$, respectively.

Finally, $\sin(r\chi_s)=\chi_s\psi_2(\chi_s^2)$, and hence
\begin{equation}\label{eq:sin-rep}
\E_X[e^{\mathbf i\theta Z}\sin(r\chi_s)]
 =\frac1{2\sqrt\pi}\int_0^\infty b^{-3/2}\big(I_0(\psi_2)-I_b(\psi_2)\big)\,\mathrm db .
\end{equation}
By $1-e^{-b\chi_s^2}\le b\chi_s^2$, $|\psi_2|\le|r|$ and $\E_X\chi_s^2\le2T_s\le n^C$, the difference in the integrand is bounded by $n^Cb$. It is also at most $2e^{-cn}$ by \eqref{eq:wb-bound}. The integral in \eqref{eq:sin-rep} is therefore at most
\[
 C\int_0^\infty \min(n^Cb,e^{-cn})\,b^{-3/2}\,\mathrm db
 =O(n^{C/2}e^{-cn/2}),
\]
which is exponentially small. This completes the proof.
\end{proof}

\subsection{Proof of Lemma~\ref{lem:high-main}}\label{sec:high-main}

\begin{proof}
Fix $\psi\in\{\psi_1,\psi_2\}$ and an admissible shift $u$, and write $y'=\theta v+u$, $z=\widehat Y_{\le d}$, $\bar r=1+|r|$. We first expand in the high modes. Let $m=\lfloor\kappa_2n/\log n\rfloor$ for a sufficiently small constant $\kappa_2>0$. By Lemma~\ref{lem:wave} and Taylor's formula,
\[
\psi(\chi_s^2)=\sum_{j<m}\frac{\chi_{\mathrm{high}}^{2j}}{j!}
                 \psi^{(j)}(1+\|z\|_2^2)+R_m,\qquad
|R_m|\le \bar r\,\frac{(\bar r\chi_{\mathrm{high}})^{2m}}{(2m)!}.
\]
For $1\le k\le4m$, the Gaussian norm moment bound and \ref{H2} give
\[
 \|\chi_{\mathrm{high}}\|_{L^k}
 \le C\frac{\sqrt n}{d}\big(\sqrt n+\|\|g\|_2\|_{L^k}\big)
 \le Cn^{1/5},
\]
since $\|\|g\|_2\|_{L^k}\le\sqrt n+C\sqrt k$. Hence
\[
 \E_X|R_m|\le\bar r\left(\frac{Ce\bar r n^{1/5}}{2m}\right)^{2m}
 \le e^{-c\kappa_2n},
\]
where $\bar r n^{1/5}\le2n^{7/10+\eta}$ and $m=\lfloor\kappa_2n/\log n\rfloor$.

For the Taylor coefficient $\psi_i^{(j)}$, Lemma~\ref{lem:wave} gives $\lambda_{i,j}\Omega_N(r\sqrt{1+\|z\|_2^2})$, where $N=2j+2i-1$ and $\Omega_N$ is the characteristic function of the first coordinate on $\mathbb S^{N-1}$. Choose the smallest $k\ge0$ for which $M=N+2k\ge d+1$, and let $\omega=(\omega_0,\ldots,\omega_{M-1})$ be uniform on $\mathbb S^{M-1}$. Put $\omega'=(\omega_1,\ldots,\omega_d)$. Rotational invariance and the recurrence in Lemma~\ref{lem:wave} give the exact identity
\[
 \Omega_N(r\sqrt{1+\|z\|_2^2})
 =\left.\prod_{a=0}^{k-1}\left(1+\frac{\partial_b}{N+2a}\right)
 \E_\omega e^{\mathbf i r e^b(\omega_0+\ip{\omega'}z)}\right|_{b=0}.
\]
This holds because the expectation is $\Omega_M(re^b\sqrt{1+\|z\|_2^2})$ for real $b$, and $\partial_b$ acts on its argument as $t\partial_t$.

For fixed $\omega$, put $y_b=y'+re^b w(\omega')$ and define the entire function
\[
 G(b)=e^{\mathbf i re^b\omega_0}\E_X\big[\chi_{\mathrm{high}}^{2j}e^{\mathbf i\ip{y_b}X}\big].
\]
On $|b|=\delta:=n^{-C_1-5}$, we have $|r\Re(e^b)|\le1+|r|$ and
$\|\Im y_b\|_2\le 4|r|\delta/\sigma_1=o(1)$ by \eqref{eq:freq-map}. Thus \eqref{eq:high-distance} gives $\dist(\Re y_b,\pi\Z^n)\ge c_5\sqrt n$. Since $\chi_{\mathrm{high}}^2=X^{\mathsf T}Q_>X$ with $Q_>=\sum_{p>d}v_pv_p^{\mathsf T}/(\sigma_p^2-s^2)$ and $\tr Q_>\le Cn^2/d^2$, Lemma~\ref{lem:cos} gives
\[
 \sup_{|b|=\delta}|G(b)|\le 2(2j)!
 \left(\frac{64\tr Q_>}{c_5^2 n}\right)^j e^{-c_5^2n/10}.
\]
Cauchy's estimate bounds $|G^{(\ell)}(0)|$ by $\ell!\delta^{-\ell}\sup|G|$. The differential operator above has order $k\le d$ and coefficients with sum at most $2^k$, and hence applying it costs at most $2^k k!\delta^{-k}\le e^{Cd\log n}$. The bound is uniform in $\omega$. Using $|\lambda_{i,j}|/j!\le\bar r^{2j+1}/(2j)!$, the absolute contribution of the Taylor sum is therefore at most
\[
 2e^{Cd\log n-c_5^2n/10}\,\bar r\sum_{j<m}
 \left(\frac{64\bar r^2\tr Q_>}{c_5^2n}\right)^j
 \le \exp(Cd\log n+Cm\log n-c_5^2n/10).
\]
Taking $\kappa_2$ small enough proves \eqref{eq:claimC}, since $d\log n=o(n)$ and the Taylor remainder is $O(e^{-c\kappa_2n})$.
\end{proof}

\appendix

\section{Auxiliary results}\label{app:results}

This appendix recalls known results that we use, with references or short proofs.

\subsection{Vitale's identity and Urysohn's inequality}\label{app:vitale}

\begin{lemma}[Vitale--Urysohn]\label{lem:vitale}
Let the rows of $\Gamma$ be $n$ independent copies of a vector $\mathbf z\in\R^n$ with $\E\|\mathbf z\|_2<\infty$. For the standard Gaussian matrix $\sG$ and $\chi_n$ the norm of a standard Gaussian row,
\[
 \E|\det\Gamma|\le\E|\det\sG|
 \left(\frac{\E\|\mathbf z\|_2}{\E\chi_n}\right)^n .
\]
\end{lemma}

\begin{proof}
Let $K$ be the zonoid with support function $h_K(u)=\frac12\E|\ip u{\mathbf z}|$, and put $\kappa_n=\int |u_1|\,\mathrm d\nu(u)$. By Vitale's identity \cite{Vit91,BBLM22}, Urysohn's inequality \cite{AGM15}, and rotational invariance of $\nu$,
\[
 \E|\det\Gamma|=n!\,\mathrm{vol}(K)
 \le n!\,\mathrm{vol}(B_2^n)\left(\int h_K\,\mathrm d\nu\right)^n
 =n!\,\mathrm{vol}(B_2^n)\left(\frac{\kappa_n}2\E\|\mathbf z\|_2\right)^n .
\]
For Gaussian rows $K$ is a Euclidean ball, and hence equality holds. Dividing by the Gaussian identity proves the result.
\end{proof}

\subsection{Beurling--Selberg functions and Esseen's inequality}\label{app:bs}

\begin{lemma}[Beurling--Selberg {\cite{Vaa85}}]\label{lem:bs}
Let $L>0$. There are real functions $b_L,c_L$ on $[-L,L]$ with $|b_L|+|c_L|\le4\pi/L$ such that for every $a\ge0$ there are continuous integrable functions $f_\pm^{(a)}$ with
\[
f_-^{(a)}\le\one_{[-a,a]}\le f_+^{(a)}\ \text{on }\R,\qquad \supp\widehat{f_\pm^{(a)}}\subset[-L,L],
\]
\[
\widehat{f_\pm^{(a)}}(\theta)=\frac{2\sin(a\theta)}{\theta}+b_L(\theta)\sin(a\theta)\pm c_L(\theta)\cos(a\theta)\qquad(|\theta|\le L).
\]
\end{lemma}

\begin{proof}
Recall that a function $F:\CC\to\CC$ is \emph{entire} if it is complex differentiable at every point of $\CC$, equivalently if it is given by a power series $\sum_{m\ge0}c_mz^m$ converging on all of $\CC$. An entire function $F$ has \emph{exponential type} at most $\sigma\ge0$ if for every $\epsilon>0$ there is $C_\epsilon$ with $|F(z)|\le C_\epsilon e^{(\sigma+\epsilon)|z|}$ for all $z\in\CC$. By the Paley--Wiener--Schwartz theorem \cite[Theorem~7.3.1]{Hor03}, if such an $F$ is bounded on $\R$, then the Fourier transform of $F|_\R$, a tempered distribution, is supported in $[-\sigma,\sigma]$. Let $k(x):=(\sin\pi x/(\pi x))^2$ and let $H$ be the function of Beurling and Vaaler,
\[
H(z):=\Big(\frac{\sin\pi z}{\pi}\Big)^2\Big(\sum_{m\in\Z\setminus\{0\}}\frac{\sgn(m)}{(z-m)^2}+\frac2z\Big).
\]
The series converges locally uniformly away from $\Z$. The double zeros of $\sin^2\pi z$ cancel the poles at the integers, and thus $H$ is entire. It is odd, and therefore $H(0)=0$. It also has exponential type $2\pi$. Moreover $|H(x)-\sgn(x)|\le k(x)$ for all $x\in\R$ \cite[Theorem~8]{Vaa85}. The function $k$ is also entire of exponential type $2\pi$, with $k(0)=1$ and $\int_\R k=1$. Put $\lambda=L/(2\pi)$ and
\[
f_\pm^{(a)}(x)=\tfrac12\big[H(\lambda(x+a))+H(\lambda(a-x))\pm k(\lambda(x+a))\pm k(\lambda(a-x))\big].
\]
Since $\one_{[-a,a]}=\frac12[\sgn(x+a)+\sgn(a-x)]$ for $x\ne\pm a$, the two inequalities hold off $\{\pm a\}$. At $x=a>0$ we have $H(0)=0$, $k(0)=1$ and $H\pm k\gtrless\sgn$, and hence $f_+^{(a)}(a)\ge\frac12(1+1)=1$ and $f_-^{(a)}(a)\le\frac12(1-1)=0$; the point $x=-a$ is symmetric. If $a=0$ then $f_\pm^{(0)}=\pm k(\lambda\,\cdot)$, which is $\pm1$ at the origin. The functions $H(\lambda(\cdot\pm a))$ and $k(\lambda\,\cdot)$ have exponential type $L$, and thus $\widehat{f_\pm^{(a)}}$ vanishes outside $[-L,L]$. Write $h=H-\sgn$, an odd function with $|h|\le k$, so that $\widehat h$ is odd, purely imaginary and bounded by $\|k\|_1=1$; also $\widehat k(\theta)=(1-|\theta|/2\pi)_+$. Taking transforms term by term,
\[
\widehat{f_\pm^{(a)}}(\theta)=\frac{2\sin(a\theta)}\theta+\frac{\mathbf{i}}{\lambda}\,\widehat h(\theta/\lambda)\sin(a\theta)\pm\frac1\lambda\widehat k(\theta/\lambda)\cos(a\theta),
\]
which is the claim with $b_L(\theta)=\mathbf{i}\lambda^{-1}\widehat h(\theta/\lambda)$ and $c_L(\theta)=\lambda^{-1}\widehat k(\theta/\lambda)$.
\end{proof}

\begin{lemma}[Esseen's inequality {\cite{Ess66}}]\label{lem:esseen}
For a random vector $(U_1,U_2)$ in $\R^2$ and $a_1,a_2>0$,
\[
\Prob(|U_1|\le a_1,|U_2|\le a_2)\le Ca_1a_2\int_{|\theta_1|\le1/a_1}\int_{|\theta_2|\le1/a_2}\big|\E_{U_1,U_2} e^{\mathbf{i}(\theta_1U_1+\theta_2U_2)}\big|\,\mathrm{d}\theta_2\mathrm{d}\theta_1,
\]
and similarly $\Prob(|U_1|\le a_1)\le Ca_1\int_{|\theta|\le1/a_1}|\E_{U_1} e^{\mathbf{i}\theta U_1}|\,\mathrm{d}\theta$.
\end{lemma}

\begin{proof}
Consider the nonnegative kernel
\[
k_1(x)=\left(\frac{\sin(x/2)}{x/2}\right)^2
=\int_{-1}^1(1-|r|)e^{\mathbf{i}rx}\,\mathrm{d}r
\]
with $k_1(0)=1$. The Fourier identity follows by integration:
\[
\int_{-1}^1(1-|r|)e^{\mathbf{i}rx}\,\mathrm{d}r
=2\int_0^1(1-r)\cos(rx)\,\mathrm{d}r
=\frac{2(1-\cos x)}{x^2}.
\]
Since $k_1(x)\ge k_1(1)>0$ for $|x|\le1$,
\[
\one\{|U_1|\le a_1,\ |U_2|\le a_2\}
\le k_1(1)^{-2}k_1(U_1/a_1)k_1(U_2/a_2).
\]
Taking expectations and using the Fourier representation of each kernel gives
\[
\begin{aligned}
\Prob(|U_1|\le a_1,\ |U_2|\le a_2)
&\le C\E_{U_1,U_2}[k_1(U_1/a_1)k_1(U_2/a_2)]\\
&\le C\int_{-1}^1\int_{-1}^1(1-|r_1|)(1-|r_2|)
\big|\E_{U_1,U_2}e^{\mathbf{i}(r_1U_1/a_1+r_2U_2/a_2)}\big|\,\mathrm{d}r_2\,\mathrm{d}r_1\\
&\le Ca_1a_2\int_{|\theta_1|\le1/a_1}\int_{|\theta_2|\le1/a_2}
\big|\E_{U_1,U_2}e^{\mathbf{i}(\theta_1U_1+\theta_2U_2)}\big|\,\mathrm{d}\theta_2\,\mathrm{d}\theta_1,
\end{aligned}
\]
where in the last step we used $\theta_1=r_1/a_1$, $\theta_2=r_2/a_2$. The one-dimensional bound follows from $\one\{|U_1|\le a_1\}\le k_1(1)^{-1}k_1(U_1/a_1)$ in exactly the same way.
\end{proof}

\section{Auxiliary estimates}\label{app:aux}

This appendix collects routine estimates used in the main text, together with their proofs. The notation is that of the section where each estimate is used.

\subsection{Fourier-analytic estimates}\label{app:fourier}

\begin{lemma}\label{lem:cos}
We have the following bounds.
\begin{enumerate}[label=(\alph*)]
\item For $a,b\in\R$, $|\cos(a+\mathbf{i}b)|\le\exp\big(-\tfrac15\dist(a,\pi\Z)^2+2b^2\big)$. Consequently, if $X=X_0+\tau g$ with $X_0$ a Rademacher vector, $g\sim N(0,I_n)$ independent and $\tau\ge0$, then $|\E_X e^{\mathbf{i}\ip yX}|\le\exp(-\tfrac15\dist(y,\pi\Z^n)^2)$ for all $y\in\R^n$.
\item Let $X=X_0+\tau g$ be as in (a) with $0\le\tau\le1$. For $y\in\CC^n$ put $\Delta=\dist(\Re y,\pi\Z^n)>0$ and assume $\|\Im y\|_2\le\Delta/64$. For $Q$ positive semidefinite and $j\ge0$, with the phase $\ip yX=\sum_k y_kX_k$, we have
\[
\big|\E_X\big[(X^{\mathsf T}QX)^je^{\mathbf{i}\ip yX}\big]\big|\le(2j)!\Big(\frac{64\tr Q}{\Delta^2}\Big)^je^{-\Delta^2/10}.
\]
\end{enumerate}
\end{lemma}

\begin{proof}
(a) Let $\delta_a=\dist(a,\pi\Z)\le\pi/2$. Then $|\cos(a+\mathbf{i}b)|^2=\cos^2a+\sinh^2b$ and $\cos^2a\le e^{-\sin^2a}\le e^{-4\delta_a^2/\pi^2}$. Since $4\delta_a^2/\pi^2\le1$ and $1+es\le(1+s)^e$ for $s\ge0$,
\[
\cos^2a+\sinh^2b\le e^{-4\delta_a^2/\pi^2}\big(1+e\sinh^2b\big)\le e^{-4\delta_a^2/\pi^2}\cosh^{2e}b\le e^{-4\delta_a^2/\pi^2+eb^2}.
\]
Taking square roots gives the first claim because $2/\pi^2>1/5$ and $e/2<2$. The second follows from $\E_X e^{\mathbf{i}\ip yX}=\prod_k\cos(y_k)e^{-\tau^2y_k^2/2}$.

(b) Take $h\sim N(0,Q)$ independent of $X$. Conditional on $X$,
$\E_h\ip hX^{2j}=(2j-1)!!(X^{\mathsf T}QX)^j$. For fixed $h\ne0$ put
\[
 f(z)=\E_Xe^{\mathbf i\ip{y+zh}X}
 =\prod_k\cos(y_k+zh_k)\exp\big(-\tau^2(y_k+zh_k)^2/2\big).
\]
On $|z|=\Delta/(8\|h\|_2)$ we have $\dist(\Re(y+zh),\pi\Z^n)\ge7\Delta/8$ and $\|\Im(y+zh)\|_2\le9\Delta/64$. Part (a) and the Gaussian factor give
\[
 |f(z)|\le\exp\!\left[-\frac15(7\Delta/8)^2+
 (2+\tau^2/2)(9\Delta/64)^2\right]\le e^{-\Delta^2/10}.
\]
Cauchy's estimate thus bounds $|f^{(2j)}(0)|$ by $(2j)!(8\|h\|_2/\Delta)^{2j}e^{-\Delta^2/10}$. For $j=0$ the claim follows directly from (a) and the Gaussian factor. For $j\ge1$ the derivative vanishes when $h=0$. In an eigenbasis of $Q$, $\|h\|_2^2=\sum_k\lambda_k\gamma_k^2$ in law, with $\gamma_k$ standard Gaussian. Minkowski's inequality gives
\[
 \big(\E_h\|h\|_2^{2j}\big)^{1/j}
 \le \sum_k\lambda_k\|\gamma_k^2\|_{L^j}
 =(\tr Q)\big((2j-1)!!\big)^{1/j}.
\]
Averaging $f^{(2j)}(0)=(-1)^j\E_X[\ip hX^{2j}e^{\mathbf i\ip yX}]$ over $h$ and dividing by $(2j-1)!!$ proves (b).
\end{proof}

\begin{lemma}\label{lem:wave}
Let $\Omega_N(t)=\E e^{\mathbf i t U_N}$, where $U_N$ is the first coordinate of a uniform point on $\mathbb S^{N-1}$. For $\psi_1(q)=\cos(r\sqrt q)$ and $\psi_2(q)=\sin(r\sqrt q)/\sqrt q$, we have for $i\in\{1,2\}$ and $j\ge0$
\begin{equation}\label{eq:psi-omega}
 \psi_i^{(j)}(q)=\lambda_{i,j}\Omega_{2j+2i-1}(r\sqrt q),
 \qquad
 \lambda_{1,j}=\frac{(-1)^j r^{2j}j!}{(2j)!},\quad
 \lambda_{2,j}=\frac{(-1)^j r^{2j+1}j!}{(2j+1)!}.
\end{equation}
Moreover $\Omega_N(t)=\Omega_{N+2}(t)+(t/N)\Omega_{N+2}'(t)$.
\end{lemma}

\begin{proof}
The moments are $\E U_N^{2l}=(2l-1)!!/[N(N+2)\cdots(N+2l-2)]$ and the odd moments vanish. The identity \eqref{eq:psi-omega} follows by matching the Taylor coefficients of $\psi_i^{(j)}$ and $\Omega_{2j+2i-1}$. The recurrence follows from $\E U_N^{2l}=(1+2l/N)\E U_{N+2}^{2l}$.
\end{proof}

\subsection{Estimates for Section~\ref{sec:small}}\label{app:sec5}

Here $\mathfrak r_n$, $a_n$, $\cS$, $\tau$ and $p_v$ are as in Section~\ref{sec:small}.

\begin{lemma}\label{lem:expansions}
$n\log\mathfrak r_n=\frac34-\frac1{2n}+O(n^{-2})$ and $a_n=1-\frac1{4n}+O(n^{-2})$.
\end{lemma}

\begin{proof}[Proof of Lemma~\ref{lem:expansions}]
From $\sqrt{1+u}=1+\frac u2-\frac{u^2}8+O(u^3)$ and Gaussian moments,
\[
\E_{\gamma}\sqrt{n+\gamma^2}=\sqrt n\Big(1+\frac1{2n}-\frac3{8n^2}+O(n^{-3})\Big).
\]
From Stirling's series,
\begin{equation}\label{eq:stirling-chi}
\E_{\chi_n}\chi_n=\sqrt2\,\frac{\Gamma(\frac{n+1}2)}{\Gamma(\frac n2)}=\sqrt n\Big(1-\frac1{4n}+\frac1{32n^2}+O(n^{-3})\Big).
\end{equation}
The expansion of $a_n$ follows from \eqref{eq:stirling-chi}. Dividing, $\log(\E_{\gamma}\sqrt{n+\gamma^2}/\E_{\chi_n}\chi_n)=\frac3{4n}-\frac1{2n^2}+O(n^{-3})$. The term $\tau\sqrt n$ in $\mathfrak r_n$ changes $n\log\mathfrak r_n$ by $O(n\tau)=O(n^{-49})$.
\end{proof}

\begin{lemma}\label{lem:sph-tail}
For $v\in\cS$ and $1\le T\le\sqrt n$,
\begin{equation}\label{eq:tail}
\int_{|\theta|\ge T}e^{-\tau^2\theta^2/2}\Big|\prod_i\cos(\theta v_i)\Big|\mathrm{d}\theta\le Ce^{-cT^2}+e^{-cn}.
\end{equation}
\end{lemma}

\begin{proof}
For $0<|\theta|\le\pi n^2/\tau$, Definition~\ref{def:lcd} gives
\[
\dist(\theta v,\pi\Z^n)\ge\min(\gamma|\theta|,\pi\alpha_{\mathrm{LCD}}\sqrt n).
\] By Lemma~\ref{lem:cos}(a), $|\prod_i\cos(\theta v_i)|\le\exp(-c\min(\theta^2,n))$ in this range. For $|\theta|>\pi n^2/\tau$ the Gaussian factor is at most $e^{-n^4}$. Integrating gives \eqref{eq:tail}.
\end{proof}

\subsection{Estimates for Section~\ref{sec:poly}}\label{app:sec6}

Here we use the notation of Section~\ref{sec:poly}; in particular $\cA$ is the set of Definition~\ref{def:good-data}, \eqref{eq:star} is the condition defined there, and $x_0=n^{-200}$.

\begin{lemma}\label{lem:good-data}
$\Prob(A\notin\cA)\le Cn^{-396}$. Moreover, \eqref{eq:star} holds for every $A\in\cA$ with $\sqrt n\,\sigma_1\ge x^{9/10}$ when $x\in[n^{-100},n^{-c_{\mathrm{TV}}/4}]$, and for every $A\in\cA$ when $x=x_0$.
\end{lemma}

\begin{proof}[Proof of Lemma~\ref{lem:good-data}]
We first bound the probability that each condition in Definition~\ref{def:good-data} fails. By Lemma~\ref{lem:core}(a), \ref{H1}--\ref{H4} fail with probability at most $e^{-cn}$. By Lemma~\ref{lem:core}(b), $\Prob(\sqrt n\,\sigma_1<n^{-198})\le Cn^{-396}+e^{-cn}$. By Lemma~\ref{lem:core}(c) and a union bound, \ref{D1} fails with probability at most $\sum_{j\ge\log^2n}(e^{-j^2/8}+2e^{-cn})\le Ce^{-(\log n)^4/8}+2ne^{-cn}$. Finally, consider the event of Lemma~\ref{lem:core}(d),(e), which has probability at least $1-n^{-1281}$. On this event part~(e) gives \ref{D2}, since $n^\zeta\le d_0\le d_1\le n^{1/2}$. Moreover, if $\sigma_1>0$, then $Av=0$ and $\|Av_j\|_2=\sigma_j\le Cd_1/\sqrt n<1$ for every $j\le d_1$, and hence part~(d) gives \ref{D3}. A union bound now gives $\Prob(A\notin\cA)\le Cn^{-396}$.

Next, we bound $T_t$. Let $A\in\cA$ with $\sigma_1\ge2t$. Then $\sigma_j^2-t^2\ge\frac34\sigma_j^2$. For $j<\log^2n$ we use $\sigma_j\ge\sigma_1$, and for $j\ge\log^2n$ we use \ref{D1}:
\begin{equation}\label{eq:Tt-bound}
T_t\le1+\frac43\sum_j\sigma_j^{-2}\le1+\frac43\Big(\frac{\log^2n}{\sigma_1^2}+\sum_{j\ge\log^2n}\frac{n}{c_0^2j^2}\Big)\le C\Big(n+\frac{\log^2n}{\sigma_1^2}\Big).
\end{equation}

We now verify \eqref{eq:star} when $\sqrt n\,\sigma_1\ge x^{9/10}$. Here $\sigma_1\ge x^{9/10}/\sqrt n=x^{-1/10}t\ge2t$, because $x\le n^{-c_{\mathrm{TV}}/4}\le2^{-10}$. By \eqref{eq:Tt-bound}, $t^2=x^2/n$ and $\sigma_1^{-2}\le nx^{-9/5}$,
\[
t^2T_t\le C\Big(x^2+\frac{x^2\log^2n}{x^{9/5}}\Big)=C\big(x^2+x^{1/5}\log^2n\big)\le(\log n)^{-6},
\]
since $x^{1/5}\le n^{-c_{\mathrm{TV}}/20}$.

Finally, we verify \eqref{eq:star} when $x=x_0$. Here $t=x_0/\sqrt n=n^{-200}/\sqrt n$, and $\sqrt n\,\sigma_1\ge n^{-198}$ gives $\sigma_1\ge n^{-198}/\sqrt n\ge2t$. By \eqref{eq:Tt-bound},
\[
t^2T_t\le n^{-401}\cdot C\big(n+n^{397}\log^2n\big)\le Cn^{-4}\log^2n\le(\log n)^{-6}.\qedhere
\]
\end{proof}

In Section~\ref{sec:large-gap} we use the following estimates to bound the contribution of $\log n\le|\theta|\le\sqrt n$ to the weighted Fourier integral \eqref{eq:weighted-fourier} by $O(e^{-c(\log n)^2})$.

\begin{lemma}\label{lem:medium}
Let $A\in\cA$ satisfy \eqref{eq:star}, let $0\le s\le t$ and $1\le|\theta|\le\sqrt n$. Then
\begin{gather*}
\big|\E_X[e^{\mathbf{i}\theta Z}\chi_s^{-1}\cos(\theta s\chi_s)]\big|+\big|\E_X[e^{\mathbf{i}\theta Z}\chi_s^{-1}]\big|+\big|\E_X[e^{\mathbf{i}\theta Z}\chi_0^{-2}]\big|\le C\big(e^{-c\theta^2}+e^{-n/8}\big),\\
\big|\E_X[e^{\mathbf{i}\theta Z}\chi_s^{-1}\sin(\theta s\chi_s)]\big|\le C|\theta s|\big(e^{-c\theta^2}+e^{-n/8}\big).
\end{gather*}
\end{lemma}

\begin{proof}
We first estimate the cosine and sine terms at a shifted frequency $\theta v+w$. The freedom to choose $w$ will allow us to insert the weight $\chi_s^{-1}$ in the cosine term. Fix $w\perp v$ with $\|Aw\|_2\le c_4\sqrt n|\theta|$ and $\|w\|_2\le n^C$, and put $y=\theta v+w$. By Lemma~\ref{lem:arith}, $\Delta:=\dist(y,\pi\Z^n)\ge c_5|\theta|$. Since $\chi_s^2=1+X^{\mathsf T}Q_sX$, the binomial theorem and Lemma~\ref{lem:cos}(a),(b) give, for every integer $j\ge0$,
\[
\big|\E_X[\chi_s(X)^{2j}e^{\mathbf{i}\ip yX}]\big|\le\sum_{k=0}^j\binom jk(2k)!\Big(\frac{64T_s}{\Delta^2}\Big)^ke^{-\Delta^2/10}\le(2j)!\Big(1+\frac{64T_s}{c_5^2\theta^2}\Big)^je^{-c_5^2\theta^2/10}.
\]
By Taylor expansion and the bound $\theta^2s^2+64s^2T_s/c_5^2\le x^2+Ct^2T_t\le\frac12$, we obtain
\begin{equation}\label{eq:medium-shift}
\big|\E_X[\cos(\theta s\chi_s)e^{\mathbf{i}\ip yX}]\big|\le2e^{-c_5^2\theta^2/10},\qquad\big|\E_X[\chi_s^{-1}\sin(\theta s\chi_s)e^{\mathbf{i}\ip yX}]\big|\le2|\theta s|e^{-c_5^2\theta^2/10}.
\end{equation}
Taking $w=0$ proves the sine estimate, since $Z=\ip vX$.

We treat the three inverse weights together. For $r\in\{0,s\}$ and $g'\sim N(0,I_n)$ independent of $X$, set $u_{r,b}=\sqrt{2b}\,Q_r^{1/2}g'$. For $\Psi(X)=1$, or $\Psi(X)=\cos(\theta s\chi_s)$ when $r=s$, \eqref{eq:wb} yields
\[
 \E_X[e^{\mathbf i\theta Z-b\chi_r^2}\Psi(X)]
 =e^{-b}\E_{g'}\E_X[e^{\mathbf i\ip{\theta v+u_{r,b}}X}\Psi(X)].
\]
Take $\kappa_3>0$ with $4\sqrt{2\kappa_3}\le c_4$. For $b\le\kappa_3\theta^2$ and $\|g'\|_2\le2\sqrt n$, the shift satisfies the conditions above by \eqref{eq:wb-bounds}. Thus the inner expectation is bounded by $2e^{-c\theta^2}$, by \eqref{eq:medium-shift} for the cosine and by the $j=0$ moment estimate for $\Psi=1$. On the complementary Gaussian event (of probability at most $e^{-n/8}$) its modulus is at most one. Consequently
\[
 \big|\E_X[e^{\mathbf i\theta Z-b\chi_r^2}\Psi(X)]\big|
 \le C e^{-b}(e^{-c\theta^2}+e^{-n/8}),\qquad 0\le b\le\kappa_3\theta^2,
\]
and for $b>\kappa_3\theta^2$ we use the bound $e^{-b}$. Integrating against $(\pi b)^{-1/2}\mathrm db$ for the $\chi_s^{-1}$ weights and against $\mathrm db$ for $\chi_0^{-2}$ gives the claim, since above $\kappa_3\theta^2$ the two resulting tails are $O(e^{-\kappa_3\theta^2/2})$.
\end{proof}

\section*{Acknowledgements}
This work was supported by the Institute for Foundations of Data Science at Yale University. 

\section*{AI Statement}
The main idea of the first version of this paper \cite[v1]{Gon26} was proposed by ChatGPT Astra 6. 

While polishing that version, the author read the work of Hu, Song and Wu \cite{HSW26} and realized that their ideas could give the sharp exponential rate. Our estimate at the highest frequencies $e^{cn}\le|\theta|\lesssim2^n$ (Lemmas~\ref{rate:lem:gauss} and~\ref{rate:lem:gauss-small}) is based on the approach in the proof of their Fourier averaging estimate \cite[Theorem~4.2]{HSW26}: we take a high even moment of a Fourier integral over a dyadic frequency band, average over a random direction, and count linear relations among sign vectors. The author verified all arguments, revised the manuscript, and wrote the introduction, including the proof outline in Section~\ref{sec:proof-idea}. Claude Opus 5.5 was used to help polish the exposition. The author takes full responsibility for the content of this paper.

\bibliographystyle{amsalpha}
\bibliography{ref}

\end{document}